\documentclass[a4paper]{amsart} 

\usepackage{amsthm, amssymb, amsmath, amscd}
\usepackage{eurosym}
\usepackage{amsfonts}
\usepackage{setspace,tikz-cd}
\usepackage[hidelinks]{hyperref}
\usepackage{slashed}
\usepackage{graphicx}
\usepackage{tabularray}

\usepackage[utf8]{inputenc}

\usepackage{indentfirst}

\usepackage{tikz}
\usetikzlibrary{cd}
\usetikzlibrary{arrows,matrix,backgrounds,decorations.markings}
\usetikzlibrary{arrows.meta}
\usetikzlibrary{graphs}
\usetikzlibrary{quotes}
\usetikzlibrary{decorations.markings}
\tikzset{middlearrow/.style={
	decoration={
		markings,
		mark= at position 0.5 with {\arrow{#1}} ,
	},
	postaction={decorate}
}}

\numberwithin{equation}{section}

\newtheorem{theorem}[equation]{Theorem}
\newtheorem{theorem*}{Theorem}

\newtheorem{cor}[equation]{Corollary}
\newtheorem{cor*}[theorem*]{Corollary}

\newtheorem{lemma}[equation]{Lemma}

\newtheorem{prop}[equation]{Proposition}

\newtheorem{question*}[theorem*]{Question}

\theoremstyle{definition}
\newtheorem{define}[equation]{Definition}
\newtheorem{ex}[equation]{Example}

\theoremstyle{remark}
\newtheorem{remark}[equation]{Remark}

\DeclareFontFamily{OT1}{pzc}{}
\DeclareFontShape{OT1}{pzc}{m}{it}{<-> s * [1.1] pzcmi7t}{}
\DeclareMathAlphabet{\mathpzc}{OT1}{pzc}{m}{it}

\newcommand{\ind}{\mathrm{ind}}

\newcommand{\C}{\mathbb{C}}
\newcommand{\Z}{\mathbb{Z}}
\newcommand{\R}{\mathbb{R}}

\newcommand{\cdeg}{\textnormal{c-deg}}

\makeatletter
\renewcommand{\l@subsection}{\@tocline{2}{0pt}{1pc}{5pc}{\Small}}
\makeatother

\usepackage{microtype}

\begin{document}
\title{A family index theorem for contact degree}

\author{Robin J. Deeley, Magnus Goffeng, Ada Masters, and Erfan Rezaei}

\date{\today}

\begin{abstract}
We study the contact degree of contact transformations in families and prove a Melrose-Epstein type index theorem in families. For a proper family of cooriented contact manifolds $p: Z \to B$, we construct the $KK$-class determined by a family of formal Szegő projections and extend this construction equivariantly to actions of groupoids admitting a $\gamma$-element. For proper groupoid actions we identify the Szegő class with the equivariant wrong-way class of the fibration. Applied to a fibrewise contactomorphism $\chi: Z \to Z$ over compact $B$, this yields the family index theorem: the Fredholm index defining the contact degree agrees with the family spin$^c$ Dirac index of the mapping-torus fibration over $B$. We also discuss several vanishing criteria for the contact degree. We provide the first examples of contactomorphisms with non-zero contact degree, answering a problem posed by Schrohe and Zelditch.
\end{abstract}

\address[R.\,J. Deeley]{Department of Mathematics, University of Colorado Boulder Campus Box 395, Boulder, CO 80309-0395, USA}
\email{robin.deeley@colorado.edu}

\address[M. Goffeng]{Centre for Mathematical Sciences, Lund University, Sweden}
\email{magnus.goffeng@math.lth.se}

\address[A. Masters]{Centre for Mathematical Sciences, Lund University, Sweden}
\email{ada.masters@math.lth.se}

\address[E. Rezaei]{Mathematical Institute, Georg-August-Universität Göttingen, Germany}
\email{erfan.rezaeigharehbolagh@mathematik.uni-goettingen.de}

\thanks{The first listed author was partially supported by NSF Grants DMS 2247424 and Simons Foundation Gift MP-TSM-00002896. The second listed author was supported by the Swedish Research Council Grant VR 2025-03923. The second and third listed authors were supported by Crafoord grant 2024-0737.}

\maketitle

\tableofcontents

\section{Introduction}

\subsection{Background}

The contact degree of a contactomorphism was first defined by Weinstein \cite{weinstein2, weinstein1}. The motivation to study contact degrees came from spectral geometry. For contact diffeomorphisms $\chi:S^*X\to S^*Y$, for closed manifolds $X$ and $Y$, the contact degree of $\chi$ appears in Weinstein's theorem \cite[Theorem 4.1]{weinstein2} showing that the Laplacian eigenvalues on $X$ and $Y$ differ only by a bounded amount when shifting the indexing of eigenvalues by the contact degree. We recall the precise definition of the contact degree below in Subsection \ref{subsecclass}. It was posed as a problem by Weinstein to compute the contact degree in terms of an index theorem. The starting point for this paper is the solution by Epstein--Melrose \cite{epsteinmelsrose} of this problem.

\begin{theorem*}[Epstein--Melrose \cite{epsteinmelsrose}]
\label{epsmel}
Assume that $M$ is a compact cooriented contact manifold and $\chi:M\to M$ is a coorientation preserving contactomorphism. Let 
$$T(\chi) = (M\times \R)/\Z=M\times [0,1]/\langle (x,1)\sim (\chi(x),0)\rangle$$ 
denote the mapping torus of $\chi$ and $D_{T(\chi)}$ be a spin$^c$-Dirac operator on $T(\chi)$ (for the spin$^c$-structure defined from the contact structure); then
$$\cdeg(\chi)=\ind(D_{T(\chi)}).$$
\end{theorem*}

In the general case of a contact diffeomorphism $\chi:S^*X\to S^*Y$, the contact degree of $\chi$ is defined as the index of an elliptic Fourier integral operator $F_\chi:C^\infty(X)\to C^\infty(Y)$ whose canonical relation is given by the graph of the extension of $\chi$ to a homogeneous symplectomorphism $T^*X\setminus X\to T^*Y\setminus Y$ of degree $1$. This property was taken as a starting point for the study of contact degrees in \cite{nestleichtnamtsygan} for a contact diffeomorphism $\chi:S^*X\to S^*Y$. In \cite{nestleichtnamtsygan}, the contact degree of such a mapping was computed using deformation theory and the algebraic index theorem of Nest--Tsygan (see \cite{nesttsyganalgeind}).\\

We focus on contact diffeomorphisms $\chi:M\to M$ for a closed contact manifold $M$. The work in this paper is inspired by

\begin{question*}
\label{ljnjand}
When does the contact degree of a contactomorphism vanish? 
\end{question*}

This paraphrases a question first heard by us from Elmar Schrohe (Toulouse, 2015), also discussed by Zelditch \cite[End of Section 5]{zel97}: \emph{Is there a contactomorphism with non-vanishing contact degree?} By \cite[Theorem 13]{epsteinfiles}, the dimension has to be $>3$ for the contact degree to be non-vanishing. An argument in algebraic topology shows that if $M=S^*X$ is a cosphere bundle the contact degree vanishes if $X$ is odd-dimensional or of dimension four. It is an open problem if the contact degree of a contactomorphism $\chi:S^*X\to S^*X$ can be non-vanishing for $X$ of a higher even dimension.

Towards the final stages of writing this paper, we were able to produce a contactomorphism with non-vanishing contact degree, with the help of ChatGPT 5.6. The reader can find the proof that there exists a contact diffeomorphism with non-vanishing contact degree in the appendix. The example is a diffeomorphism on the $5$-torus equipped with a contact structure constructed from an $h$-principle in families due to Borman-Eliashberg-Murphy \cite{BEM} and the diffeomorphism arises from applying Gray stability to the family. Using GPT-6–6.1, we were able to find several more examples, along similar lines, which are also outlined in the appendix.

Even if we now have an example with non-vanishing contact degree, we would like to better understand the contact degree and when it can be non-trivial. We follow a suggestion of Melrose (Lund, 2023) to extend Epstein--Melrose's theorem to families of contact manifolds. We formulate more general results below in this introduction, and for detailed definitions see below in Section \ref{familysection}. Our main technical results concern the full $K$-homological information obtained from a family of Szegő projections under the action of a groupoid. The contact degree in families is retrievable as a special case.  We first state the following consequence of our results, solving the problem posed by Melrose.

\begin{theorem*}
\label{mainthm0}
Assume that $p:Z\to B$ is a proper continuous family of cooriented contact manifolds over a compact base $B$ and $\chi:Z\to Z$ is a coorientation preserving fibrewise contact diffeomorphism, i.e. $p\circ\chi=p$. Fix a family of formal Szegő projections $Q_Z\in\Psi_H^0(Z/B)$ in the fibrewise Heisenberg calculus acting on the Hilbert $C(B)$-module $L^2(Z/B)$ formed from the fibrewise Popp volume form. Then $Q_ZU_\chi Q_Z+1-Q_Z$ is $C(B)$-Fredholm and the contact degree in families, defined by
\[
\cdeg(\chi) =\ind_{C(B)}(Q_ZU_\chi Q_Z+1-Q_Z)\in K^0(B),
\]
is well defined and depends only on $\chi$ and the fibrewise contact structure of $p:Z\to B$. (Here $U_\chi$ is the unitary pullback defined in Subsection~\ref{subsecclass}.) When $Q_Z=P_Z$ is an exact Szegő projection, this is also the relative index of $(P_Z,U_\chi P_ZU_\chi^*)$. Moreover, $\cdeg(\chi)$ coincides with the index of the fibrewise spin$^c$ Dirac operator of the family defined from the mapping torus
$$\tilde{p}_\chi:T(\chi)\to B,$$
of $\chi$ defined as
$$T(\chi):=Z\times[0,1]/\langle(z,1)\sim(\chi(z),0)\rangle.$$
In particular, if $B$ is a manifold, and $p$ and $\chi$ are smooth then
$$\mathrm{ch}(\cdeg(\chi))=\int_{T(\chi)/B} \mathrm{Td}(\tilde{p}_\chi)\in H^{\rm ev}_{\mathrm{dR}}(B),$$
where $\mathrm{Td}(\tilde{p}_\chi)\in H^{\rm ev}_{\mathrm{dR}}(T(\chi))$ denotes the fibrewise Todd class of the fibrewise almost complex structure on $T(\chi)\to B$.
\end{theorem*}

\subsection{Classical setup}
\label{subsecclass}

To set the stage for our $KK$-theoretical approach to contact degrees, we recall the classical setup of the paper \cite{epsteinmelsrose} and discuss how Theorem \ref{epsmel} fits into the lines we follow in this paper. We consider a $2n+1$-dimensional cooriented contact manifold $M$, i.e. equipped with a codimension one subbundle $H\subseteq TM$ such that the Levi form of $H$ is nondegenerate and $TM/H$ is trivialized. The choice of trivialization of $TM/H$ is called a coorientation. Given $H$, we can choose a contact form $\theta$, i.e.\ a $1$-form for which $\theta(\mathrm{d}\theta)^n$ is nowhere vanishing, such that $H=\ker(\theta)$. Let $\chi:M\to M$ be a coorientation-preserving contact diffeomorphism, that is, a diffeomorphism preserving $H$ (and its coorientation). Equivalently, there is a function $w\in C^\infty(M,\R_+)$ such that $\chi^*\theta=w\theta$. We fix the Popp volume form $\mu := \theta(\mathrm{d}\theta)^n$ on $M$; for the purposes of this paper any volume form would suffice but some computations are made easier by using $\mu$.

We define $L^2(M)$ using the Popp volume form $\mu$. Under a contact diffeomorphism, it transforms as
$$\chi^*(\theta(\mathrm{d}\theta)^n)=w^{n+1}\theta(\mathrm{d}\theta)^n.$$
The mapping $\chi$ defines a $\Z$-action on $L^2(M)$, the generator \( 1 \in \Z \) acting as the invertible operator $V_\chi f:=f\circ \chi$. This action is unitary (when using the volume form $\theta(\mathrm{d}\theta)^n$) if and only if $w=1$, i.e. if \(\chi\) is strict. We set
$$U_\chi:=|w|^{(n+1)/2}V_\chi\equiv \sqrt{\frac{\mathrm{d} \chi^*\mu}{\mathrm{d} \mu}} V_\chi.$$
By construction, $\langle U_\chi f,U_\chi g\rangle_{L^2(M)}=\int_M \chi^*(\bar{f}g\theta(\mathrm{d}\theta)^n)=\langle f,g\rangle_{L^2(M)}$. Thus $U_\chi$ is unitary and 
$$U_\chi^*=V_{\chi^{-1}}|w|^{-(n+1)/2}=(\chi^{-1})^*(|w|^{-(n+1)/2})V_{\chi^{-1}}=U_{\chi^{-1}}.$$
Therefore 
$$V_\chi^*=U_\chi^*|w|^{-(n+1)/2}=V_{\chi^{-1}} |w|^{-(n+1)}=(\chi^{-1})^*(|w|^{-(n+1)})V_{\chi^{-1}}.$$

Let $P\in\Psi^0_H(M)$ be a Szegő projection on $M$ (see more in \cite{boutetdemovnbook,epstmelnote}). We use the notation 
$$H^2(M):=PL^2(M).$$
The notation is motivated by the situation when $P$ is the ordinary Szegő projection on a contact manifold \( M \) arising as the boundary of a strictly pseudoconvex domain (embeddable in complex Euclidean space), in which case $H^2(M)$ coincides with the ordinary Hardy space. A Szegő projection is a particular self-adjoint projection which is of order $0$ in the Heisenberg calculus $\Psi^*_H(M)$ on $M$.

Because $\chi$ is a contact diffeomorphism, $(P,V_\chi PV_\chi^{-1})$ forms a Fredholm pair and we can define the contact degree of $\chi$ as the integer 
\begin{multline*}
\cdeg(\chi) = \ind(P,U_\chi PU_\chi^*)=\ind(P,V_\chi PV_\chi^{-1}) \\
= \ind(PV_\chi P:H^2(M)\to H^2(M)) = \ind(PU_\chi P:H^2(M)\to H^2(M)).
\end{multline*}
This integer is independent of the choice of Szegő projection $P$ (see \cite[Section 1]{epsteinmelsrose}). It is sometimes also called the Atiyah-Weinstein index of $\chi$. To the authors' knowledge, this invariant was never referred to in print by Atiyah but was introduced by Weinstein in \cite{weinstein1,weinstein2}. 

\begin{remark}
\label{goodcomm}
We note that, in the special case that $P-V_\chi PV_\chi^{-1}$ is compact, which is to say, an element of $\Psi^{-1}_H(M)$, the pair $(L^2(M),2P-1)$ forms a cycle for $KK^\Z_1(C(M),\C) \cong KK_1(C(M)\rtimes \Z,\C)$ where $\Z$ acts via $U_\chi$ on $L^2(M)$ and via $a\mapsto a\circ\chi$ on $C(M)$. A short index theory computation shows, then, that the contact degree $\cdeg(\chi)$ coincides with the index pairing of the classes $[(L^2(M),2P-1)]$ and $[u]\in K_1(C(M)\rtimes \Z)$, for the unitary $u$ generating the $\Z$-action in $C(M)\rtimes \Z$. Under such favourable circumstances, the results of our paper rather directly prove Theorem \ref{epsmel}. Unfortunately, for $P-V_\chi PV_\chi^{-1}\in \Psi^{-1}_H(M)$ to hold, $\chi$ must preserve a conformal class of a metric on $H$. By Schoen's Ferrand-Obata theorem \cite{schfo} (and Frances's extension \cite{francesRankOne}) $\chi$ is an element in a compact or connected group of contactomorphisms and so $\cdeg(\chi)=0$ automatically (cf. Corollary~\ref{cor:integrable-cr-vanishing} below).
\end{remark}

\subsection{Setup and main technical results}
The approach we take to proving Theorem \ref{mainthm0}, and its generalizations, is to use bivariant $K$-theory \cite{baumvanerp,kaspinv,dantheman,tu97}, a machinery into which operators, symbols and indices naturally fit. 
There are two technical problems arising. The first technical problem is that we need to use 
formal Szegő projections $Q_Z\in \Psi^0_H(Z/B)$, proven to exist in Subsection \ref{subsecfamszeg}, 
rather than exact Szegő projections. There are topological obstructions $\mathfrak{o}(Z/B)\in RK^1(B)$ in 
representable $K$-theory to the existence of exact Szegő projections by Theorem \ref{isotopaad}. 
The second technical problem is that even if a formal Szegő projection $Q_Z\in \Psi^0_H(Z/B)$ naturally fits into a cycle $(L^2(Z/B),2Q_Z-1)$ for $KK_1(C(Z),C(B))$, to form the contact degree $\cdeg(\chi)$ from a $KK$-theoretical invariant we would in fact require $Q_Z\in \Psi^0_H(Z/B)$ to define a class in $KK_1^\Z(C(Z),C(B))$, where $\Z$ acts via powers of $\chi^{-1}$ on $Z$ and trivially on $B$. What complicates matters is that the only case in which $(L^2(Z/B),2Q_Z-1)$ defines a cycle for $KK_1^\Z(C(Z),C(B))$ is when the principal cosymbol of $Q_Z$ is preserved by $\chi$. In the single-manifold setting, these favourable circumstances force $\cdeg(\chi)=0$ (see Remark \ref{goodcomm}). Therefore, more work is needed to define a $\Z$-equivariant class $[Q_Z]$ in $KK_1^\Z(C(Z),C(B))$. To elucidate the construction we carry it out in a more general framework.

The framework we consider is a proper continuous family $p:Z\to B$
with a fibrewise cooriented contact structure (in the sense of
Definition~\ref{familycontactdef} below), acted on by a locally compact Hausdorff groupoid
$\mathcal G\rightrightarrows B$ with anchor map $p$. We assume that
$\mathcal G$ preserves the contact structure and its coorientation.
The prototypical case to keep in mind is a fibrewise contactomorphism
$\chi:Z\to Z$, not necessarily satisfying $p\circ\chi=p$ but more
generally $p\circ\chi=g\circ p$ for some homeomorphism $g$ of $B$.
We then take $\mathcal G=B\rtimes_g\Z$, acting on $Z$ via $\chi$.
From this data, and a $\gamma$-element for $\mathcal G$ \cite{kaspinv,tu97}, we will define
a class
\[ [Q_Z]^\gamma \in \gamma KK_1^{\mathcal G}(C_0(Z),C_0(B)) \subseteq KK_1^{\mathcal G}(C_0(Z),C_0(B)) \]
from which we will extract index theoretical information pertaining to
the contact degree.

We first consider the case that $\mathcal G$ preserves a contact
form and an adapted complex structure, hence acts isometrically in
the induced metric. This case will be an important stepping stone
for reaching general contact actions. For instance, when
$p\circ\chi=p$, it is advantageous to ``regularize'' $Z$ by letting
$\Z$ act on $\R$ by translation. The diagonal action on $Z\times\R$
is proper, and Proposition~\ref{adlkandoknda} supplies $\Z$-invariant
contact geometry. The reader should note that the quotient of \( Z \times \R \) by the $\Z$-action is
precisely the mapping torus $T(\chi)$.

\begin{theorem*}[The class of the Szegő projection for isometric actions]
\label{mainthm1}
Assume that $p:Z\to B$ is a proper family of cooriented contact manifolds acted on by a locally compact Hausdorff groupoid $\mathcal{G}\rightrightarrows B$. Suppose that there is a $\mathcal G$-invariant contact form and adapted complex structure. There is a bounded family of formal
Szegő projections $Q_Z\in\Psi_H^0(Z/B)$ which is
$\mathcal G$-equivariant modulo operators of order $-1$. Its cycle
$(L^2(Z/B),2Q_Z-1)$ defines a class \( [Q_Z] \) satisfying
\[
[Q_Z]=[p_!]\in KK_1^{\mathcal G}(C_0(Z),C_0(B)),
\]
where $[p_!]$ denotes the wrong way map associated with $p : Z \to B$,
represented by the fibrewise Dirac operator.
\end{theorem*}

The existence part of Theorem~\ref{mainthm1} is proved in
Subsection~\ref{subsecfamszeg} and the equality $[Q_Z]=[p_!]$ is the
concern of Subsection~\ref{szegpwrong}. The construction applies, in
particular, to proper actions, after choosing a $\mathcal G$-invariant contact
geometry. Our approach to more general actions is to ``regularize''
them by a proper action and transfer the resulting class using a
$\gamma$-element. This regularization is necessary in order to define 
the relevant $KK$-classes.

More concretely, suppose that the groupoid $\mathcal G$ has a
$\gamma$-element, in the sense of Tu \cite[Proposition~4.1]{tu97}
(cf. Definition~\ref{def:gamma-element}). This involves a proper
$\mathcal G$-$C^*$-algebra $A$, supported on a proper
$\mathcal G$-space $X\to B$, and classes
\[
\beta\in KK_0^{\mathcal G}(C_0(B),A),
\qquad
\alpha\in KK_0^{\mathcal G}(A,C_0(B)),
\qquad
\beta\otimes_A\alpha=\gamma.
\]
The pulled-back family $p_X:Z\times_BX\to X$ has a proper
$\mathcal G$-action, so we can choose an invariant contact geometry
and form its Szegő and Dirac classes. Since $X$ is in general not a manifold, 
$p_X$ need not be smooth even if $B$ is a manifold and $p$ is smooth, justifying 
the usage of families of contact manifolds and not just smooth contact fibrations.
In Definition~\ref{defclass},
we then define
\[
\begin{aligned}
\relax[Q_Z]^\gamma
&=\beta\otimes_{C_0(Z)\otimes_{C_0(B)}A}
[Q_{Z\times_BX}]\otimes_A\alpha,\\
[p_!]^\gamma
&=\beta\otimes_{C_0(Z)\otimes_{C_0(B)}A}
[(p_X)_!]\otimes_A\alpha
\end{aligned}
\]
in the $\gamma$-part of $KK_1^{\mathcal G}(C_0(Z),C_0(B))$. When a $\mathcal G$-invariant
contact geometry defines $[Q_Z]$ and $[p_!]$, the new classes are
obtained from them by multiplication by $p^*\gamma$. When $\gamma=1$,
we simply write $[Q_Z]=[Q_Z]^\gamma$.

\begin{cor*}[The class of the Szegő projection for groupoids with a $\gamma$-element]
\label{mainthm12}
Assume that $p:Z\to B$ is a proper continuous family of cooriented
contact manifolds acted on by $\mathcal G$ through coorientation
preserving contactomorphisms. If $\mathcal G$ has a $\gamma$-element,
then
\[
[Q_Z]^\gamma=[p_!]^\gamma \in KK_1^{\mathcal G}(C_0(Z),C_0(B)).
\]
\end{cor*}

We now turn to a special case of geometric interest, namely when $\mathcal{G}=B\rtimes \Z$ (with trivial $\Z$-action on $B$) and we retrieve the contact degree in families. In this case, $\gamma_{B\rtimes \Z}=1$ since $\Z$ is amenable. The Szegő class  $[Q_Z]\in KK_1^{B\rtimes \Z}(C_0(Z),C_0(B))$ can be described in geometric terms. For compact $B$, the class $[Q_Z]$ can be reconciled with the contact degree in families by restricting along the unit $1\in C(Z)$. 

For the remainder of this introduction, we assume that $p:Z\to B$
is a proper continuous family of cooriented contact manifolds and
$\chi:Z\to Z$ a coorientation-preserving fibrewise contactomorphism
with $p\circ\chi=p$. We encode this geometric structure in the
action of the groupoid $\mathcal G:=B\rtimes\Z\rightrightarrows B$
on $Z$ via $(b,k).z=\chi^{-k}(z)$ for
$z\in p^{-1}(b)$, with anchor map $p$. We choose a metric on the contact directions
$H\subseteq T_vZ$ adapted to the Levi form on $H$. We form the
new proper continuous family of contact manifolds
$Z\times\R\to B\times\R$ with a proper action of
$(B\times\R)\rtimes\Z\rightrightarrows B\times\R$.
We can extend the contact form and the metric on $H$ to a
$(B\times\R)\rtimes\Z$-invariant fibrewise contact form on $Z\times\R$ and an invariant adapted
metric on $H\times\R\subseteq T_v(Z\times\R)$, so in particular
the $(B\times\R)\rtimes\Z$-action is isometric on $H\times\R$
and we can by Theorem~\ref{mainthm1} find a family of formal
Szegő projections
$Q_{Z\times\R}\in\Psi_H^0(Z\times\R/B\times\R)$ in the
fibrewise Heisenberg calculus which is $(B\times\R)\rtimes\Z$-equivariant modulo lower
order terms. We can view $Q_{Z\times\R}$ as an \( \R \)-family of formal
Szegő projections in $\Psi_H^0(Z/B)$ that interpolates between
the translates $(\chi^k)^*Q_Z$ modulo lower order terms, for some
fixed formal Szegő projection $Q_Z\in\Psi_H^0(Z/B)$.
Following Definition~\ref{defclass}, we define
$[Q_Z]\in KK_1^{B\rtimes\Z}(C_0(Z),C_0(B))$ as the Kasparov product
\[ [Q_Z] = -\beta \otimes_{C_0(Z\times\R)}[Q_{Z\times\R}] \otimes_{C_0(B\times\R)}\alpha , \]
where $\beta$ and $\alpha$ are the odd Bott and Dirac classes for
translation on $\R$ (extended by $C_0(B)$).
Even if this seemingly abstractly defined object looks unwieldy,
we show that, from it, the contact degree can be retrieved and, using
Corollary~\ref{mainthm12}, we can then easily deduce Theorem~\ref{mainthm0}.

Let us describe the geometric side of Corollary \ref{mainthm12} in a clearer form in the special case $\mathcal{G}=B\rtimes \Z$ with a trivial action on $B$. We form the fibrewise mapping torus 
$$\tilde{p}_\chi:T(\chi)\to B $$ 
of $\chi$ as 
$$T(\chi):=(Z\times\R)/\Z.$$ 
Here $\Z$ acts on $Z\times\R$ via $k.(z,t):=(\chi^{-k}(z),t+k)$.

We write $[(\tilde{p}_\chi)_!]\in KK_0^B(C_0(T(\chi)),C_0(B))$ for the class of the wrong way map, defined from the fibrewise spin$^c$ Dirac operator on the even-dimensional fibres $\tilde{p}_\chi^{-1}(b)=T(\chi|_{p^{-1}(b)})$. We regard $[Q_{Z\times\R}]$ as a $B\rtimes\Z$-equivariant class by forgetting $C_0(\R)$-linearity, and take its Kasparov product with the Dirac class $\alpha$ introduced above.
The dual Green--Julg isomorphism is
\[
\Psi^\Z:KK_{*+1}^{B\rtimes \Z}(C_0(Z\times \R),C_0(B)) \xrightarrow{\sim} KK_{*+1}^B(C_0(Z\times \R)\rtimes \Z,C_0(B)).
\]
We identify its target with $KK_{*+1}^B(C_0(T(\chi)),C_0(B))$ by Green's imprimitivity theorem, since $\Z$ acts freely and properly on $\R$.

\begin{theorem*}
\label{mainthm2}
Assume that $p:Z\to B$ is a proper continuous family of cooriented contact manifolds and $\chi:Z\to Z$ is a coorientation preserving fibrewise contact diffeomorphism with $p\circ\chi=p$. It then holds that
$$\Psi^\Z([Q_{Z\times\R}]\otimes_{C_0(B\times\R)}\alpha)=[(\tilde{p}_\chi)_!]\in KK_0^B(C_0(T(\chi)),C_0(B)).$$
Moreover, if $Z$ is compact then, under $\iota=\tilde p_\chi^*:C(B)\to C(T(\chi))$, we have that 
$$\cdeg(\chi)=[1_{T(\chi)}]\otimes_{C(T(\chi))}\Psi^\Z([Q_{Z\times\R}]\otimes_{C_0(B\times\R)}\alpha),$$
where $[1_{T(\chi)}]\in KK_0^B(C(B),C(T(\chi)))$ is the class of the trivial line bundle, and $\cdeg(\chi)\in K^0(B)$ coincides with the fibrewise index of the fibrewise Dirac operator on $T(\chi)\to B$.
\end{theorem*}

Theorem \ref{mainthm2} is proven as Proposition \ref{0factorprop} and Corollary \ref{factorprop} in the body of the text.

\medskip\smallskip\noindent\textsc{Acknowledgements.} 
The authors wish to thank Heiko Gimperlein, Richard Melrose, Clément Cren and Elmar Schrohe for discussions about the problems discussed in this paper. 

\medskip\smallskip\noindent\textsc{Use of AI.} 
In the writing of this paper, GPT-5.6–6.2 was used for proofreading and editorial purposes as well as for producing the examples in the appendix.

\section{Geometric setup}\label{sec:geometric-setup}

We start by describing the geometric setup for this paper using families of contact manifolds and groupoid actions thereon. Although most of our main results are proven in the generality of groupoids, we shall, as a running example, describe what happens for the groupoid $\mathcal{G}=B\rtimes G$ for a group action $G\curvearrowright B$. The case $G=\Z$ is relevant for contact degrees in families. The reader unfamiliar with groupoids is strongly encouraged to read this section in order to clarify both this special case and the general language of groupoids which will be used throughout the present paper.

\subsection{Groupoids and their actions}\label{subsec:groupoids}

The relevant equivariant notion for situations of a group acting on a family of spaces is that of a groupoid action. We shall give a brisk introduction to the relevant concepts and refer the reader for more details to \cite{legall99,mackgroup,renaultbook,tuamen,tu97}. 

A groupoid is a small category in which every morphism is invertible. In particular, a groupoid $\mathcal{G}$ consists of a set of morphisms $\mathcal{G}^{(1)}$ and a set of objects $\mathcal{G}^{(0)}$ together with the following data:
\begin{itemize}
\item range and source maps $\mathsf{r},\mathsf{s}:\mathcal{G}^{(1)}\to \mathcal{G}^{(0)}$, 
\item a unit inclusion $\mathsf{u}:\mathcal{G}^{(0)}\to \mathcal{G}^{(1)}$, 
\item an inversion map $\mathsf{i}: \mathcal{G}^{(1)}\to \mathcal{G}^{(1)}$, and 
\item a composition map $\mathsf{m}:\mathcal{G}^{(1)}{}_{\mathsf{s}}\times_{\mathsf{r}}\mathcal{G}^{(1)}\to \mathcal{G}^{(1)}$,
\end{itemize}
 such that each $\gamma\in \mathcal{G}^{(1)}$ is a morphism from $\mathsf{s}(\gamma)$ to $\mathsf{r}(\gamma)$, $\mathsf{u}(x)\in \mathcal{G}^{(1)}$ is the identity morphism on an object $x\in \mathcal{G}^{(0)}$, $\mathsf{i}$ is the inversion of morphisms and $\mathsf{m}$ is the composition of morphisms. A topological groupoid is a groupoid in which $\mathcal{G}^{(1)}$ and $\mathcal{G}^{(0)}$ are topological spaces and the maps $\mathsf{r}$, $\mathsf{s}$, $\mathsf{u}$, $\mathsf{i}$ and $\mathsf{m}$ are continuous. If, in addition, $\mathsf{r}$ and $\mathsf{s}$ are local homeomorphisms then the groupoid is called étale. 

For notational simplicity, we often use the same symbol $\mathcal{G}$ for the groupoid and its morphism space and $B$ for the unit space. We write $\mathcal{G}\rightrightarrows B$ for the groupoid.

Unless stated otherwise, all groupoids are locally compact Hausdorff
and second countable, and are equipped with a continuous left Haar
system, i.e. a family
$(\lambda^b)_{b\in B}$ of positive Radon measures, with
$\operatorname{supp}(\lambda^b)=\mathsf{r}^{-1}(b)$, such that
$b\mapsto\int f\,\mathrm{d}\lambda^b$ is continuous for
$f\in C_c(\mathcal{G})$, and
\[
\int_{\mathsf{r}^{-1}(\mathsf{s}(\gamma))}f(\gamma\eta)\,\mathrm{d}\lambda^{\mathsf{s}(\gamma)}(\eta)
=\int_{\mathsf{r}^{-1}(\mathsf{r}(\gamma))}f(\eta)\,\mathrm{d}\lambda^{\mathsf{r}(\gamma)}(\eta).
\]
In the case when the groupoid is \'etale, this measure is counting measure, and the integrals above become sums.
\begin{ex}
\label{exprot}
The prototypical example the reader should keep in mind is the situation when a locally compact group $G$ acts continuously on a locally compact Hausdorff space $B$. With the group action we associate the groupoid $\mathcal{G}$ with $\mathcal{G}^{(1)}:=B\times G$ with object space $B$. We topologize $\mathcal{G}^{(1)}$ as the product $B\times G$. The range and source maps are defined by
$$\mathsf{r}(x,g):=gx, \qquad\mbox{and}\qquad \mathsf{s}(x,g):=x,$$
and the composition is defined on pairs $(x,g)$ and $(y,h)$ with $x=hy$ by 
$$(x,g)(y,h)=(y,gh).$$
The unit inclusion $\mathsf{u}:B\to \mathcal{G}^{(1)}$ is given by $\mathsf{u}(x):=(x,1_G)$ and inversion by $(x,g)^{-1}=(gx,g^{-1})$. We denote this groupoid by $\mathcal{G}=B\rtimes G$. When \( G \) is discrete, $\mathsf{r}$ and $\mathsf{s}$ are local homeomorphisms and $B\rtimes G$ is an étale groupoid.
\end{ex}

\begin{ex}
\label{twofull}
Another class of groupoids arises from equivalence relations. Let $R\subseteq B\times B$ be an equivalence relation. With $\mathsf{s}$ denoting the projection onto the second coordinate and $\mathsf{r}$ the projection onto the first coordinate, $R\rightrightarrows B$ becomes a groupoid with the product and inversion
$$(x,y)(y,z)=(x,z) \qquad (x,y)^{-1}=(y,x).$$

We will later use the full equivalence relation on $\{1,2\}$. That is, for $B=\{1,2\}$ and $R=B^2$ we obtain an étale groupoid that we pictorially can represent as 
\[ \begin{tikzpicture}
\graph[grow right sep=1.5cm, empty nodes, nodes={fill=black, circle, inner sep=1.5pt}, edges={semithick}]{
    a --[loop] a --[ inner sep=5.5pt, middlearrow={<}, bend left] b --[loop] b --[inner sep=5.5pt, middlearrow={<}, bend left] a;};
\end{tikzpicture} \]
Here the dots are the objects $B=\{1,2\}$ and the arrows are the morphisms. We call this groupoid $R_{\{1,2\}}$.
\end{ex}

An important notion later in the paper will be that of a groupoid action. Let $\mathcal{G}\rightrightarrows B$ be a groupoid as above and $Z$ another locally compact Hausdorff second countable space. An action of $\mathcal{G}$ on $Z$ consists of an anchor map $\rho : Z\to B$ and an action map 
$$\mathsf{a}:\mathcal{G}{}_{\mathsf{s}}\times_\rho Z\to Z,$$
which satisfies $\rho(\mathsf{a}(\gamma,z))=\mathsf{r}(\gamma)$, with $\mathsf{a}|: \mathsf{u}(B)_{\mathsf{s}}\times_\rho Z\to Z$ the projection onto the second coordinate, and which is associative, in the sense that 
$$\mathsf{a}(\gamma\gamma',z)=\mathsf{a}(\gamma,\mathsf{a}(\gamma',z)),$$
when $\gamma, \gamma'\in \mathcal{G}$ are composable (i.e. $\mathsf{r}(\gamma')=\mathsf{s}(\gamma)$) and $\mathsf{s}(\gamma')=\rho(z)$. It is often useful to think of an element $\gamma\in \mathcal{G}$ acting as a homeomorphism 
$$\gamma:\rho^{-1}(\mathsf{s}(\gamma))\to \rho^{-1}(\mathsf{r}(\gamma)).$$
We often use the compressed notation $\gamma.x:=\mathsf{a}(\gamma,x)$.

If $\mathcal{G}\curvearrowright^{\mathsf{a}} Z$ is a groupoid action, we can form a new groupoid $Z\rtimes_{\mathsf{a}} \mathcal{G}\rightrightarrows Z$ with morphism space $(Z\rtimes_{\mathsf{a}} \mathcal{G})^{(1)}=\mathcal{G}{}_{\mathsf{s}}\times_\rho Z$. The range and source maps are defined by
$$\mathsf{r}(\gamma,x):=\gamma.x, \qquad\mbox{and}\qquad \mathsf{s}(\gamma,x):=x,$$
and the composition is defined on pairs $(\gamma,x)$ and $(\gamma',y)$ with $x=\gamma'.y$ by 
$$(\gamma,x)(\gamma',y)=(\gamma\gamma',y).$$
The unit inclusion $\mathsf{u}_{Z\rtimes_{\mathsf{a}} \mathcal{G}}:Z\to (Z\rtimes_{\mathsf{a}} \mathcal{G})^{(1)}$ is given by $\mathsf{u}_{Z\rtimes_{\mathsf{a}} \mathcal{G}}(x):=(\mathsf{u}_\mathcal{G}(\rho(x)),x)$ and inversion by $(\gamma,x)^{-1}=(\gamma^{-1},\gamma x)$. We note that, if $\mathcal{G}\rightrightarrows B$ is étale, so is $Z\rtimes_{\mathsf{a}} \mathcal{G}\rightrightarrows Z$.

We say that a groupoid $\mathcal{G}\rightrightarrows B$ is \emph{proper} if the map $(\mathsf{r},\mathsf{s}):\mathcal{G}\to B\times B$ is proper. If $\mathcal{G}=B\rtimes G$, for a group action of $G$ on the topological space $B$, then $\mathcal{G}\rightrightarrows B$ is proper if and only if the $G$-action on $B$ is proper. We say that a groupoid action $\mathcal{G}\curvearrowright Z$ is proper if $Z\rtimes_{\mathsf{a}} \mathcal{G}$ is a proper groupoid. We also note that if $\mathcal{G}\rightrightarrows B$ is a proper groupoid, all $\mathcal{G}$-actions are proper.

\begin{ex}
\label{exprot2}
We return to our prototypical Example \ref{exprot}. An action of $\mathcal{G}=B\rtimes G$ is by definition a space $Z$ with a continuous action of $G$ and a $G$-equivariant map $\rho:Z\to B$. By definition, $\mathcal{G}=B\rtimes G$ is proper if and only if $G\curvearrowright B$ is a proper action. By construction, we have that $Z\rtimes (B\rtimes G)=Z\rtimes G$ and the $B\rtimes G$-action on $Z$ is proper if and only if the $G$-action on $Z$ is proper. 
\end{ex}

\begin{ex}
\label{twofull2}
In Example \ref{twofull} of the full equivalence relation $R_{\{1,2\}}$ on $\{1,2\}$, all spaces are finite so $R_{\{1,2\}}$ is a proper groupoid. An action of $R_{\{1,2\}}$ on a space $Z$ consists of an open partition $Z=Z_1\dot{\cup}Z_2$ and a choice of a homeomorphism $\chi:Z_1\to Z_2$. Indeed, given an action of $R_{\{1,2\}}$ as defined above, the anchor map $\rho:Z\to \{1,2\}$ induces the open partition by $Z_j:=\rho^{-1}(j)$ and $\chi:Z_1\to Z_2$ is the action of the morphism $(2,1)\in R_{\{1,2\}}$; this data uniquely determines the action of $R_{\{1,2\}}$.
\end{ex}

\subsubsection{The Baum--Connes conjecture for groupoids}

To obtain better control of the index theory of operators equivariant with respect to a groupoid, we use the philosophy underlying the Baum--Connes conjecture for groupoids. The idea underlying the Baum--Connes conjecture is that up to isomorphisms in $KK$-theory, all groupoid actions are proper -- a fact not true for all groupoids but verified for large enough classes to be geometrically relevant. Oversimplifying, our proof of the index theorem for contact degrees in families, in Theorem \ref{mainthm0}, is an application of the fact that the Baum--Connes conjecture holds for $\Z$-actions. For a modern survey on the Baum--Connes conjecture, see \cite{gomezjulgvalette}.

An important tool in the study of groupoid equivariant index theory is bivariant $K$-theory. For an overview, see \cite{tu97} and the references therein. We fix a groupoid $\mathcal{G}\rightrightarrows B$ as above. For a map $f:X\to Y$ and a $Y$-$C^*$-algebra $A$ we write $f^*A:=A\otimes_{C_0(Y)}C_0(X)$. A $\mathcal{G}$-$C^*$-algebra $A$ is a $B$-$C^*$-algebra $A$ equipped with an isomorphism $\mathsf{a}:\mathsf{s}^*A\to \mathsf{r}^*A$ associative in the sense that the fibrewise isomorphisms $\mathsf{a}_\gamma:A_{\mathsf{s}(\gamma)}\to A_{\mathsf{r}(\gamma)}$ satisfy $\mathsf{a}_\gamma\mathsf{a}_{\gamma'}=\mathsf{a}_{\gamma\gamma'}$. 

One similarly defines $\mathcal{G}$-equivariant Hilbert $C^*$-modules to consist of a $B$-linear Hilbert $A$-module $\mathpzc{E}$, where $A$ is a $\mathcal{G}$-$C^*$-algebra, and a $\mathsf{s}^*A$-linear unitary $V:\mathsf{s}^*\mathpzc{E}\to \mathsf{r}^*\mathpzc{E}$ whose fibrewise maps satisfy $V_\gamma V_{\gamma'}=V_{\gamma\gamma'}$. Here $\mathsf{s}^*A$ acts on $\mathsf{r}^*\mathpzc{E}$ through the isomorphism $\mathsf{a}:\mathsf{s}^*A\to\mathsf{r}^*A$ and $V_\gamma:\mathpzc{E}_{\mathsf{s}(\gamma)}\to \mathpzc{E}_{\mathsf{r}(\gamma)}$ denotes the fibrewise map induced from $V$. More generally, we say that a $\mathcal{G}$-action on a $B$-linear Hilbert $A$-module $\mathpzc{E}$ is a $\mathsf{s}^*A$-linear invertible morphism $V:\mathsf{s}^*\mathpzc{E}\to \mathsf{r}^*\mathpzc{E}$ whose fibrewise maps satisfy $V_\gamma V_{\gamma'}=V_{\gamma\gamma'}$.

We can then define $KK^\mathcal{G}$-cycles in the same way as cycles for equivariant $KK$-theory now using groupoid equivariance, see more in \cite{legall99}. For two $\mathcal{G}$-$C^*$-algebras $A_1$ and $A_2$, one defines the abelian group $KK^\mathcal{G}(A_1,A_2)$ of homotopy classes of $KK^\mathcal{G}$-cycles for $(A_1,A_2)$. More details can be found in \cite{legall99}. 

A $\mathcal{G}$-$C^*$-algebra $A$ is proper if there is a proper
$\mathcal{G}$-space $X\to B$ and a nondegenerate \( \mathcal{G} \)-equivariant
homomorphism $C_0(X)\to ZM(A)$, the centre of the multiplier algebra.
For proper $\mathcal{G}$-$C^*$-algebras, index theoretical invariants and $K$-theory computations tend to be much easier. To remedy this in general, we go to the classifying space for proper actions.

\begin{define}
A $\mathcal{G}$-space $\mathcal{E}\mathcal{G}$ is called a classifying space for proper $\mathcal{G}$-actions if $\mathcal{E}\mathcal{G}$ is a proper $\mathcal{G}$-space and for any other proper $\mathcal{G}$-space $X$ there is a $\mathcal{G}$-equivariant map $X\to \mathcal{E}\mathcal{G}$ which is unique up to $\mathcal{G}$-equivariant homotopy.
\end{define}

A classifying space for proper $\mathcal{G}$-actions always exists \cite[Proposition 6.15]{tu99}, and is by definition unique up to $\mathcal{G}$-equivariant homotopy. For instance, if $G$ is a discrete group acting on a topological space $B$ then 
$$\mathcal{E}(B\rtimes G)=B\times \mathcal{E}G,$$
with $B\rtimes G$-action defined from the anchor map projecting onto the first coordinate and the diagonal $G$-action. 

A $\mathcal{G}$-space $X$ is called $\mathcal{G}$-compact, or cocompact, if $X/\mathcal{G}$ is compact.
Whenever we have a proper $\mathcal{G}$-space $X$ which is $\mathcal{G}$-compact and a $\mathcal{G}$-$C^*$-algebra $A$, there is an assembly mapping
$$\mu_X:KK_*^\mathcal{G}(C_0(X),A)\to K_*(A\rtimes_r\mathcal{G}),$$
given by the composition of the descent map $KK_*^\mathcal{G}(C_0(X),A)\to KK_*(C_0(X)\rtimes_r \mathcal{G},A\rtimes_r\mathcal{G})$ with the Kasparov product along a distinguished projection $p_X\in KK_0(\C,C_0(X)\rtimes_r \mathcal{G})=K_0(C_0(X)\rtimes_r \mathcal{G})$ defined from a cut-off function $c\in C_c(X)$. For a proper $\mathcal{G}$-space $X$ and a $\mathcal{G}$-$C^*$-algebra $A$, we define 
$$K_*^\mathcal{G}(X;A):=\varinjlim KK_*^\mathcal{G}(C_0(Y),A)$$
where $Y\subseteq X$ ranges over all $\mathcal{G}$-invariant $\mathcal{G}$-compact subspaces. By abstract nonsense, there is an associated assembly mapping
$$\mu_X:K_*^\mathcal{G}(X;A)\to K_*(A\rtimes_r\mathcal{G}).$$
The Baum--Connes conjecture for groupoid actions claims that $\mu_X$ is an isomorphism for any $A$ when $X=\mathcal{EG}$ is a classifying space for proper $\mathcal{G}$-actions. 

There are several cases when the Baum--Connes conjecture is known, for instance, for amenable groupoids \cite{tu99}. For $\mathcal{G}=B\rtimes G$, the Baum--Connes conjecture follows from the Baum--Connes conjecture for $G$, which is known for $G$ a-$T$-menable \cite{HigsonKasparov} and $G$ hyperbolic \cite{LafforgueHyp}. There are also known counterexamples due to Higson--Lafforgue--Skandalis \cite{HLScounter}.

The method which, in the literature, has been used to prove the Baum--Connes conjecture has been to employ a so-called $\gamma$-element. The idea goes back to Kasparov \cite{kaspinv}. For groupoids, we recall the following definition by Tu \cite[Proposition 4.1]{tu97}.

\begin{define}
\label{def:gamma-element}
Let $q:\mathcal{E}\mathcal{G}\to B$ be the anchor of a classifying
space for proper actions. A $\gamma$-element is an even class
$\gamma\in KK_0^{\mathcal{G}}(C_0(B),C_0(B))$ for which there are a
proper $\mathcal{G}$-$C^*$-algebra $A$ and classes
\[
\beta\in KK_*^{\mathcal{G}}(C_0(B),A),\qquad
\alpha\in KK_*^{\mathcal{G}}(A,C_0(B))
\]
of the same parity, such that
\[
\beta\otimes_A\alpha=\gamma,\qquad
q^*\gamma=1\in
KK_0^{\mathcal{E}\mathcal{G}\rtimes\mathcal{G}}
\bigl(C_0(\mathcal{E}\mathcal{G}),C_0(\mathcal{E}\mathcal{G})\bigr).
\]
\end{define}

The $\gamma$-element, when it exists, is unique, and its
existence gives split injectivity of the assembly map with any
separable coefficient $\mathcal G$-$C^*$-algebra $D$
\cite[Theorem 4.2]{tu97}. The image of the assembly map is the subgroup of
$K_*(D\rtimes_r\mathcal G)$ fixed by the descended action of
$\gamma$, induced by the reduced descent of
$\gamma\otimes_{C_0(B)}1_D$. Therefore the Baum--Connes conjecture
with coefficients is equivalent to this action being the identity
for every such $D$. If in fact $\gamma=1$, we say that
$\mathcal G$ has the strong Baum--Connes property.
Let us discuss some examples.

\begin{ex}
Consider a transformation groupoid $\mathcal G=B\rtimes G$ with a locally compact group \( G \) and suppose that $G$ has a
$\gamma$-element $\gamma_G$, factored through a proper
$G$-$C^*$-algebra $A_G$ as in Definition~\ref{def:gamma-element}.
The external Kasparov product gives a factorisation through the
proper $B\rtimes G$-algebra $C_0(B)\otimes A_G$, with
\[
\beta_{B\rtimes G} = 1_{C_0(B)}\otimes_\C\beta_G \qquad
\alpha_{B\rtimes G} = 1_{C_0(B)}\otimes_\C\alpha_G \qquad
\gamma_{B\rtimes G} = 1_{C_0(B)}\otimes_\C\gamma_G . \]
In particular, $\gamma_G=1$ implies $\gamma_{B\rtimes G} = 1$ for every $G$-space $B$.
\end{ex}

\begin{ex}
We specialise the preceding example to $G=\Z$. Its proper
coefficient algebra is $C_0(\R)$, with $\Z$ acting by translation.
The odd classes
\[
\alpha\in KK_1^{B\rtimes\Z}(C_0(B\times\R),C_0(B)),\qquad
\beta\in KK_1^{B\rtimes\Z}(C_0(B),C_0(B\times\R))
\]
are represented by the unbounded Kasparov modules
$(C_0(B)\otimes L^2(\R),-i\partial_x)$ and $(C_0(B\times\R),x)$,
respectively. The Dirac--Bott calculation gives
\[
\beta\otimes_{C_0(B\times\R)}\alpha=1_{C_0(B)},\qquad
\alpha\otimes_{C_0(B)}\beta=1_{C_0(B\times\R)};
\]
see \cite[Section 5.1 and Theorems 5.3 and 5.9]{kaspinv},
restricting the translation action from $\R$ to $\Z$.
Thus $B\rtimes\Z$ has $\gamma=1$.
\end{ex}

\subsection{Continuous families of manifolds}
\label{subsec:continuous-families}

In order to find a generality suitable for the methods of
noncommutative geometry and the Baum--Connes conjecture, we shall
allow the base $B$ of a family to be a locally compact Hausdorff topological space.
We use continuous families of manifolds in the sense of Paterson
\cite[Definition 1]{patersoncf}, with smooth dependence in the fibre
variables and continuous dependence in the base variables.

\begin{define}
\label{def:continuous-family}
Let $Z$ and $B$ be locally compact Hausdorff second countable spaces and
$p:Z\to B$ a continuous open surjection. We say that $p:Z\to B$ is a
\emph{continuous family of manifolds} if there is a covering $(U_i)_{i\in I}$
of $Z$ by open sets and charts $(\phi_i)_{i\in I}$, homeomorphisms from
$U_i$ to open subsets of $B\times\R^k$ with
$\pi_B\circ\phi_i=p|_{U_i}$, such that on overlaps
\[
\phi_i\circ\phi_j^{-1}(b,x)=(b,\varphi_{ij}(b,x)),
\]
where $\varphi_{ij}$ is smooth in $x$ and all its derivatives in $x$,
including order zero, are jointly continuous in $(b,x)$.
Such a collection $(U_i,\phi_i)_{i\in I}$ will be called a
$C^{0,\infty}$-atlas for $p:Z\to B$.
\end{define}

Two atlases are compatible if their union is a $C^{0,\infty}$-atlas.
We shall tacitly fix a $C^{0,\infty}$-atlas for each continuous family
and write $Z_b:=p^{-1}(b)$ for the smooth fibre over $b$.
All our constructions are independent of the choice among compatible
$C^{0,\infty}$-atlases.

A locally trivial bundle of smooth manifolds whose transition maps
satisfy the same derivative-continuity condition is a continuous
family. Properness of a family means that its map $p$ is proper.

The reader should note that a continuous family is a foliated space
in the sense of \cite[Chapter 2, Definition 2.1]{mooreschochet}:
the family charts define a foliated-space structure whose leaves
are the connected components of the fibres.

\begin{remark}
\label{eherremar}
By \cite[Remark 7.3]{emersonmeyer}, a proper continuous family of manifolds is locally trivial over $B$, with compact smooth fibres and $C^{0,\infty}$-trivialisations.
When $Z$ and $B$ are smooth manifolds and $p$ is a proper submersion, this also follows from the Ehresmann fibration theorem.
\end{remark}

We next define a $C^{0,\infty}$-morphism $(f,g)$ between two
continuous families $p:Z\to B$ and $p':Z'\to B'$.
A $C^{0,\infty}$-morphism $(f,g)$ consists of continuous maps
$f:Z\to Z'$ and $g:B\to B'$ with $p'\circ f=g\circ p$,
subject to an additional $C^{0,\infty}$ regularity condition
that we shall explain. In family charts the map $f$ has the form
\[
(b,x)\longmapsto (g(b),f_{ij}(b,x)),
\]
where all derivatives of $f_{ij}$ in $x$ are jointly continuous.
For $B'$ a point this defines a $C^{0,\infty}$-function with values
in a smooth manifold. We write $C^{0,\infty}(Z)$ for the scalar-valued
functions and $C_c^{0,\infty}(Z)$ for those with compact support in $Z$.

We can define the notion of a $C^{0,\infty}$-vector bundle
$E\to Z$ as a topological vector bundle with local trivialisations
whose transition functions are $C^{0,\infty}$ in family charts.
We can define the space $C^{0,\infty}(Z,E)$ of
$C^{0,\infty}$-sections as the sections with this regularity.
A $C^{0,\infty}$-embedding is a morphism
which is a homeomorphism onto its image and restricts to a smooth
embedding on each fibre; its image is an embedded $C^{0,\infty}$-submanifold.

Every finite-rank topological complex vector bundle over $Z$ admits
a $C^{0,\infty}$-structure, unique up to $C^{0,\infty}$-isomorphism.
After embedding the bundle in a trivial separable Hilbert bundle,
a sufficiently close $C^{0,\infty}$ self-adjoint approximation of
its continuous projection gives a spectral projection near $1$.
Uniqueness follows by approximating a continuous bundle isomorphism
closely enough to preserve invertibility. This is the smoothing
argument of \cite[Proposition 2.16]{mooreschochet}, using the
partitions of unity of \cite[Proposition 2.8]{mooreschochet}.

On a continuous family $p:Z\to B$, we can define the vertical,
or fibrewise, tangent bundle $T_vZ\to Z$ by gluing the coordinate
tangent spaces with the matrices $D_x\varphi_{ij}$.
Its dual $T_v^*Z$ is the vertical cotangent bundle. Both are
$C^{0,\infty}$-vector bundles. We also have a vertical exterior derivative
\[
\mathrm{d}_v:C^{0,\infty}(Z)\to C^{0,\infty}(Z,T_v^*Z),
\]
defined in the obvious way in an atlas, by differentiation in the
fibre variables. The vertical exterior derivative extends by the
graded Leibniz rule to a linear map
$\mathrm{d}_v:C^{0,\infty}(Z,\wedge^jT_v^*Z)
\to C^{0,\infty}(Z,\wedge^{j+1}T_v^*Z)$ for any $j$.
In the special case that $Z$ and $B$ are smooth manifolds and $p$ is
a smooth submersion, this is the usual vertical exterior derivative, and
\[
T_vZ=\ker(Dp)\subseteq TZ,\qquad
T_v^*Z=(T_vZ)^*=T^*Z/(T_vZ)^\perp,
\]
where $(T_vZ)^\perp$ denotes the annihilator. By the ``easy direction''
of the Frobenius theorem, $T_vZ$ is an involutive subbundle, since
it comes from the foliation of $Z$ into the fibres $Z_b=p^{-1}(b)$.

We now refine the notion of a groupoid action to a
$C^{0,\infty}$-action on continuous families of manifolds.

\begin{define}
\label{def:family-action}
Let $\mathcal{G}\rightrightarrows B$ be a groupoid as in
Subsection~\ref{subsec:groupoids}. A $C^{0,\infty}$-action on a
continuous family $p:Z\to B$ is a continuous groupoid action with
anchor $p$ for which the map
\[
\mathsf{s}^*Z\to \mathsf{r}^*Z,\qquad
(\gamma,z)\longmapsto(\gamma,\gamma z),
\]
is a $C^{0,\infty}$-isomorphism of continuous families over
$\mathcal{G}^{(1)}$. Thus each morphism induces a diffeomorphism
$Z_{\mathsf{s}(\gamma)}\to Z_{\mathsf{r}(\gamma)}$, and its derivatives and the
derivatives of its inverse vary continuously in the family charts.
\end{define}

Here $\mathsf{s}^*Z=\mathcal{G}{}_{\mathsf{s}}\times_pZ$ and
$\mathsf{r}^*Z=\mathcal{G}{}_{\mathsf{r}}\times_pZ$ are pullback families over the morphism space.

\subsubsection{$C^{0,\infty}$-groupoids}
\label{section:c-zero-infty-groupoids}

For the purposes of pseudodifferential calculus in families, we also make use of a notion similar to that of a Lie groupoid but in the $C^{0,\infty}$-category of families. We state the definition here, and return to the main example below. To distinguish $C^{0,\infty}$-groupoids from the groupoids used above to encode dynamics, we shall denote $C^{0,\infty}$-groupoids by letters such as $\mathcal{T}$ while keeping $\mathcal{G}$ for groupoids, e.g. $B\rtimes G$ where $G\curvearrowright B$ is a group action.

\begin{define}
Let $p:Z\to B$ be a continuous family of manifolds. A
$C^{0,\infty}$-groupoid over this family is a topological groupoid
$\mathcal{T}\rightrightarrows Z$ with
$p\circ \mathsf{r}=p\circ \mathsf{s}:\mathcal{T}\to B$ carrying a continuous-family
structure, such that the structure maps are $C^{0,\infty}$-morphisms
over $B$ and $\mathsf{r},\mathsf{s}$ restrict to submersions on each fibre over $B$.
The composable-pair space is given its induced family structure.

An action of $\mathcal{G}$ on $\mathcal{T}$ by
$C^{0,\infty}$-automorphisms is an action on the family
$\mathcal{T}\to B$ in the sense of Definition~\ref{def:family-action}
which makes all the groupoid structure maps $\mathcal G$-equivariant.
\end{define}

Beware that a $C^{0,\infty}$-groupoid is not the same as a continuous family groupoid in the sense of \cite[Definition 3]{patersoncf}.

\begin{ex}
A $C^{0,\infty}$-vector bundle $E\to Z$ forms a
$C^{0,\infty}$-groupoid over the family $Z\to B$, with range and
source both the bundle projection and composition given by addition.
\end{ex}

\begin{ex}
The groupoid
\[
Z\times_pZ=\{(z_1,z_2):p(z_1)=p(z_2)\}\rightrightarrows Z
\]
is a $C^{0,\infty}$-groupoid over $B$. Its range and source are
$\mathsf{r}(z_1,z_2)=z_1$ and $\mathsf{s}(z_1,z_2)=z_2$, and its product is
\[
(z_1,z_2)(z_2,z_3)=(z_1,z_3).
\]
A $C^{0,\infty}$-action on $Z$ induces the diagonal action on
$Z\times_pZ$ by $C^{0,\infty}$-automorphisms.
\end{ex}

\subsection{Families of contact manifolds}
\label{familysection}

\begin{define}
\label{familycontactdef}
A family of contact manifolds is a continuous family of manifolds $p:Z\to B$ equipped with a nowhere-vanishing vertical $1$-form $\theta\in C^{0,\infty}(Z; T^*_vZ)$ such that the vertical $2$-form 
$$\omega:=\mathrm{d}_v\theta\in C^{0,\infty}(Z,\wedge^{2}T_v^*Z)$$ 
is non-degenerate on $\ker(\theta)\subseteq T_vZ$. 

We use the notation $(p:Z\to B,\theta)$ for a family of contact manifolds. We call $\theta$ the family of contact forms. If $p$ is proper, we say that $(p:Z\to B,\theta)$ is a proper family of contact manifolds. 
\end{define}

When $p:Z\to B$ is a smooth submersion between smooth manifolds,
the next proposition shows that the vertical exterior derivative of $\theta$ can also be computed from a
$1$-form on the total space $Z$.

\begin{prop}
\label{verticalljnda}
If $p:Z\to B$ is a submersion between two smooth manifolds and we set $T_vZ=\ker(Dp)\subseteq TZ$ then, whenever $\theta\in C^\infty(Z; T^*_vZ)$ is a vertical $1$-form lifting to $\tilde{\theta}\in C^\infty(Z; T^*Z)$, the vertical $2$-form $\mathrm{d}\tilde{\theta}|_{T_vZ}\in C^\infty(Z; \wedge^2 T^*_vZ)$ coincides with $\omega$ from Definition \ref{familycontactdef} and is independent of lift $\tilde{\theta}\in C^\infty(Z; T^*Z)$.
\end{prop}

\begin{proof}
It suffices to show that if $\alpha$ is a $1$-form on $Z$ annihilating $T_vZ$ then $\mathrm{d}\alpha$ annihilates $T_vZ$. This follows from Cartan's formula,
$$\mathrm{d}\alpha(X,Y)=X(\alpha(Y))-Y(\alpha(X))-\alpha([X,Y]) , $$
and the fact that $T_vZ$ is involutive.
\end{proof}

\begin{prop}
Let $(p:Z\to B,\theta)$ be a family of contact manifolds and $b\in B$. We write $\iota_b:Z_b\hookrightarrow Z$, $\theta_b:=\iota_b^*\theta$ and $\omega_b:=\iota_b^*\omega$. Then $(Z_b,\theta_b)$ is a contact manifold with $\omega_b=\mathrm{d}\theta_b\equiv \iota_b^*\mathrm{d}_v\theta$, and with $Z_b$ compact if $p$ is proper.
\end{prop}

We write 
$$H_v:=\ker(\theta)\subseteq T_vZ$$
for the fibrewise contact direction. By construction, $H_v$ has corank $1$ in $T_vZ$ and for each $b\in B$, $\iota_b^*H_v\subseteq TZ_b$ is the contact direction of $(Z_b,\theta_b)$. Moreover, $\omega$ induces a symplectic form on $H_v$.

There is a distinguished section $R$ of $T_vZ$ transversal to $H_v$, analogously defined to the Reeb vector field, defined as the unique section such that $\theta(R)=1$ and $\omega(R,X)=0$ for all sections $X$ of $T_vZ$.

Recall that for a symplectic form $\omega$, an adapted complex structure $J$ is a complex structure such that $g(v,w):= \omega(v,Jw)$ defines an inner product. Any two components in the data $(\omega,J,g)$ uniquely determine the third.

\begin{define}
An adapted complex structure on a family of contact manifolds $(p:Z\to B,\theta)$ is a complex structure $J_v$ on $H_v$ adapted to $\omega$. 
\end{define}

We note that for each $b\in B$, the adapted complex structure $\iota_b^*J_v$ elevates $(Z_b,\theta_b)$ to an almost CR-manifold.

\begin{define}
Let $(p:Z\to B,\theta)$ and $(p':Z'\to B',\theta')$ be two families of contact manifolds and $(f,g):(p:Z\to B)\to (p':Z'\to B')$ a $C^{0,\infty}$-morphism. Let $J_v$ and $J_v'$ be adapted complex structures on $(p:Z\to B,\theta)$ and $(p':Z'\to B',\theta')$, respectively.
\begin{enumerate}
\item We say that $(f,g)$ is a family of contactomorphisms if each fibre map $f_b:Z_b\to Z'_{g(b)}$ is a diffeomorphism and $D_vf$ maps $\ker \theta$ onto $\ker \theta'$. If, in fact, $f^*\theta'=\theta$ we say that $(f,g)$ is strict.
\item If $(f,g)$ is a family of contactomorphisms such that $D_vf$ is complex linear with respect to $J_v$ and $J_v'$, respectively, we say that $(f,g)$ is a family of CR-morphisms.
\item If $(f,g)$ is a family of contactomorphisms such that $D_vf$ is isometric with respect to the inner products defined from $J_v$ and $J_v'$, respectively, we say that $(f,g)$ is a family of isometric contactomorphisms.
\end{enumerate}
\end{define}

We clearly have that a coorientation-preserving family of isometric contactomorphisms is a family of CR-morphisms, because such contactomorphisms are compatible with both the symplectic and metric structure and therefore also the complex structure. The difference lies in that a family of CR-morphisms can rescale the symplectic structure, and need not be isometric. Similarly, a family of CR-morphisms is a family of contactomorphisms.

\subsubsection{Groupoid actions}

\begin{define}
\label{groupoidequicont}
Let $\mathcal{G}\rightrightarrows B$ be a groupoid as in Subsection~\ref{subsec:groupoids} and $(p:Z\to B,\theta)$ a family of contact manifolds. We say that $(p:Z\to B,\theta)$ is a $\mathcal{G}$-equivariant family of contact manifolds if it is equipped with a $C^{0,\infty}$-action of $\mathcal{G}$ such that for any $\gamma\in \mathcal{G}$, the diffeomorphism
$$\gamma:Z_{\mathsf{s}(\gamma)}\to Z_{\mathsf{r}(\gamma)}$$
is a contactomorphism.

We say that $\mathcal{G}$ preserves a CR-structure defined from an adapted complex structure $J_v$ on $(p:Z\to B,\theta)$ if for any $\gamma$, $\gamma:Z_{\mathsf{s}(\gamma)}\to Z_{\mathsf{r}(\gamma)}$ is CR-preserving. If for any $\gamma$, the map $\gamma:Z_{\mathsf{s}(\gamma)}\to Z_{\mathsf{r}(\gamma)}$ is isometric for the metric induced from $J_v$, we say that $\mathcal{G}$ acts by isometric contactomorphisms.
\end{define}

\begin{ex}
\label{exprot3}
We return to our prototypical Example \ref{exprot} (see also Example \ref{exprot2}). An equivariant family of contact manifolds for $\mathcal{G}=B\rtimes G$ is by definition a family of contact manifolds $(p:Z\to B,\theta)$ such that there is an action of $G$ on $Z$ as $C^{0,\infty}$-morphisms with the property that  the family map $p:Z\to B$ is $G$-equivariant and for $g\in G$, the fibrewise Jacobian $D_vg:T_vZ\to T_vZ$ preserves $H_v$. In other words, for any $b\in B$ and $g\in G$, the smooth maps
$$g:Z_b\to Z_{gb}$$
are contactomorphisms. Note that given an adapted complex structure $J_v$, $\mathcal{G}$ acts CR-preserving/by isometric contactomorphisms if and only if the fibrewise Jacobian $D_vg:T_vZ\to T_vZ$ preserves $J_v$/is isometric on $H_v$.

We note also that if $(p:Z\to B,\theta)$ is a $B\rtimes G$-equivariant family of contact manifolds then, for any $g\in G$, we have that $g^*\theta=a_g\theta$ for some $a_g\in C^{0,\infty}(Z,\R^\times)$. By construction, $G\ni g\mapsto a_g\in  C^{0,\infty}(Z,\R^\times)$ satisfies the cocycle identity 
$$a_{gg'}=(g')^*(a_g)a_{g'}.$$
We have that $g^*\omega=a_g\omega+\mathrm{d}_va_g\wedge \theta$ and as $2$-forms on $H_v$:
$$g^*\omega|_{H_v}=a_g\omega|_{H_v}.$$
If $B\rtimes G$ acts CR-preservingly, the action is by isometric contactomorphisms if and only if $a_g=1$ for all $g\in G$. (For one-dimensional fibres the equivalence need not hold, since $H_v=0$ and isometry on $H_v$ is automatic.) 
\end{ex}

\begin{prop}
\label{adlkandoknda}
Suppose that $(p:Z\to B,\theta)$ is a $\mathcal G$-equivariant
family of contact manifolds and the action preserves coorientation.
If the action on $Z$ is proper, there is a positive
$b\in C^{0,\infty}(Z)$ and an adapted complex structure $J_v$
on $(p:Z\to B,b\theta)$ such that $b\theta$ and $J_v$ are
$\mathcal G$-invariant.
\end{prop}

\begin{proof}
Since $\mathcal{G}$ acts properly, there is a continuous cut-off function
$c$, by \cite[Section 1.7]{tu97}; using bump functions in family charts,
we can choose $c\in C^{0,\infty}(Z)$.
Averaging the transported contact forms against $c$ will, since they all
have the same kernel and coorientation, give a
$\mathcal G$-invariant form $b \theta$ with positive $b\in C^{0,\infty}(Z)$.

We can, starting from any metric $g_0$ on $H_v$, average against
$c$ to obtain a $\mathcal G$-invariant metric $g_1$.
With respect to $g_1$, we define the skew-adjoint morphism
$A_\omega$ by $\omega(v,w)=g_1(v,A_\omega w)$, now with
$\omega=\mathrm d_v(b\theta)|_{H_v}$. Since $\omega$ is
nondegenerate, $-A_\omega^2$ is positive and invertible. We can in
particular define the adapted complex structure $J_v$ on $H_v$
and the metric $g$ from the polar decomposition:
\[
J_v=-A_\omega(-A_\omega^2)^{-1/2},\qquad
 g(v,w)=\omega(v,J_vw)=g_1(v,(-A_\omega^2)^{1/2}w).
\]
These are invariant, and $g$ is positive definite. Thus $J_v$ is
adapted and the action is by isometric contactomorphisms.
\end{proof}

\begin{ex}
\label{twofull3}
We return also to Examples \ref{twofull} and \ref{twofull2}, of the full equivalence relation $R_{\{1,2\}}$ on $\{1,2\}$. An $R_{\{1,2\}}$-equivariant family of contact manifolds $(p:Z\to \{1,2\},\theta)$ consists of a smooth contact manifold $(Z,\theta)$ with an open partition $(Z,\theta)=(Z_1,\theta_1)\dot{\cup}(Z_2,\theta_2)$ and a choice of a contactomorphism $\chi:Z_1\to Z_2$. 

If $\chi$ preserves coorientation, Proposition~\ref{adlkandoknda}
gives an $R_{\{1,2\}}$-invariant contact form and adapted complex structure.
Indeed, pick an adapted complex structure $J_2$ on
$(Z_2,\theta_2)$ and use the contact form
$\chi^*\theta_2\dot\cup\theta_2$ and complex structure
$J_v:=\chi^*J_2\dot\cup J_2$.
\end{ex}

\subsubsection{Examples}

We have already seen examples of general approaches to constructing families of contact manifolds and groupoid actions thereon in Examples \ref{exprot3} and \ref{twofull3}. Let us give some more explicit examples.

\begin{ex}[Quaternionic Hopf Fibration]
\label{ex:QHopf}
We now define a family of contact manifolds of the form \((Sp_1\to S^{4n+3}\to \mathbb{P}^n(\mathbb{H}),\mathcal{H})\). Endow \(S^{4n+3}\subset\mathbb{H}^{n+1}\) with the round metric obtained from \(\mathbb{H}^{n+1}\). In this way \(S^{4n+3}\) admits a natural \(3\)-Sasaki structure. Let \(\mathcal{V} = \ker(D\pi)\subset TS^{4n+3}\) denote the vertical tangent bundle and define \(\mathcal{H}_{\text{3-Sas}} = \mathcal{V}^\perp\) to be the orthogonal complement, with respect to the round metric. Since \(\mathcal{V}\) is \(Sp_1\) invariant, so is \(\mathcal{H}_{\text{3-Sas}}\). Hence we find a unique connection one form \(\omega\in \Omega^1(S^{4n+3},\mathfrak{sp}_1)\), such that 
\[\mathcal{H}_\text{3-Sas}=\ker\omega,\qquad \omega(X^\vee)=X, \qquad \text{and}\qquad r^*_g\omega=\text{Ad}_{g^{-1}}\circ\omega,\]
for all fundamental vector fields \(X^\vee\) and \(g\in Sp_1\). Each of the associated Sasaki structures in \(S^{4n+3}\) can be realized as \(\eta_\xi:=\xi\circ \omega\in \Omega^1(S^{4n+3})\) for \(\xi \in \mathfrak{sp}^*_1\setminus \{0\}\). In particular this defines a contact structure in \(S^{4n+3}\).

We now want to construct a contact form on \(S^3\cong Sp_1\) from the Maurer--Cartan form \(\mu_{Sp_1}\), which will be equivalent to the standard contact structure of \(S^3\). We compose \(\eta_\xi:=\xi\circ \mu_{Sp_1}\in \Omega^1(Sp_1)\) to get a one-form. We compute that, for \(X,Y\in\mathfrak{sp}_1\), viewed as left-invariant vector fields,
\[\text{d}(\xi\circ \mu_{Sp_1})(X,Y)=\mathcal{L}_X(\xi\circ\mu_{Sp_1}(Y))-\mathcal{L}_Y(\xi\circ\mu_{Sp_1}(X))-\xi\circ\mu_{Sp_1}([X,Y]).\]
From the Maurer--Cartan equation we get 
\begin{multline*}
\text{d}\eta_\xi(X,Y)=\text{d}(\xi\circ \mu_{Sp_1})(X,Y) = \xi\circ \text{d} \mu_{Sp_1}(X,Y) \\
= -\frac{1}{2}\xi([\mu_{Sp_1},\mu_{Sp_1}](X,Y))=-\xi([X,Y]).
\end{multline*}
Under the (non-canonical) identification (for a choice of \(p\in Z_b\)) 
\[\Phi_p:Sp_1\to Z_b \qquad g\mapsto p\cdot g, \] 
the connection one form \(\omega|_{Z_b}\) pulls back to the Maurer-Cartan form 
\[\Phi^*_p(\omega|_{Z_b})=\mu_{Sp_1}.\] 
Therefore the distribution \(\mathcal{H}=\ker(\eta_\xi)\cap T(Z_b)\) restricts precisely to the contact distribution \(H=\ker(\xi\circ \mu_{Sp_1})\) under the identification \(\Phi_p\). We conclude that the quaternionic Hopf fibration $S^{4n+3}\to \mathbb{P}^n(\mathbb{H})$ is a family of contact manifolds.
    
The group $GL_{n+1}(\mathbb{H})$ acts on $S^{4n+3}$ by identifying $S^{4n+3}=(\mathbb{H}^{n+1}\setminus \{0\})/\R_+$ and the action descends to $\mathbb{P}^n(\mathbb{H})$. The $GL_{n+1}(\mathbb{H})$-action induces a natural action on the family of contact manifolds $S^{4n+3}\to \mathbb{P}^n(\mathbb{H})$ of the Lie groupoid $\mathbb{P}^n(\mathbb{H})\rtimes GL_{n+1}(\mathbb{H})$. 
 \end{ex}

\begin{ex}[Prequantum \(S^1\)-bundles over Abelian varieties]
\label{preadadin}
A complex torus \(T_\tau\) is an Abelian variety if and only if it is projective. The Kodaira embedding theorem gives a sufficient condition for when this is the case and the ample line bundle is precisely a prequantum line bundle, by which the associated principal \(S^1\)-bundle inherits a natural contact structure. We denote the Siegel half space by 
\[\mathfrak{H}_g = \{\tau\in M_{g}(\mathbb{C}): \, \tau=\tau^t, \, \mathfrak{Im}\tau>0\}.\]
There is a universal family of principally polarized abelian varieties. Consider \(\mathfrak{H}_g\times\mathbb{C}^g\) with the free, proper and holomorphic action 
\[\mathbb{Z}^{2g}\curvearrowright \mathfrak{H}_g\times\mathbb{C}^g \qquad (m,n)\cdot(\tau,z):=(\tau,z+m+\tau n).\] 
We denote the quotient by \(\mathcal{X}_g = (\mathfrak{H}_g\times\mathbb{C}^g)/\mathbb{Z}^{2g}\). Following \cite{adlerbook}, we refer to $\mathcal{X}_g$ as the universal family. The quotient map is given by 
\[\pi: \mathcal{X}_g\to \mathfrak{H}_g \qquad [\tau,z]\mapsto \tau.\]
The fiber over \(\tau\) is \(\pi^{-1}(\tau)\cong \mathbb{C}^g/(\mathbb{Z}^g+\tau\mathbb{Z}^g)=T_\tau\). Write \(z=x+\tau y\) in the marked real coordinates
\((x,y)\in\mathbb{R}^{2g}/\mathbb{Z}^{2g}\). On each fibre the standard
principal polarization is represented by the Kähler form
\[
\omega_\tau
=\sum_{j=1}^g \mathrm{d}x_j\wedge\mathrm{d}y_j
=\frac{i}{2}\sum_{j,k=1}^g
  \bigl((\operatorname{Im}\tau)^{-1}\bigr)_{jk}\,
  \mathrm{d}z_j\wedge\mathrm{d}\bar z_k .
\]
The constructed bundle is a holomorphic family of symplectic manifolds. Moreover, since the Kähler classes represent principal polarizations, these fibers are prequantizable. We want to construct a smooth family of contact manifolds in a similar fashion.  Consider the trivial holomorphic line bundle
\[\mathfrak{H}_g\times \mathbb{C}^g\times \mathbb{C}\to\mathfrak{H}_g\times \mathbb{C}^g \]
and define an action of \(\mathbb{Z}^{2g}\) by
\[(m,n)\cdot(\tau,z,\zeta):=(\tau,z+m+\tau n,\exp(-\pi i(n^t\tau n+2n^t z))\zeta),\]
using the factor of automorphy. We define 
\[\mathcal{L}_g = (\mathfrak{H}_g\times\mathbb{C}^g \times \mathbb{C})/\mathbb{Z}^{2g},\] 
with projection map 
\[p:\mathcal{L}_g\to \mathcal{X}_g \qquad [\tau,z,\zeta] \mapsto [\tau,z].\]
Each fiber \((\pi\circ p)^{-1}(\tau)=\mathcal{L}_g|_\tau\) is the total space of the prequantum line bundle over \(T_\tau\). The unit circle bundle \(q:\mathcal{P}_g\to\mathcal{X}_g\) of \(\mathcal{L}_g^*\) gives a family \(\pi\circ q:\mathcal{P}_g\to\mathfrak{H}_g\), whose fiber \(P_\tau\) is the total space of the prequantum \(S^1\)-bundle over \(T_\tau\). We can also define $\mathcal{P}_g$ as the manifold
$$\mathcal{P}_g = (\mathfrak{H}_g\times H_{2g+1})/\Gamma,$$
where $H_{2g+1}$ denotes the $2g+1$-dimensional Heisenberg group and $\Gamma\subseteq H_{2g+1}$ the standard lattice.

The Chern connection of \(\mathcal{L}_g\), for a Hermitian metric with the fibrewise prequantum curvature, defines an \(S^1\)-invariant form \(\Theta\in \Omega^1(\mathcal{P}_g)\), normalised so that 
\[\iota_R\Theta=1, \qquad \mathcal{L}_R\Theta=0, \qquad \text{and}\qquad \text{d}(\Theta|_{P_\tau})=(q|_{P_\tau})^*\omega_\tau,\]
where \(R\in \mathfrak{X}(\mathcal{P}_g)\) denotes the period-one generator of the \(S^1\)-action \(u\mapsto e^{2\pi it}u\). We define 
\[\mathcal{H} = \ker(\Theta)\subset T\mathcal{P}_g.\] 
By construction \(\mathcal{H}\cap TP_\tau\) restricts to a contact distribution on each fiber, which coincides with the canonical contact distribution of the prequantum \(S^1\)-bundle of the fiber.

We have that $(\mathcal{P}_g\to \mathfrak{H}_g,\Theta)$ is a family of contact manifolds. The fibres can be identified with the nilmanifold $H_{2g+1}/\Gamma$. The base space $\mathfrak{H}_g$ carries a natural action of the Lie group 
$$Sp_g(\R):=\{A\in M_{2g}(\R): A \mbox{  preserves the standard symplectic form on $\R^{2g}$}\}.$$
In fact, $\mathfrak{H}_g$ is $Sp_g(\R)$-equivariantly diffeomorphic to the Riemannian symmetric space $Sp_g(\R)/U(g)$. By \cite[Proposition 5.3.1]{zel97}, the action of the theta subgroup $Sp_g^\theta(\Z)\subseteq Sp_g(\Z)$, which preserves $\Gamma$, lifts to $\mathcal{P}_g$ by contactomorphisms, making the projection map $\mathcal{P}_g\to \mathfrak{H}_g$ $Sp_g^\theta(\Z)$-equivariant. We conclude that $(\mathcal{P}_g\to \mathfrak{H}_g,\Theta)$ is a family of contact manifolds equivariant for the étale groupoid $\mathfrak{H}_g\rtimes Sp_g^\theta(\Z)$.
\end{ex}

\begin{remark}
Example \ref{preadadin} can be abstracted to a smooth symplectic fibration
\(S\to B\) equipped with a Hermitian line bundle \(L\to S\) and a
unitary connection whose curvature restricts to \(-i\omega_b\) on
each fibre \(S_b\), as shown in \cite{erfclem}. Its associated prequantum \(S^1\)-bundle
\(Z\to S\) gives a smooth family of contact manifolds \(Z\to B\).
More generally, if \(S\to B\) is a continuous family of manifolds
equipped with a fibrewise symplectic form, a
Hermitian line bundle and a
fibrewise unitary connection satisfying the same curvature condition,
its associated prequantum \(S^1\)-bundle \(Z\to S\) gives a
continuous family \(Z\to B\) of contact manifolds.
\end{remark}

\section{Filtered geometry and analysis in families}\label{sec:filtered-families}

In this section we will describe the geometric features we use and
derive from a continuous family of manifolds. We work at this level
of generality to indicate the width of potential applications and then
turn to families of contact manifolds in Section~\ref{sec:szego-dirac}.

Throughout this section, we will consider a continuous family of manifolds $p:Z\to B$,
with a $C^{0,\infty}$-action of a locally compact Hausdorff groupoid $\mathcal G\rightrightarrows B$.
For the purposes of pseudodifferential calculus in families, we also make use of the $C^{0,\infty}$-groupoids of Subsubsection \ref{section:c-zero-infty-groupoids}, which to distinguish them from the groupoids used to encode dynamics, we shall denote by letters such as $\mathcal{T}$.

\subsection{Filtered families and their osculating and tangent groupoids}
\label{sec:filtered}

\begin{define}
\label{define:filtered-family}
A \emph{filtration} of a continuous family of manifolds \( p:Z\to B \) is a filtration of $C^{0,\infty}$-subbundles
$$0\subseteq \mathcal{F}^{1}\subseteq \mathcal{F}^2\subseteq \cdots \subseteq \mathcal{F}^{r-1}\subseteq \mathcal{F}^r= T_vZ,$$
such that
\[
[C^{0,\infty}(Z,\mathcal{F}^j),C^{0,\infty}(Z,\mathcal{F}^k)]
\subseteq C^{0,\infty}(Z,\mathcal{F}^{j+k}),
\]
where we write $\mathcal{F}^0=0$ and $\mathcal{F}^\ell=T_vZ$ for $\ell\ge r$.
We call $r$ the \emph{depth} of the filtration.
A continuous family equipped with a filtration we call a \emph{filtered family}.
\end{define}

\begin{ex}
As discussed in Subsection \ref{familysection}, families of contact manifolds $(p:Z\to B,\theta)$ come equipped with a distinguished subbundle $H_v\subseteq T_vZ$. This gives us the prototypical example of a filtered family. The filtration, of depth $r=2$, is
$$0\subseteq \mathcal{F}^1=H_v\subseteq \mathcal{F}^2=T_vZ.$$ 
\end{ex}

\begin{remark}
Our Definition \ref{define:filtered-family} is informed by the earlier arXiv versions of \cite{AMY}. A \emph{filtered foliation} on a manifold $Z$ is a regular foliation $\mathcal{F}\subseteq TZ$ and a filtration
$$0\subseteq \mathcal{F}^{1}\subseteq \mathcal{F}^2\subseteq \cdots \subseteq \mathcal{F}^{r-1}\subseteq \mathcal{F}^r=\mathcal{F}\subseteq TZ$$
thereof, such that $[\mathcal{F}^j,\mathcal{F}^k]\subseteq \mathcal{F}^{j+k}$. If $\mathcal{F}=T_vZ$ for a smooth surjective submersion $p:Z\to B$, this filtered foliation is a special case of our filtered families. 

The reader should not confuse the notion of filtered foliation with the \emph{foliated filtrations} used by Cren \cite{cren24}. These latter take the form 
$$0\subseteq T^0Z\subseteq T^{1}Z\subseteq T^2Z\subseteq \cdots \subseteq T^{r-1}Z\subseteq T^rZ= TZ,$$
with $[T^kZ,T^jZ]\subseteq T^{j+k}Z$ for $j,k\geq0$. Here $T^0Z$ is the tangent bundle of the foliation. If this foliation is defined by a smooth surjective submersion $p:Z\to B$ then $T^0Z=T_vZ$ and the induced filtration of $TZ/T_vZ$ is transverse to the fibres. It is not a filtration of the family $p$ in the sense of Definition~\ref{define:filtered-family}, which requires a longitudinal filtration of $T_vZ$.
\end{remark}

\begin{define}
Assume that $p:Z\to B$ is equipped with a filtration $\mathcal{F}^\bullet$ as a continuous family of manifolds and that $\mathcal{G}\rightrightarrows B$ is a locally compact Hausdorff groupoid with a $C^{0,\infty}$-action on $Z$. We say that the $\mathcal{G}$-action is filtered if it preserves $\mathcal{F}^j\subseteq T_vZ$ for all $j$.
\end{define}

Suppose that $p:Z\to B$ is a continuous family of manifolds with a $\mathcal G$-invariant filtration $\mathcal F^\bullet$.
The graded $C^{0,\infty}$-bundle 
$$\mathrm{gr}(\mathcal{F}^\bullet):=\bigoplus_j \mathcal{F}^j/\mathcal{F}^{j-1} $$
is (non-canonically) isomorphic to $T_vZ$ and has a fibrewise graded Lie algebra structure induced by the Lie bracket $[\cdot,\cdot]$ of vector fields. We use the notation 
$$\mathfrak{t}_H\mathcal{F}=(\mathrm{gr}(\mathcal{F}^\bullet), [\cdot,\cdot],0),$$
for the bundle of graded nilpotent Lie algebras with anchor map \( 0 \). Fibrewise over $B$, it is the Lie algebroid of the osculating groupoid. Using the Baker--Campbell--Hausdorff formula we can integrate $\mathfrak{t}_H\mathcal{F}$ to a $C^{0,\infty}$-groupoid
$$T_H\mathcal{F}\rightrightarrows Z,$$
which is the fibre bundle $\mathrm{gr}(\mathcal{F}^\bullet)$ equipped with the fibrewise structure of a graded Lie group. 

If $\mathcal{G}\rightrightarrows B$ is a groupoid with a filtered $C^{0,\infty}$-action on $Z$, there is a natural structure on $\mathrm{gr}(\mathcal{F}^\bullet)$ as a $\mathcal{G}$-equivariant vector bundle that integrates to an action of $\mathcal{G}$ on $T_H\mathcal{F}$ as $C^{0,\infty}$-automorphisms.

\begin{ex}
We return to the prototypical example of a family of contact manifolds $(p:Z\to B,\theta)$. In this case, 
$$\mathfrak{t}_H\mathcal{F}=H_v\oplus T_vZ/H_v,$$
and each fibre of $\mathfrak{t}_H\mathcal{F}$ over $Z$ is a Heisenberg Lie algebra. Indeed, if we choose a Reeb field $R\in T_vZ$ defined from $\theta(R)=1$ and $\omega(R,X)=0$ for all $X$, the Lie bracket on $H_v\oplus T_vZ/H_v\cong H_v\oplus \R R$ is by Cartan's formula given by
$$[(X,aR),(Y,bR)]=(0,-\omega(X,Y)R).$$
In this example, a $C^{0,\infty}$-action of a groupoid $\mathcal{G}\rightrightarrows B$ on $Z$ is filtered if and only if $\mathcal{G}$ acts by contactomorphisms.
\end{ex}

We can now define the relevant generalisation, to our setting, of Connes's tangent groupoid \cite{bigredbook}, utilising more recent advances by Debord-Skandalis \cite{debordskand}, van Erp-Yuncken \cite{vanerpyunckengroup}, and Mohsen \cite{mohsendef}.

\begin{define}[cf. van Erp-Yuncken \cite{vanerpyunckengroup}]
The parabolic tangent groupoid of a filtered family is the groupoid
$$\mathbb{T}_H\mathcal{F}\rightrightarrows Z\times [0,\infty),$$
which as a set theoretical groupoid is given by 
$$\mathbb{T}_H\mathcal{F}= (T_H\mathcal{F}\times \{0\}) \sqcup (Z\times_p Z\times (0,\infty)) ,$$
and its $C^{0,\infty}$-structure is obtained analogously to \cite[Section 8]{vanerpyunckengroup} from a $C^{0,\infty}$-splitting $S:\mathrm{gr}(\mathcal{F}^\bullet)\to T_vZ$ and a connection $\nabla_\mathcal{F}$ on $T_vZ$ preserving the grading induced by $S$. 
\end{define}

To be somewhat more precise, let $U\subseteq T_vZ$ be a symmetric open neighbourhood of the zero section on which $(x,w)\mapsto(\mathrm{exp}_{\nabla_\mathcal{F}}(w)x,x)$ is defined and injective. The \(C^{0,\infty}\) structure on $\mathbb{T}_H\mathcal{F}$ is determined by declaring $Z\times_p Z\times (0,\infty)\subseteq \mathbb{T}_H\mathcal{F}$ an open embedded \(C^{0,\infty}\) submanifold and the map to $\mathbb{T}_H\mathcal{F}$, defined on
\[
\{(x,v,t)\in T_H\mathcal{F}\times[0,\infty):(x,S\delta_t(v))\in U\}
\]
by
$$(x,v,t)\longmapsto
\begin{cases}
(x,v,0), \; &t=0,\\
(\mathrm{exp}_{\nabla_\mathcal{F}}(-S\delta_t(v))x,x,t), \; &t>0,
\end{cases}$$
a \(C^{0,\infty}\) diffeomorphism onto its open image. Here,
$\delta_t:T_H\mathcal F\to T_H\mathcal F$ is the dilation of the
graded bundle $T_H\mathcal F\cong\mathrm{gr}(\mathcal F^\bullet)$.
With $x$ as the range, the chart for $t>0$ is
$(x,\mathrm{exp}_{\nabla_\mathcal F}(S\delta_t(v))x,t)$.
The minus sign in the displayed chart makes the product at $t=0$
agree with the Baker--Campbell--Hausdorff formula for the Lie bracket
of vector fields; cf.~\cite[Section~3]{davehallerheat}.
These charts also give the $C^{0,\infty}$ \emph{zoom action}
$\mathsf z$ of $\R_+$, defined by
$$\mathsf{z}_\lambda:(x,v,0)\mapsto (x,\delta_\lambda(v),0)\qquad\text{and}\qquad \mathsf{z}_\lambda:(x,y,t)\mapsto (x,y,\lambda^{-1}t),$$
for $\lambda>0$.

The filtered $\mathcal G$-action extends to $\mathbb T_H\mathcal F$
by $C^{0,\infty}$-automorphisms fixing $t$. The coordinate argument
of \cite[Lemma~9.15]{choiponge} applies to
$\mathsf{s}^*Z\to\mathsf{r}^*Z$ and its inverse: in Carnot
coordinates, Taylor's formula shows that the rescaled maps extend
at $t=0$ to their associated-graded derivatives, with all vertical
derivatives jointly continuous in $t$ and the family parameters.

\subsection{The longitudinal Heisenberg calculus on filtered families}
\label{subsec:longitudinal-calculus}

\subsubsection{The calculus and its cosymbols}
\label{subsec:calculus-cosymbols}

We shall need a longitudinal Heisenberg calculus in families to best
describe Szeg\H{o} operators in families, and in order to describe
the contact degree in families. The reader can find more details on
Heisenberg calculus for families of contact manifolds in \cite{erfclem},
although we work in a somewhat more general setting needed for index theoretical considerations.

We start by extending the relevant notions from \cite{vanerpyuncken}
to the setting of $C^{0,\infty}$-groupoids.

\begin{define}
Consider a $C^{0,\infty}$-groupoid $\mathcal T\rightrightarrows Z$ over
the continuous family $p:Z\to B$. An $\mathsf{r}$-fibred distribution is a
continuous $C^{0,\infty}(Z)$-linear map
\[
u:C^{0,\infty}(\mathcal T)\to C^{0,\infty}(Z),
\]
where the module structure on the domain is defined by pullback along
$\mathsf{r}$. Its distributional support is required to be proper over $Z$ under
$\mathsf{r}$. An $\mathsf{s}$-fibred distribution is defined in the same way using $\mathsf{s}$.
We write $\mathcal E'_{\mathsf{r},\mathsf{s}}(\mathcal T)$ for the distributions fibred for
both maps, with support proper under both $\mathsf{r}$ and $\mathsf{s}$.
\end{define}

We view elements of $\mathcal E'_{\mathsf{r},\mathsf{s}}(\mathcal T)$ as density-valued distributions. Under convolution,
$\mathcal E'_{\mathsf{r},\mathsf{s}}(\mathcal T)$ forms a $*$-algebra with
two-sided $*$-ideal $C_p^{0,\infty}(\mathcal T)$ of properly supported
smooth kernels \cite[Sections 2.3--2.4]{vanerpyuncken}.
The zoom action on $\mathbb T_H\mathcal F$ acts by pushforward on
$\mathcal E'_{\mathsf{r},\mathsf{s}}(\mathbb T_H\mathcal F)$.

\begin{define}
For $m\in\mathbb C$, let
$\pmb\Psi_H^m(Z/B)\subseteq
\mathcal E'_{\mathsf{r},\mathsf{s}}(\mathbb T_H\mathcal F)$ be the space of properly
supported distributions $\pmb T$ with fibrewise conormal singularities
along the unit space, continuous in the family parameter in the
conormal topology, and such that, for every $\lambda>0$,
\[
\mathsf{z}_{\lambda*}\pmb T-\lambda^m\pmb T
\in C_p^{0,\infty}(\mathbb T_H\mathcal F).
\]
The conormal topology is generated, in exponential family charts,
by the symbol seminorms of \cite[Corollary 45]{vanerpyuncken} for full
symbols of order $\operatorname{Re}(m)$, homogeneous terms cut off
near zero, and lower-order remainders at their respective orders,
together with the $C^{0,\infty}$ seminorms for smooth kernels away
from the units.
\end{define}

When parameter-dependent operators or symbols agree modulo terms of order $r$, their differences are understood to depend continuously on all parameters in the topology of order $r$, with locally uniform estimates. The parameters include groupoid elements and homotopy parameters. ``Modulo lower order'' means order $m-\delta$, for some fixed $\delta>0$, where $m$ is the original order.

We have evaluation maps
\begin{align*}
\mathrm{ev}_t:\pmb\Psi_H^m(Z/B)
&\to\mathcal E'_{\mathsf{r},\mathsf{s}}(Z\times_pZ) \qquad (t>0), \\
\mathrm{ev}_0:\pmb\Psi_H^m(Z/B)
&\to\mathcal E'_{\mathsf{r},\mathsf{s}}(T_H\mathcal F).
\end{align*}
We write $\Psi_H^m(Z/B)$ for the image of $\mathrm{ev}_1$ and
$\widetilde\Sigma_H^m(Z/B)$ for the image of $\mathrm{ev}_0$, and set
\[
\Sigma_H^m(Z/B)=
\widetilde\Sigma_H^m(Z/B)/C_p^{0,\infty}(T_H\mathcal F).
\]
The operator and cosymbol topologies are the image and quotient topologies.
With vector-bundle coefficients, the operators in
$\Psi_H^m(Z/B,E,F)$ act from sections of $E$ to sections of $F$.

By standard considerations
\cite[Lemmas 32 and 36, Corollary 33; Proposition 37 and Corollary 38]{vanerpyuncken},
we have a short exact sequence
\begin{equation}
\label{adnaodjn}
0\to\Psi_H^{m-1}(Z/B)
\to\Psi_H^m(Z/B)
\xrightarrow{\sigma_H^m}\Sigma_H^m(Z/B)
\to0,
\end{equation}
where
\[
\sigma_H^m(\mathrm{ev}_1\pmb T)
=\mathrm{ev}_0\pmb T+C_p^{0,\infty}(T_H\mathcal F).
\]

The standard composition, adjoint, and asymptotic completeness
properties carry over and $\Psi_H^*(Z/B)$ forms a calculus
\cite[Theorem 49, Proposition 50 and Theorem 59]{vanerpyuncken}.
Orders add under composition, principal cosymbols multiply and the
formal adjoint has order $\bar m$. Its smoothing ideal is
\cite[Corollary 53]{vanerpyuncken}
\[
\Psi_H^{-\infty}(Z/B):=\bigcap_{m\in\mathbb R}\Psi_H^m(Z/B)
=C_p^{0,\infty}(Z\times_pZ).
\]

If $\mathcal{G}\rightrightarrows B$ is a groupoid with a filtered $C^{0,\infty}$-action on $Z$, there is an induced action of $\mathcal{G}$ on $\mathbb{T}_H\mathcal{F}$ by isomorphisms of the pulled-back families. There is, therefore, an induced action of $\mathcal{G}$ on $\Psi^m_H(Z/B)$, $\tilde{\Sigma}_H^m(Z/B)$, and $\Sigma_H^m(Z/B)$ making the exact sequence \eqref{adnaodjn} equivariant.

The Rockland criterion below extends the pointwise and smooth local
results of \cite[Lemmas 3.9 and 3.10]{davehaller} to continuous families.

\begin{theorem}
\label{rokckclad}
Let $p:Z\to B$ be a filtered family and let
$T\in\Psi_H^m(Z/B,E,F)$. The following are equivalent:
\begin{enumerate}
\item There exists $R\in\Psi_H^{-m}(Z/B,F,E)$ such that
$1-RT\in\Psi_H^{-\infty}(Z/B,E)$.
\item There exists $R\in\Psi_H^{-m}(Z/B,F,E)$ such that
$1-RT\in\Psi_H^{-1}(Z/B,E)$.
\item There exists $b\in\Sigma_H^{-m}(Z/B,F,E)$ such that
$b\sigma_H^m(T)=1$.
\item For every $z\in Z$ and every nontrivial irreducible unitary
representation $\pi$ of the osculating group at $z$, the operator
\[
\pi(\sigma_{H,z}^m(T)):\mathcal H_\pi^\infty\otimes E_z
\to\mathcal H_\pi^\infty\otimes F_z
\]
is injective.
\end{enumerate}
\end{theorem}

\begin{proof}
    The implication from \((1)\) to \((2)\) is immediate from the inclusion
\[
\Psi^{-\infty}_H(Z/B,E)\subset\Psi^{-1}_H(Z/B,E).
\]
The other direction follows by iteratively reducing the order of the error and using the asymptotic completeness of the calculus.
    To show the equivalence of \((2)\) and \((3)\), let \(R\in \Psi^{-m}_H(Z/B,F,E)\), such that \(1-RT\in \Psi^{-1}_H(Z/B,E)\). Since \(1-RT\in \Psi^{-1}_H(Z/B,E)\), its principal cosymbol \(\sigma^0_H(1-RT)=0\). The cosymbol map preserves products, thus \(\sigma^{-m}_H(R)\sigma^m_H(T)=1.\)
    For the converse direction, let \(b\in \Sigma_H^{-m}(Z/B,F,E)\), such that \(b\sigma_H^m(T)=1\). The surjectivity of the cosymbol map guarantees an \(R\in \Psi^{-m}_H(Z/B,F,E) \), with \(\sigma_H^{-m}(R)=b\). Then \(RT\in \Psi_H^0(Z/B,E)\) and \(\sigma^0_H(1-RT)=1-b\sigma^m_H(T)=0\). By the exactness of the short exact sequence, \(1-RT\in \Psi^{-1}_H(Z/B,E)\). The equivalence of (3) and (4) is proven just as in \cite[Lemmas 3.9 and 3.10, (36)--(37)]{davehaller} using an openness argument.
\end{proof}

\begin{define}
If $T\in \Psi^m_H(Z/B,E,F)$ satisfies any of the conditions of Theorem \ref{rokckclad}, we say that $T$ satisfies the Rockland condition. If both $T$ and $T^*$ satisfy the Rockland condition, we say that $T$ is $H$-elliptic. 
\end{define}

\begin{remark}
Note that condition (3) of Theorem \ref{rokckclad} ensures that $T$ is $H$-elliptic if and only if there exists a $b\in \Sigma^{-m}_H(Z/B,F,E)$ such that $b=\sigma^m_H(T)^{-1}$ which holds if and only if for any $z\in Z$ and unitary, irreducible, nontrivial representation $\pi$ of $T_H\mathcal{F}_z$ the operator 
$$\pi(\sigma^m_{H,z}(T)):\mathcal H_\pi^\infty\otimes E_z\to \mathcal H_\pi^\infty\otimes F_z,$$
is bijective \cite[Definition 3.8 and Lemma 3.9]{davehaller}.
\end{remark}

\begin{lemma}
\label{order-reduction-mod-smoothing-and-exact}
For every $s\in\mathbb R$ there exist properly supported operators
$\Lambda_s\in\Psi_H^s(Z/B,E)$ and
$\Lambda'_s\in\Psi_H^{-s}(Z/B,E)$ such that
\[\Lambda_s\Lambda'_s-1 \qquad \text{and} \qquad \Lambda'_s\Lambda_s-1 \]
are smoothing. The operators can be chosen formally self-adjoint and injective
on compactly supported distributional sections on each fibre. If \( p: Z \to B \) is proper, one can find $\Lambda_s$ and $\Lambda_s^{-1}\in\Psi_H^{-s}(Z/B,E)$ such that
\[
\Lambda_s\Lambda_s^{-1}=1=\Lambda_s^{-1}\Lambda_s.
\]
\end{lemma}

\begin{proof}
Choose local invertible cosymbols $a_j$ of order $s/4$ and a
subordinate partition of unity. By the Rockland criterion, the cosymbol
\[
a=\sum_j\rho_j a_j^*a_j\in\Sigma_H^{s/2}(Z/B,E)
\]
is invertible.
Lift $a$ to $A$ and choose a two-sided parametrix $B$. Let
\[
\Lambda_s=A^*A+ (BA-1)^* (BA-1) \qquad \text{and} \qquad
\Lambda'_s=BB^*+ (BA-1) (BA-1)^*.
\]
The operators $\Lambda_s\Lambda'_s-1$ and $\Lambda'_s\Lambda_s-1$
are smoothing. If $\Lambda_su=0$ for a compactly
supported distribution on $Z_b$, the parametrix makes $u$ smooth and
\[
0=\langle\Lambda_su,u\rangle_{L^2}
=\langle Au,Au\rangle_{L^2}+\langle (BA-1) u, (BA-1) u\rangle_{L^2}.
\]
Thus $Au= (BA-1) u=0$ and $u=BAu- (BA-1)u=0$. The adjoint argument, using that
$(BA-1)^*=A^*B^*-1$, gives injectivity of $\Lambda'_s$;
compare \cite[Lemma 3.13]{davehaller}.

Now suppose that \( p : Z \to B \) is proper and choose $\Lambda_s$ and $\Lambda'_s$ as before. Put
$F:=\Lambda_s\Lambda'_s=1+S$ with $S$ smoothing. On compact
fibres, injectivity of $\Lambda_s\Lambda'_s $ and $(\Lambda_s\Lambda'_s)^*$ and Fredholmness make $\Lambda_s\Lambda'_s$
invertible \cite[Corollary 3.12 and Lemma 3.13]{davehaller}.
Local Neumann inversion gives a continuous inverse, and
\[
\begin{aligned}
(\Lambda_s\Lambda'_s)^{-1}-1&=-(\Lambda_s\Lambda'_s - 1)\\
&\quad +(\Lambda_s\Lambda'_s - 1)(\Lambda_s\Lambda'_s)^{-1}(\Lambda_s\Lambda'_s - 1)
\end{aligned}
\]
shows that its correction is $C^{0,\infty}$ smoothing.
Thus
\[
\Lambda_s^{-1}=\Lambda'_s (\Lambda_s\Lambda'_s)^{-1}\in\Psi_H^{-s}(Z/B,E);
\]
injectivity proves both inverse identities, and the local inverses
agree on overlaps by uniqueness.
\end{proof}

\subsubsection{Local $L^2$ and Sobolev analysis}
\label{subsec:local-family-analysis}

We now turn to studying the analytic features of the longitudinal
Heisenberg calculus which will be needed in order to construct
$KK$-cycles. We consider a filtration $\mathcal F^\bullet$ of the
continuous family $p:Z\to B$ and write $\Psi_H^*(Z/B)$ for its
longitudinal Heisenberg calculus introduced above.

We write $\mathcal D'(Z/B,E)$ for continuous families of
fibrewise distributional sections, with the strong distribution
topology in family charts, and $\mathcal E'_c(Z/B,E)$ for the
compactly supported ones, with the inductive-limit topology over
fixed supports.

We will fix a positive fibrewise $C^{0,\infty}$ volume density $\mu$ and a
Hermitian $C^{0,\infty}$ vector bundle $E\to Z$. The density and
Hermitian structure induce a $C_0(B)$-valued inner product on
$C_c^{0,\infty}(Z,E)$ by
\begin{equation}
\label{alnlajdnggg}
\langle f,g\rangle(b):=
\int_{p^{-1}(b)}\langle f(z),g(z)\rangle_E\,\mu_b(z).
\end{equation}

\begin{define}
The space $L^2(Z/B,E)$ is the Hilbert $C_0(B)$-module completion of
$C_c^{0,\infty}(Z,E)$ with respect to \eqref{alnlajdnggg}.
\end{define}

We remark that, locally in $Z$, $L^2(Z/B,E)$ does not depend on the choice of fibrewise density and Hermitian structure. If $Z$ is compact, $L^2(Z/B,E)$ is, as a vector space, independent of fibrewise density and Hermitian structure. We also note that $L^2(Z/B,E)\subseteq \mathcal{D}'(Z/B,E)$ and that the $C^{0,\infty}_c(Z)$-action on $L^2(Z/B,E)$ extends by continuity to a representation $C_0(Z)\to \mathrm{End}_{C_0(B)}^*(L^2(Z/B,E))$.

\begin{ex}
For a cooriented contact family $(p:Z\to B,\theta)$ with fibres of
dimension $2n+1$, the natural fibrewise volume form we will use is
\[
\mu=\theta\wedge(\mathrm{d}_v\theta)^{\wedge n},
\]
calling it the Popp volume form.
\end{ex}

Suppose that the action of \( \mathcal{G} \) lifts to a
unitary $C^{0,\infty}$-action on $E$. For $\gamma\in\mathcal G$, let
$L_\gamma:E_x\to E_{\gamma x}$ denote its lift, and
define a groupoid cocycle by
\[
c_\mu(\gamma,y)=
\frac{d(\gamma_*\mu_{\mathsf{s}(\gamma)})}{d\mu_{\mathsf{r}(\gamma)}}(y)
\]
at $y\in p^{-1}(\mathsf{r}(\gamma))$.
The induced continuous unitary action on $L^2$ is
\[
(V_\gamma f)(y):=
c_\mu(\gamma,y)^{1/2}
L_\gamma\bigl(f(\gamma^{-1}y)\bigr).
\]

We write
\[
L^2_c(Z/B,E):=C_c^{0,\infty}(Z)L^2(Z/B,E),
\]
with its locally convex inductive-limit topology over compact supports,
and
\[
L^2_{\mathrm{loc}}(Z/B,E):=
\{u\in\mathcal D'(Z/B,E):\chi u\in L^2(Z/B,E)
\text{ for every }\chi\in C_c^{0,\infty}(Z)\},
\]
with the topology given by the seminorms $\|\chi u\|_{L^2}$.
These spaces inherit the \( \mathcal{G} \)-action just described.

\begin{prop}
\label{local-l2-family}
Let $T\in\Psi_H^m(Z/B,E,F)$. If $\operatorname{Re}(m)\leq0$,
$T$ extends to a continuous $C_0(B)$-linear map
\[
T:L^2_c(Z/B,E)\to L^2_{\mathrm{loc}}(Z/B,F).
\]
For $\chi,\chi'\in C_c^{0,\infty}(Z)$, the operator
$\chi T\chi'$ is bounded and adjointable from $L^2(Z/B,E)$ to $L^2(Z/B,F)$.
If $\operatorname{Re}(m)<0$ then $\chi T\chi'$ is $C_0(B)$-compact.
\end{prop}

The same conclusions hold for compactly supported continuous cutoffs,
by inserting smooth cutoffs equal to one on their supports.

\begin{proof}
After localising $\chi T\chi'$ in family charts, the estimates in
\cite[Proposition 3.7(a)]{davehaller}, using
\cite[Corollary 45]{vanerpyuncken}, are uniform on compact
parameter sets. Continuity on smooth sections therefore implies
strong continuity of the localised operators and their formal
adjoints, proving boundedness and adjointability.

For negative order, cutting out a shrinking neighbourhood of the
diagonal approximates $\chi T\chi'$ in norm by compactly supported
smooth-kernel families, uniformly in the base parameter by Schur's
estimate, as in \cite[Proposition 3.7(b)]{davehaller}. These families
are $C_0(B)$-compact, as is their norm limit.
\end{proof}

\begin{define}
For real $s$, we define the compactly supported Sobolev space
\[
W^s_{H,c}(Z/B,E):=
\{u\in\mathcal E'_c(Z/B,E):Tu\in L^2_{\rm loc}(Z/B,E)
\quad \forall T\in\Psi_H^s(Z/B,E)\}
\]
and the local Sobolev space
\[
W^s_{H,\mathrm{loc}}(Z/B,E):=
\{u\in\mathcal D'(Z/B,E):\chi u\in W^s_{H,c}(Z/B,E) \quad \forall \chi\in C_c^{0,\infty}(Z)\}.
\]
\end{define}

\begin{lemma}
\label{inneredppadk}
For real $s$, choose the properly supported, injective order-reduction operator
$\Lambda_s$ of Lemma \ref{order-reduction-mod-smoothing-and-exact}. Then
\[
W^s_{H,c}(Z/B,E)
=\{u\in\mathcal E'_c(Z/B,E):\Lambda_su\in L^2_{\rm c}(Z/B,E)\}.
\]
This space is a pre-Hilbert $C_0(B)$-module with inner product
\[
\langle u,v\rangle_s:=
\langle\Lambda_su,\Lambda_sv\rangle_{L^2}.
\]
\end{lemma}

\begin{proof}
One inclusion follows from the definition. Conversely, write
$\Lambda'_s\Lambda_s=1+R_s$ with $R_s$ smoothing. For
$T\in\Psi_H^s(Z/B,E)$,
\[
Tu=T\Lambda'_s\Lambda_su-TR_su\in L^2(Z/B,E)
\]
by Proposition~\ref{local-l2-family} and the smoothing remainder;
proper support keeps both terms compactly supported.

Since $\Lambda_s$ commutes with functions pulled back from $B$,
the inner product is $C_0(B)$-linear; it is sesquilinear and positive
definite by injectivity of $\Lambda_s$.
\end{proof}

We write $W_H^s(Z/B,E)$ for the Hilbert-module completion in the
inner product defined by the chosen $\Lambda_s$.

The unitary action of $\mathcal G$ on $L^2(Z/B,E)$ induces continuous,
possibly non-unitary, actions on $W^s_{H,c}(Z/B,E)$ and
$W^s_{H,\mathrm{loc}}(Z/B,E)$. When Sobolev completions are used
equivariantly, we assume invariant inner products.

If the action is proper, we choose a nonnegative cutoff
$h\in C^{0,\infty}(Z)$ as in Proposition~\ref{adlkandoknda},
normalised by
$\int_{\mathsf r^{-1}(p(z))}h(\gamma^{-1}z)^2\,d\lambda^{p(z)}(\gamma)=1$,
and define
\[
\langle u,v\rangle_s^{\mathcal G}(b):=
\int_{\mathsf r^{-1}(b)}
\bigl\langle\Lambda_s(hV_{\gamma^{-1}}u_b),
\Lambda_s(hV_{\gamma^{-1}}v_b)\bigr\rangle_{L^2(Z_{\mathsf s(\gamma)},E)}
\,d\lambda^b(\gamma).
\]
On each fixed compact support, the averaged norm is equivalent to
$\|\Lambda_su\|_{L^2}$, by the local Sobolev estimates and the cutoff
identity. Properness ensures continuity, and Haar invariance makes
the action unitary on the completion.

\begin{prop}
\label{sobolev-local-family}
Let $T\in\Psi_H^m(Z/B,E,F)$ and let $s,t\in\mathbb R$ with
$s\geq t+\operatorname{Re}(m)$. Then $T$ extends to a continuous
$C_0(B)$-linear map
\[
T:W^s_{H,c}(Z/B,E)\to
W^t_{H,\mathrm{loc}}(Z/B,F).
\]
\end{prop}

\begin{proof}
After localisation, apply Proposition~\ref{local-l2-family} to
$\Lambda_tT\Lambda'_s$, of order $m+t-s$, and use the smoothing
parametrix defects of Lemma~\ref{order-reduction-mod-smoothing-and-exact}.
\end{proof}

\subsubsection{Global analysis and Fredholm theory for compact families}
\label{subsec:compact-family-analysis}

We now assume that $Z$ is compact.

For compact $Z$, two positive densities and Hermitian structures have
uniformly bounded comparison factors. Thus the underlying $L^2$
space is independent of these choices as a vector space, with
equivalent norms.

\begin{lemma}
\label{sobolev-compact-completeness}
Assume that $Z$ is compact. For real $s$, the space $W^s_{H,c}(Z/B,E)$ is already complete for
the inner product of Lemma \ref{inneredppadk}, provided
$\Lambda_s$ is chosen with the exact inverse of Lemma
\ref{order-reduction-mod-smoothing-and-exact}. Consequently it agrees with
$W_H^s(Z/B,E)$.
\end{lemma}

\begin{proof}
Exact order reduction identifies the space isometrically with
$L^2(Z/B,E)$; compactness of $Z$ makes every support compact.
When the inner product is averaged, its norm is equivalent to the
original norm, so the space remains complete.
\end{proof}

\begin{prop}
\label{fabulous}
Let $Z$ be compact, let $E,F\to Z$ be Hermitian
$C^{0,\infty}$ vector bundles, and take $s,t\in\mathbb R$ with
$s\geq t+\operatorname{Re}(m)$. Every
$P\in\Psi_H^m(Z/B,E,F)$ defines a bounded and adjointable
$C(B)$-linear operator
\[
P:W_H^s(Z/B,E)\to W_H^t(Z/B,F).
\]
If $s>t+\operatorname{Re}(m)$, this operator is $C(B)$-compact.
The operator depends continuously on $P$ in the calculus topology.
\end{prop}

\begin{proof}
Choose exact order reductions on $E$ and $F$ and put
$T:=\Lambda_tP\Lambda_s^{-1}$. Its order is $m+t-s$, with
nonpositive real part. Compactness of $Z$ allows cutoffs equal to one
in Proposition \ref{local-l2-family}; hence $T$ is bounded and
adjointable on the $L^2$ modules, and compact if the inequality is
strict. The maps $\Lambda_s$ and $\Lambda_t$ are unitary for the
chosen Sobolev inner products. For $u\in W_H^s(Z/B,E)$,
\[
\Lambda_t(Pu)=(\Lambda_tP\Lambda_s^{-1})(\Lambda_su)
=T(\Lambda_su)\in L^2(Z/B,F).
\]
Thus $Pu\in W_H^t(Z/B,F)$. The operators $P$ and $T$ are
unitarily equivalent, as in the diagram
\[
\begin{tikzcd}
W_H^s(Z/B,E)\arrow[r,"P"]\arrow[d,"\Lambda_s"']&
W_H^t(Z/B,F)\arrow[d,"\Lambda_t"]\\
L^2(Z/B,E)\arrow[r,"T"]&L^2(Z/B,F).
\end{tikzcd}
\]
Hence
\[ \|P\|_{\mathbb B(W_H^s(Z/B,E),W_H^t(Z/B,F))}
=\|T\|_{\mathbb B(L^2(Z/B,E),L^2(Z/B,F))} , \]
which shows that \( P \) is bounded and adjointable.
\end{proof}

\begin{theorem}
\label{fredfabulous}
Let $p:Z\to B$ be a filtered family with $Z$ compact,
and let $E,F\to Z$ be Hermitian $C^{0,\infty}$ vector bundles.
An operator $T\in\Psi_H^m(Z/B,E,F)$ defines a $C(B)$-linear
Fredholm operator
\[
T:W_H^s(Z/B,E)\to
W_H^{s-\operatorname{Re}(m)}(Z/B,F)
\]
for some real $s$ if and only if it does so for every real $s$, if
and only if it is $H$-elliptic.
\end{theorem}

\begin{proof}
Put $r=\operatorname{Re}(m)$. If $T$ is $H$-elliptic, choose
a parametrix $R\in\Psi_H^{-m}(Z/B,F,E)$ such that
\[
1-RT\in\Psi_H^{-\infty}(Z/B,E),\qquad
1-TR\in\Psi_H^{-\infty}(Z/B,F).
\]
Proposition~\ref{fabulous} makes $T$ and $R$ bounded and
adjointable between $W_H^s(Z/B,E)$ and $W_H^{s-r}(Z/B,F)$.
Since smoothing operators have arbitrary negative order,
\[
\begin{aligned}
1-RT&:W_H^s(Z/B,E)\to W_H^s(Z/B,E),\\
1-TR&:W_H^{s-r}(Z/B,F)\to W_H^{s-r}(Z/B,F)
\end{aligned}
\]
are compact. Thus $R$ is an inverse modulo compact operators
for every real $s$.

Conversely, if $T$ is Fredholm for some $s$ then
$A=\Lambda_{s-r}T\Lambda_s^{-1}$ is Fredholm on $L^2$, as are the
order-zero products $A_b^*A_b$ and $A_bA_b^*$. On
positive-dimensional fibres these products are $H$-elliptic by
\cite[Corollary 7.17, Proposition 9.9 and Remark 9.10]{ewertfiltered},
using matrix algebras and corners for bundle coefficients.
Their represented operators are therefore injective, giving the
Rockland conditions for $A$ and $A^*$. Since the order-reduction
cosymbols are invertible, these conditions transfer to $T$ and its
formal adjoint, so Theorem~\ref{rokckclad} gives $H$-ellipticity.
On zero-dimensional fibres the conditions are vacuous.
\end{proof}

The following result follows from Proposition~\ref{fabulous} and
Theorem~\ref{fredfabulous} by the usual parametrix argument, as in
the standard elliptic case \cite[Chapter 1]{shubinbook}.
Regularity and Fredholmness of the bounded transform are proved
as in \cite[Theorem A.8(iii) and Proposition A.10]{mohsenindex}.

\begin{cor}
\label{unbounded-fredholm-family}
Let $T\in\Psi_H^m(Z/B,E,F)$ be $H$-elliptic with
$\operatorname{Re}(m)>0$, and assume $Z$ compact. Then $T$, initially defined on $C^{0,\infty}(Z,E)$, has a closure
that is a densely defined regular $C(B)$-linear Fredholm operator
\[
T:L^2(Z/B,E)\dashrightarrow L^2(Z/B,F)
\]
with domain $W_H^{\operatorname{Re}(m)}(Z/B,E)$. Its adjoint is
the closure of the formal adjoint, with domain
$W_H^{\operatorname{Re}(m)}(Z/B,F)$.
\end{cor}

\subsection{Deformation groupoids and Poincar\'{e} duality}
\label{subsec:deformation-duality}

We now turn to studying a couple of other deformation groupoids, related to the tangent groupoid.
These will allow us to define a series of mappings on $K$-theory.
We are mainly concerned with them for families of contact manifolds, but much of it extends to filtered families. Throughout this subsection, we consider
a filtered family $p:Z\to B$ on which there is a filtered $C^{0,\infty}$-action of $\mathcal G$.

\subsubsection{The adiabatic deformation of the osculating groupoid}
\label{subsec:general-deformation}

\begin{define}
\label{def:osculating-adiabatic}
Following Nistor \cite{nistoradadein}, the adiabatic
deformation of the osculating groupoid is
\[
A_H\mathcal{F}:=
\bigl(\operatorname{gr}(\mathcal{F}^\bullet)\times\{0\}\bigr)
\sqcup\bigl(T_H\mathcal{F}\times(0,\infty)\bigr)
\rightrightarrows Z\times[0,\infty).
\]
The zero fibre is the associated-graded bundle with \emph{additive}
group law. Its family structure is obtained from the fibrewise exponential map.
\end{define}

To be somewhat more precise, the exponential chart into $A_H\mathcal F$ is
\[
(x,v,t)\longmapsto
\begin{cases}
(x,v,0),&t=0,\\
(x,\exp(tv),t),&t>0,
\end{cases}
\qquad v\in\operatorname{gr}(\mathcal{F}^\bullet)_x.
\]
In these coordinates the group law is
$t^{-1}\operatorname{BCH}(tv,tw)=v+w+\frac{t}{2}[v,w]+\cdots$,
which tends to addition at zero. The action at zero is the
associated-graded action.

Its evaluation maps are
\[
\mathrm{ev}_t:C^*(A_H\mathcal F|_{[0,1]})\to
\begin{cases}
C_0(\operatorname{gr}(\mathcal F^\bullet)^*),&t=0,\\
C^*(T_H\mathcal F),&t\in(0,1].
\end{cases}
\]
The zero algebra is identified by fibrewise Fourier transform,
with convention
$\widehat a(\xi)=\int e^{i\langle\xi,v\rangle}a(v)\,dv$,
and carries the dual associated-graded action. 
The next result extends work of Nistor \cite{nistoradadein} to 
our equivariant setting.

\begin{prop}
\label{lem:osculating-evaluation}
Suppose that each quotient bundle $\mathcal F^j/\mathcal F^{j-1}$
admits a continuous $\mathcal G$-invariant inner product. Then the map
$\mathrm{ev}_0:C^*(A_H\mathcal F|_{[0,1]})\to
C_0(\operatorname{gr}(\mathcal F^\bullet)^*)$ admits a $\mathcal G$-equivariant completely positive
contractive section. Both $[\mathrm{ev}_0]$ and $[\mathrm{ev}_1]$
are invertible in $KK^{\mathcal G}$.
\end{prop}

\begin{proof}
Once we have constructed the required $\mathcal G$-equivariant
completely positive contractive section of $\mathrm{ev}_0$,
$[\mathrm{ev}_0]$ is invertible in $KK^{\mathcal G}$ by equivariant
semisplit excision \cite{legall99}. Indeed, the kernel $C_0((0,1])\otimes C^*(T_H\mathcal F)$
of $\mathrm{ev}_0$ is equivariantly contractible
under $f(t)\mapsto f(ut)$, $u\in[0,1]$, with $f(0)=0$.

We suppose, without loss of generality, that each quotient bundle $\mathcal F^j/\mathcal F^{j-1}$ has constant rank. (The general case follows by direct sums over the possible tuples
of ranks, since the quotient ranks are locally constant and $\mathcal G$-invariant.)
We then choose Euclidean spaces $V_j$ of dimension
$\operatorname{rank}(\mathcal F^j/\mathcal F^{j-1})$, and put
$V=\bigoplus_{j=1}^rV_j$ and $K=\prod_jO(V_j)$. Define
\[
X=\left\{\beta\in\operatorname{Hom}(\Lambda^2V,V):
\begin{array}{l}
\beta(V_i,V_j)\subseteq V_{i+j}\ \text{for all }i,j,\\
\beta\text{ satisfies the Jacobi identity}
\end{array}\right\},
\]
where $V_k=0$ for $k>r$, and give $X$ the subspace topology.
These polynomial conditions make $X$ closed, and $K$ acts by change
of basis. The graded orthonormal frame bundle $P\to Z$ gives a
$K$-equivariant map $P\to X$ by expressing the fibrewise Lie brackets
in those frames.

For each bracket \(\beta\in X\), the Baker–Campbell–Hausdorff formula makes \(V\) into a simply connected nilpotent group \(G_\beta\).
The algebras $C^*(G_{t\beta})$, indexed by $(\beta,t)\in X\times[0,1]$,
form a continuous field by amenability
\cite[Theorem 5.5 and Corollary 5.6]{landsmanramazan}.
Its restriction to $X\times\{0\}$ has algebra of sections
$C_0(X\times V^*)$. Since this quotient is $C_0(X)$-nuclear,
evaluation at zero has an $X\rtimes K$-equivariant completely positive
contractive section by the Choi--Effros lifting theorem
\cite[Proposition 6.2(b)]{kasparovskandalis91} and averaging over $K$.

We prove that $[\mathrm{ev}_1]$ is invertible for the family over $X$ by
induction, following \cite[Lemma 3]{nistoradadein}.
For the trivial group family, evaluation on $C_0(X\times[0,1])$
is a homotopy equivalence. The ideals $\bigoplus_{k\ge j}V_k$
define normal subgroups with successive quotients $V_j$, so the
group algebras are iterated twisted crossed products by these
additive groups. The cocycles of these crossed products are determined by the sections
$v\mapsto\exp(v)$ and depend continuously on the bracket and
deformation parameters. At each stage, equivariant stabilisation
\cite[Corollary 3.7]{packerraeburn} allows us to apply the inverse
Connes--Thom classes \cite[Sections 3--5]{kaspinv}, with coefficients
in the Clifford algebra of $V_j$ carrying its orthogonal $K$-action.
Stabilisation and the Connes--Thom products commute with endpoint
evaluation in $KK^{X\rtimes K}$ and with pullback in the bracket
parameter, so invertibility follows by induction.

Finally, we pull the section of $\mathrm{ev}_0$ and the inverse of
$[\mathrm{ev}_1]$ back along $P\to X$ and pass to the quotient
$P/K=Z$. Both are $\mathcal G$-equivariant because the action on
$P$ preserves the bracket map and commutes with $K$.
\end{proof}

To compare the associated-graded and vertical cotangent bundles,
we use the Rees bundle of the filtration.

\begin{define}
\label{def:rees-bundle}
The Rees bundle
$\mathcal R_{\mathcal F}\to Z\times[0,1]$ is defined from the property that its fibre is
$\operatorname{gr}(\mathcal F^\bullet)$ at $t=0$ and its fibres are $T_vZ$ at $t>0$.
Its local frames are $t^j v_j$, where $v_j$ has filtration degree
$j$.
Restriction to the zero
and one fibres of the dual bundle gives the $*$-homo\-morphisms
$\varepsilon_0$ and $\varepsilon_1$ from $C_0(\mathcal R_{\mathcal F}^*)$
to $C_0(\operatorname{gr}(\mathcal F^\bullet)^*)$ and $C_0(T_v^*Z)$,
respectively.
\end{define}

Changes of adapted frame extend continuously at zero
\cite[Section 6]{vanerpyunckengroup}.

If the filtration admits a $\mathcal G$-equivariant splitting
$S:\operatorname{gr}(\mathcal F^\bullet)\to T_vZ$,
the maps $S\delta_t$ at $t>0$ and the identity at $t=0$ trivialise
$\mathcal R_{\mathcal F}$ equivariantly.
The trivialisation makes $\varepsilon_0$ and $\varepsilon_1$ homotopy
equivalences, so
their classes $[\varepsilon_0]$ and $[\varepsilon_1]$ are invertible
in $KK^{\mathcal G}$.

\begin{define}
\label{def:graded-deformation-class}
If the evaluation map \( \mathrm{ev}_0 \) for $A_H\mathcal F|_{[0,1]}$ admits a $\mathcal G$-equivariant completely positive
contractive section, we define the graded deformation class
\[
\psi_{\mathrm{gr}}
= [\mathrm{ev}_0]^{-1} \otimes_{C^*(A_H\mathcal F|_{[0,1]})}[\mathrm{ev}_1]
\in KK_0^{\mathcal G}\bigl( C_0(\operatorname{gr}(\mathcal F^\bullet)^*),C^*(T_H\mathcal F)\bigr).
\]
If, in addition, the filtration admits a $\mathcal G$-equivariant
splitting, we define
\[
\psi=[\varepsilon_1]^{-1}
\otimes_{C_0(\mathcal R_{\mathcal F}^*)}[\varepsilon_0]
\otimes_{C_0(\operatorname{gr}(\mathcal F^\bullet)^*)}
\psi_{\mathrm{gr}}
\in KK_0^{\mathcal G}
\bigl(C_0(T_v^*Z),C^*(T_H\mathcal F)\bigr) .
\]
\end{define}

$\mathcal G$-equivariant splittings form an affine space, making $\psi$ independent of the choice of splitting $S$. In Subsection~\ref{subsec:contact-duality}, the $\mathcal G$-invariant contact form will give the Reeb splitting $T_vZ=H_v\oplus\mathbb R R$.

\subsubsection{Poincar\'{e} duality}
\label{subsec:general-duality}

We now turn to a tool for moving our $K$-homological statements over
to $K$-theoretical statements, where the latter allow for simpler
computations.

The parabolic tangent groupoid has evaluation maps
\[
\mathrm{ev}_t:C^*(\mathbb T_H\mathcal F|_{[0,1]})\to
\begin{cases}
C^*(T_H\mathcal F),&t=0,\\
\mathbb K_{C_0(B)}(L^2(Z/B)),&t\in(0,1].
\end{cases}
\]
The kernel of $\mathrm{ev}_0$ is
$C_0((0,1])\otimes\mathbb K_{C_0(B)}(L^2(Z/B))$, with trivial action
on the cone parameter. As above, a $\mathcal G$-equivariant
completely positive contractive section makes $[\mathrm{ev}_0]$
invertible in $KK^{\mathcal G}$.

The module $L^2(Z/B)$, formed using a positive fibrewise density,
implements the $\mathcal G$-equivariant Morita equivalence
\[
C^*(Z\times_pZ)=\mathbb K_{C_0(B)}(L^2(Z/B))\sim_M C_0(B).
\]
The module is full: every $b\in B$ has a family chart supporting a
section whose fibrewise norm is positive near $b$.

Write $RK_*^{\mathcal G}(A):=KK_*^{\mathcal G}(C_0(B),A)$.
For a $\mathcal G$-$C^*$-algebra $A$, a nondegenerate \( \mathcal{G} \)-equivariant
$*$-homomorphism $C_0(Z)\to ZM(A)$ induces a map
\[
\nu:RK_*^{\mathcal G}(A)\to KK_*^{\mathcal G}(C_0(Z),A).
\]
A cycle $(\mathpzc E,F)$ with the canonical $C_0(B)$-action maps
to the same module and operator with the left action
$f\cdot\xi=\xi f$, where $f\in C_0(Z)$ acts through its central
multiplier action on $A$. For $A=C^*(T_H\mathcal F)$, this is the
central action of functions on the unit space $Z$.

\begin{define}
\label{def:filtered-duality}
If evaluation at zero for $\mathbb T_H\mathcal F|_{[0,1]}$ admits a
$\mathcal G$-equivariant completely positive contractive section,
we define the Poincar\'{e} duality map
\[
PD_H : RK_*^{\mathcal G}(C^*(T_H\mathcal F)) \to KK_*^{\mathcal G}(C_0(Z),C_0(B))
\]
by
\[
PD_H(x) = \nu(x)\otimes_{C^*(T_H\mathcal F)}[\mathrm{ev}_0]^{-1} \otimes_{C^*(\mathbb T_H\mathcal F|_{[0,1]})}[\mathrm{ev}_1] \otimes_{\mathbb K(L^2(Z/B))} [L^2(Z/B)].
\]
We use the notation
\[
PD:RK_*^{\mathcal G}(C_0(T_v^*Z)) \to
KK_*^{\mathcal G}(C_0(Z),C_0(B)),
\]
for the same map constructed from the trivial filtration, when its
evaluation at zero admits such a section.
\end{define}

Yet another groupoid pertinent to our discussion is the adiabatic
deformation of the parabolic tangent groupoid constructed by
van Erp-Yuncken.

\begin{define}
\label{def:tangent-adiabatic}
The adiabatic deformation of the parabolic tangent groupoid is the groupoid
$\mathbb A_H\mathcal F\rightrightarrows Z\times[0,\infty)^2$, with fibres
\[
\mathbb{A}_H\mathcal{F}_{t,s}=
\begin{cases}
Z\times_pZ,&t>0,\ s>0,\\
T_H\mathcal{F},&t=0,\ s>0,\\
T_vZ\text{ with addition},&t>0,\ s=0,\\
\operatorname{gr}(\mathcal{F}^\bullet)\text{ with addition},&t=s=0.
\end{cases}
\]
Its family structure is constructed as in \cite{vanerpyunckengroup}
using the splitting and connection chosen for $\mathbb T_H\mathcal F$.
\end{define}

Its $s=0$ face is the Rees bundle of
Definition~\ref{def:rees-bundle}. On this face, the action is
the derivative action for $t>0$ and the associated-graded action
at $t=0$ \cite[Section 6]{vanerpyunckengroup}.

\begin{theorem}
\label{thm:filtered-duality-compatibility}
Let $p:Z\to B$ be a continuous family with filtration
$\mathcal F^\bullet$ and a filtered $C^{0,\infty}$-action of
$\mathcal G\rightrightarrows B$. Suppose that the filtration admits
a $\mathcal G$-equivariant splitting and also that the maps
\begin{enumerate}
\item \( \mathrm{ev}_0 \) on $C^*(A_H\mathcal F|_{[0,1]})$, with quotient
$C_0(\operatorname{gr}(\mathcal F^\bullet)^*)$;
\item \( \mathrm{ev}_0 \) on $C^*(\mathbb T_H\mathcal F|_{[0,1]})$, with quotient
$C^*(T_H\mathcal F)$;
\item \( \mathrm{ev}_0 \) for the tangent deformation of the trivial
filtration $0\subset T_vZ$, with quotient $C_0(T_v^*Z)$; and
\item restriction to $s=0$ on $C^*(\mathbb A_H\mathcal F|_{[0,1]^2})$,
with quotient $C_0(\mathcal R_{\mathcal F}^*)$
\end{enumerate}
admit $\mathcal G$-equivariant completely positive contractive sections.
Let $\psi$ be the deformation class of
Definition~\ref{def:graded-deformation-class}. Then the diagram
\[
\begin{tikzcd}
RK_*^{\mathcal G}(C_0(T_v^*Z))
\arrow[r,"\otimes_{C_0(T_v^*Z)}\psi"]\arrow[dr,"PD"']&
RK_*^{\mathcal G}(C^*(T_H\mathcal F))\arrow[d,"PD_H"]\\
&KK_*^{\mathcal G}(C_0(Z),C_0(B))
\end{tikzcd}
\]
commutes.
\end{theorem}

\begin{proof}
We write $q_{ij}$ for the corner evaluations of
$C^*(\mathbb A_H\mathcal F|_{[0,1]^2})$, and denote by $d_H$ and $d$ the tangent
deformation classes for $\mathcal F^\bullet$ and the trivial
filtration, with the final product by $[L^2(Z/B)]$ in
Definition~\ref{def:filtered-duality} omitted. Restricting to the faces
gives, in $KK^{\mathcal G}$,
\[
\begin{aligned}
\relax[q_{10}]\otimes_{C_0(T_v^*Z)}[\varepsilon_1]^{-1}
\otimes_{C_0(\mathcal R_{\mathcal F}^*)}[\varepsilon_0]&=[q_{00}],\\
[q_{00}]\otimes\psi_{\mathrm{gr}}\otimes d_H&=[q_{11}],\\
[q_{10}]\otimes d&=[q_{11}].
\end{aligned}
\]
Each identity follows by cancelling the evaluation at zero on the
corresponding face. Since $q_{10}$ factors through the $s=0$
restriction and $\varepsilon_1$, its class is invertible, so we can
cancel it to obtain $\psi\otimes d_H=d$. The homomorphisms
defining $\psi$ are $C_0(Z)$-linear, so naturality of $\nu$, extended
to their inverse classes by cancellation, gives
$\nu(x\otimes\psi)=\nu(x)\otimes\psi$. Multiplying
$\psi\otimes d_H=d$ on the left by $\nu(x)$ and on the right by
$[L^2(Z/B)]$, we therefore obtain $PD_H(x\otimes\psi)=PD(x)$.
\end{proof}

\begin{remark}
\label{rem:filtered-duality-cases}
Suppose that $p:Z\to B$ is proper and the action on $Z$ is proper.
Then the semisplittings required for Definition~\ref{def:filtered-duality}
and Theorem~\ref{thm:filtered-duality-compatibility}, and a
$\mathcal G$-equivariant splitting of $\mathcal F^\bullet$, exist,
and $PD_H$ is an isomorphism for any filtered family.
Openness of $p$ and nilpotence
make the evaluation quotients continuous $C_0(B)$-algebras
with nuclear fibres
\cite[Theorem 5.5 and Corollary 5.6]{landsmanramazan}, hence
$C_0(B)$-nuclear \cite[Proposition 1.3(2)]{blanchard}.
The $C_0(B)$-linear Choi--Effros lifting theorem
\cite[Proposition 6.2(b)]{kasparovskandalis91} supplies completely
positive contractive sections. Since the action is proper and $p$
is a proper surjection, $\mathcal G$ is itself proper, so cutoff
averaging makes these sections $\mathcal G$-equivariant
\cite[Lemma 4.5]{kasparovskandalis91}.
A $\mathcal G$-invariant metric splits the filtration,
Proposition~\ref{lem:osculating-evaluation} makes $\psi$ invertible,
and $PD$ is an isomorphism by
\cite[Proposition 5.1 and Theorem 7.11]{emersonmeyer}.
The commutative diagram of
Theorem~\ref{thm:filtered-duality-compatibility} therefore shows that
$PD_H$ is an isomorphism.

More generally, suppose that $p:Z\to B$ is a proper filtered family
and that $\mathcal G$ has a $\gamma$-element, as in
Definition~\ref{def:gamma-element}.
First, pullback along $q:\mathcal E\mathcal G\to B$ is an isomorphism
on the image of $\gamma$ in each of the two groups
\[
RK_*^{\mathcal G}(C^*(T_H\mathcal F))
\qquad
KK_*^{\mathcal G}(C_0(Z),C_0(B))
\]
(cf.~\cite[Lemma~4.31 and the proof of Theorem~4.39]{emersonmeyer}).
Next, Poincar\'{e} duality for the proper family
$Z\times_B\mathcal E\mathcal G\to\mathcal E\mathcal G$, with its
proper action, is an isomorphism between the two resulting groups
for $\mathcal E\mathcal G\rtimes\mathcal G$, by the first part of
this remark. These maps then define an isomorphism between the
original images of $\gamma$, i.e.
\[
\gamma\,RK_*^{\mathcal G}(C^*(T_H\mathcal F))
\xrightarrow{\cong}
\gamma\,KK_*^{\mathcal G}(C_0(Z),C_0(B)).
\]
Whenever $PD_H$ is defined (Definition~\ref{def:filtered-duality}),
naturality identifies its restriction to the image of $\gamma$
with this map. In particular, if $\gamma=1$ then \( PD_H \) is an isomorphism.
\end{remark}

Next, we return to families of contact manifolds and study
Poincar\'{e} duality in the context of Szegő projections.

\section{Families of Szegő projections and their \texorpdfstring{$KK$}{KK}-theory}
\label{sec:szego-dirac}

The key player in the study of contact degrees is the concept of a family of Szegő projections. Over a point, Szegő projections are well studied objects, see for instance \cite{boutetdemovnbook, epsteinmelsrose,epstmelnote}. More recently, families of Szegő projections were studied by the fourth listed author and Cren \cite{erfclem}.

Throughout this section, we will consider a proper continuous family $p:Z\to B$ of
cooriented contact manifolds.

\subsection{Szegő projections in families}
\label{subsecfamszeg}

\subsubsection{Construction of the Szegő class}
\label{subsec:szego-class-construction}

The Fock bundle construction for contact manifolds nicely generalizes to the family setting. Let \((p:Z\to B,\theta)\) be a proper family of contact manifolds with an adapted complex structure $J=(J_b)_{b\in B}$. Using the complex structure, we view $H\to Z$ as a complex vector bundle. We define the Fock bundle $\mathfrak{F}_\rightarrow\to Z$ as the locally trivial bundle of Hilbert spaces obtained as the fibrewise Hilbert space completion of the symmetric powers of $H$, viz.
\[\mathfrak{F}_\rightarrow =\bigoplus_{k\in \mathbb{N}}^{\ell^2}\mathrm{Sym}_\C^k(H).\]
We note that $\mathfrak{F}_\rightarrow$ depends on the choice of complex structure $J$. The restriction \(\mathfrak{F}_\rightarrow|_{Z_b}\) to any fiber \(Z_b\) is isomorphic to the symmetric Fock bundle on the contact manifold \((Z_b,\theta_b,J_{b})\) with its adapted complex structure $J_b$.

We shall occasionally make use of the Hilbert $C_0(Z)$-module $C_0(Z,\mathfrak{F}_\rightarrow)$
associated with $\mathfrak{F}_\rightarrow\to Z$, it is the Hilbert $C^*$-module obtained from completing the 
algebraic direct sum of $C_0(Z,\mathrm{Sym}_\C^k(H))$ over $k=0,1,2,\ldots$.
We remark that the $C^*$-algebra $\mathbb{K}_{C_0(Z)}(C_0(Z,\mathfrak{F}_\rightarrow))=C_0(Z,\mathbb{K}(\mathfrak{F}_\rightarrow ))$ does not depend on the choice of complex structure but rather on the coorientation of $H$ that $\theta$ defines. Indeed, the Bargmann-Fock model for representations of the Heisenberg group implements a natural isomorphism from the twisted groupoid $C^*$-algebra $C^*(\Xi_\partial,\tilde{\omega})$ (see Subsubsection~\ref{subsec:hermite-ideal}) to $C_0(Z,\mathbb{K}(\mathfrak{F}_\rightarrow ))\oplus C_0(Z,\mathbb{K}(\mathfrak{F}_\leftarrow))$, where $\mathfrak{F}_\leftarrow\to Z$ is defined as $\mathfrak{F}_\rightarrow$ but from the adapted complex structure $-J$. If $\mathcal{G}$ acts on \((p:Z\to B,\theta)\) and preserves coorientation and $J$ then the above isomorphisms are $\mathcal{G}$-equivariant.

The summand \(\mathrm{Sym}^0_\C(H)\) corresponding to the zeroth symmetric power is a trivial Hermitian line bundle on \(Z\). We call this the ground state. We write 
$$p_0\in C_b(Z,\mathbb{K}(\mathfrak{F}_\rightarrow))\subseteq \mathrm{End}_{C_0(Z)}^*(C_0(Z,\mathfrak{F}_\rightarrow)),$$ 
for the fibrewise projection onto \(\mathrm{Sym}^0_\C(H)\); this will be called the ground state projection. The ground state projection depends on the adapted complex structure $J$, as the following serves to reinforce.

\begin{prop}
\label{lllknlknad}
Let \((p:Z\to B,\theta)\) be a proper family of contact manifolds with an adapted complex structure $J$ and associated ground state projection $p_0$. Then $p_0$ extends by homogeneity to a projection $p_0\in \Sigma_H^0(Z/B)$. Moreover, if $J'$ is another adapted complex structure with associated ground state projection $p_0'$ then $p_0=p_0'$ if and only if $J=J'$.

In particular, if $\mathcal{G}$ has a coorientation-preserving $C^{0,\infty}$-action by contactomorphisms on $p:Z\to B$ then $p_0$ is a $\mathcal{G}$-invariant element of $\Sigma_H^0(Z/B)$ if and only if $J$ is preserved by $\mathcal{G}$.
\end{prop}

\begin{proof}
It is a local statement that $p_0\in \Sigma_H^0(Z/B)$. We can therefore assume that $Z=M\times B$, and $J$ is a family of complex structures on a family of contact structures $\theta$ on $M$. Then it follows from standard arguments over $B$ being a point \cite{epstmelnote} that $p_0\in \Sigma_H^0(Z/B)$.

The statement that $p_0=p_0'$ if and only if $J=J'$ follows if it can be proven for $B$ being a point, and the statement holding true over a fixed point $x$ in the fibre $Z_b$. The ground state projections are, in the Schrödinger representation of the osculating group in the fibre, Gaussians so $p_0=p_0'$ if and only if $J_{b,x}$ and $J'_{b,x}$ define the same metric on $H_x$. This is in turn equivalent to $J_{b,x}=J'_{b,x}$ since both complex structures are adapted.
\end{proof}

Therefore it is reasonable to speak of families of ground state projections for contact families and to study their lifts to families of Szegő projections.

\begin{define}
Let \((p:Z\to B,\theta)\) be a proper family of contact manifolds with an adapted complex structure $J$ and associated ground state projection $p_0$. A family of formal Szegő projections is a formally self-adjoint element \(Q_Z\in \Psi_H^0(Z/B)\), such that $\sigma_H^0(Q_Z)=p_0$. We denote the space of formal Szegő projections with respect to $J$ by \(\mathrm{FSz}^J(Z/B)\) and write \(\mathrm{FSz}(Z/B):=\cup_J \mathrm{FSz}^J(Z/B)\) for the space of all formal Szegő projections.

A family of (exact) Szegő projections is an element \(P_Z\in \mathrm{FSz}^J(Z/B)\), such that $P_Z^2=P_Z$. We denote the space of Szegő-projections with respect to $J$ by \(\mathrm{Sz}^J(Z/B)\) and write \(\mathrm{Sz}(Z/B):=\cup_J \mathrm{Sz}^J(Z/B)\) for the space of all Szegő-projections.
\end{define}

\begin{lemma}
\label{lem:formal-szego-paths}
The space of formal Szegő projections $\mathrm{FSz}(Z/B)$ is
path connected.
\end{lemma}

\begin{proof}
Let $Q_0,Q_1$ correspond to adapted complex structures $J_0,J_1$.
We interpolate their adapted metrics and take polar decompositions
to obtain a continuous path $J_t$ of adapted complex structures,
smooth along the fibres. Parametrised quantisation~\eqref{adnaodjn}
and symmetrisation lift the corresponding ground state projections
to $\widetilde Q_t\in\mathrm{FSz}^{J_t}(Z/B)$.
Joining $Q_j$ to $\widetilde Q_j$ by straight-line paths in
$\mathrm{FSz}^{J_j}(Z/B)$, for $j=0,1$, completes the path from
$Q_0$ to $Q_1$.
\end{proof}

\begin{prop}
Let \((p:Z\to B,\theta)\) be a proper family of contact manifolds with an adapted complex structure $J$. Let \(Q_Z\in \mathrm{FSz}^J(Z/B)\) satisfy $\sup_{b\in B}\|Q_{Z,b}\|<\infty$. Then
\begin{enumerate}
\item $Q_Z$ extends by continuity to a self-adjoint endomorphism of $L^2(Z/B)_{C_0(B)}$.
\item For any $a\in C_0(Z)$, we have $[Q_Z,a],\ a(Q_Z^2-Q_Z)\in \mathbb{K}_{C_0(B)}(L^2(Z/B))$.
\end{enumerate}
In particular, $(L^2(Z/B),2Q_Z-1)$ is a cycle for $KK_1^B(C_0(Z),C_0(B))$. If, moreover, $\mathcal{G}\rightrightarrows B$ has a $C^{0,\infty}$-action preserving the coorientation and $J$, it is a cycle for $KK_1^\mathcal{G}(C_0(Z),C_0(B))$.
\end{prop}

For an exact Szegő projection $P_Z$, the uniform bound holds automatically, since $\|P_{Z,b}\|\leq1$.

\begin{proof}
Proposition~\ref{local-l2-family} shows that $Q_Z$ and its formal
adjoint extend to continuous maps from $L_c^2(Z/B)$ to
$L_{\mathrm{loc}}^2(Z/B)$; the uniform bound and formal
self-adjointness prove (1). For $a,b\in C_c^{0,\infty}(Z)$, the operators $b[Q_Z,a]$ and $a(Q_Z^2-Q_Z)$ have order $-1$ and compactly based kernels. The same proposition and density prove (2) and that \( (L^2(Z/B), 2Q_Z-1) \) is a bounded Kasparov module.

For the unitary action of Subsubsection~\ref{subsec:local-family-analysis}, $Q_Z$ is $\mathcal G$-equivariant modulo operators of order $-1$, since $p_0$ is invariant and~\eqref{adnaodjn} is equivariant. The same local compactness argument demonstrates the \( \mathcal{G} \)-equivariance of the Kasparov module.
\end{proof}

Families of formal and exact Szegő projections were considered in \cite[Theorem~5.8]{erfclem} for compact, smooth families of contact manifolds.

\begin{theorem}
\label{adlkandlkn}
Let \((p:Z\to B,\theta)\) be a proper family of contact manifolds with an adapted complex structure $J$ and associated ground state projection $p_0$. There exists a family of formal Szegő projections $Q_Z\in\mathrm{FSz}^J(Z/B)$ satisfying
\[
Q_Z^*=Q_Z,\qquad \sigma_H^0(Q_Z)=p_0,\qquad
Q_Z^2-Q_Z\in\Psi_H^{-\infty}(Z/B),
\]
which extends to a positive contraction on $L^2(Z/B)$. If $\mathcal G$ has a $C^{0,\infty}$-action preserving the coorientation and $J$ then $Q_Z$ is $\mathcal G$-equivariant modulo operators of order $-1$.
\end{theorem}

\begin{proof}
A formally self-adjoint lift of $p_0$ from~\eqref{adnaodjn}, followed by asymptotic idempotent correction and symmetrisation, gives $P_0$ with $P_0^2-P_0$ smoothing. We put
\[ Q_Z =P_0^2 (P_0^2+(1-P_0)^2)^{-1}. \]
The identity
\[
\begin{aligned}
(P_0^2+(1-P_0)^2)^{-1} &=1-2 (P_0^2-P_0)\\
&\quad + 4 (P_0^2-P_0) (P_0^2+(1-P_0)^2)^{-1} (P_0^2-P_0)
\end{aligned}
\]
and the uniform bound $\|(P_0^2+(1-P_0)^2)_b^{-1}\| \leq 2$ show that $(P_0^2+(1-P_0)^2)^{-1}-1$ is smoothing, as in Lemma~\ref{order-reduction-mod-smoothing-and-exact}. The scalar function $x^2/(x^2+(1-x)^2)$ lies in $[0,1]$, so $Q_Z$ is a positive contraction. Since $Q_Z-P_0$ is smoothing, its cosymbol is $p_0$ and \( Q_Z^2 - Q_Z \) is smoothing. The $\mathcal G$-equivariance of $Q_Z$ modulo order $-1$ follows from invariance of $p_0$ and~\eqref{adnaodjn}.
\end{proof}

\begin{define}
\label{defnefnada}
Let \((p:Z\to B,\theta)\) be a proper family of contact manifolds with an adapted complex structure $J$ and a $C^{0,\infty}$-action of $\mathcal{G}\rightrightarrows B$ preserving the coorientation and $J$. We define the Szegő class
$$[Q_Z] = [(L^2(Z/B),2Q_Z-1)]\in KK_1^\mathcal{G}(C_0(Z),C_0(B)),$$
where $Q_Z$ is a uniformly bounded family of formal Szegő projections with cosymbol $p_0$, as supplied by Theorem~\ref{adlkandlkn}. An exact Szegő projection $P_Z$ may be used in this definition, in which case we write $[P_Z]$.
\end{define}

\begin{prop}
The Szegő class $[Q_Z]$ of Definition~\ref{defnefnada} is well defined, i.e. independent of the uniformly bounded formal lift $Q_Z$ and the $\mathcal G$-invariant adapted complex structure $J$.
\end{prop}

\begin{proof}
For fixed $J$, we can use the straight-line homotopy between two bounded formal lifts, since the cosymbol remains $p_0$. Moreover, the space of $\mathcal G$-invariant adapted complex structures is path connected: their adapted metrics transform by the same conformal factor, so metric interpolation followed by polar decomposition preserves $\mathcal G$-invariance. Applying Theorem~\ref{adlkandlkn} over $B\times[0,1]$ supplies uniformly bounded lifts along this path, proving independence of $J$.
\end{proof}

\begin{remark}
An exact family of Szegő projections need not exist, even over a circle (cf.~\cite[Example~5.10]{erfclem}). To see this, let $\chi$ be the coorientation-preserving contactomorphism for which $\cdeg(\chi)\neq0$, for example the contactomorphism of $T^5$ constructed in Appendix~\ref{app:nonvanishing-contact-degree}. An exact Szegő family on $T(\chi)\to S^1$ would pull back to a norm-continuous path of projections $P_t$, after identifying the fibrewise $L^2$ spaces by their volume forms, with $P_1=U_\chi P_0U_\chi^{-1}$. Any two Szegő projections form a Fredholm pair, since their Gaussian ground states have nonzero overlap \cite[Section~1]{epsteinmelsrose}. The index of $P_tP_0$ is constant and zero at $t=0$, so $\ind(P_1P_0)=0$. The endpoint relation identifies this index, up to sign, with $\cdeg(\chi)\neq 0$. This contradiction shows that the family $T(\chi)\to S^1$ has no exact Szegő projection if $\cdeg(\chi)\neq 0$. 
\end{remark}

The complete obstruction to the existence of an exact Szegő projection is $K$-theoretical and given in the next theorem.

\begin{theorem}
\label{isotopaad}
Let \((p:Z\to B,\theta)\) be a proper family of contact manifolds with an adapted complex structure $J$. Assume that $Q_Z$ is a formal Szegő projection as in Theorem~\ref{adlkandlkn}. With $B$ regarded as the unit groupoid, the class
\[\mathfrak{o}(Z/B)=
[p^*]\otimes_{C_0(Z)}[Q_Z]
\in KK_1^B(C_0(B),C_0(B))
\]
is independent of the choice of $Q_Z$ and $J$.
The class $\mathfrak{o}(Z/B)$ vanishes if and only if
there is a family of exact Szegő projections
$P_Z=P_Z^*=P_Z^2\in\Psi_H^0(Z/B)$ such that
\[
P_Z-Q_Z\in\Psi_H^{-\infty}(Z/B).
\]
In particular, when $B$ is compact it suffices that $K^1(B)=0$ for an exact Szegő projection with a given principal cosymbol to exist.
\end{theorem}

Note that $p^*:C_0(B)\to C_0(Z)$ is well-defined because $p$ is proper.

\begin{proof}
For an exact Szegő projection $P_Z$, $2P_Z-1$ defines a degenerate cycle over $(C_0(B),C_0(B))$,
which proves necessity of $\mathfrak{o}(Z/B)=0$ to ensure that there exists an exact Szegő projection.

To prove the converse, suppose that $[p^*]\otimes_{C_0(Z)}[Q_Z]=0$.
We note that the spaces $L^2(Z_b)$ form a locally trivial Hilbert
bundle and that $Q_Z$ is locally continuous in operator norm in
its trivialisations as an element of the Heisenberg calculus in families.
The idea to prove the existence of an exact Szegő projection is to follow the approach of Melrose-Piazza \cite{MPSpec} 
to spectral sections, later more detailed in \cite{IvanovSpectralSections,ProkhorovaSpectralSections}.

The outward ground state and the inward
representations show that both $1$ and $-1$ belong to the essential
spectrum of each $F_b=2Q_{Z,b}-1$. Since the odd index of $F=2Q_Z-1$ vanishes,
Ivanov's theorem \cite[Theorem~4.4 and the remark after Corollary~4.5]{IvanovSpectralSections},
which applies to paracompact bases, gives
a continuous family of projections $P'$ with compact fibrewise
differences from the positive spectral projections of $F_b$.
For the bounded family $F$, with $F_b^2-1$ compact, Prokhorova's
formulation \cite[Section~2 and Theorem~3.2]{ProkhorovaSpectralSections}
expresses this as a locally norm-continuous family of compact operators
$2(P'-Q_Z)$.
On relatively compact base patches, this family can be approximated
by self-adjoint finite sums of rank-one operators formed from
fibrewise smooth sections. A locally finite partition of unity
therefore gives a self-adjoint smoothing family $R$ with
\[
\sup_{b\in B}\|R_b-2(P'_b-Q_{Z,b})\|<\tfrac12.
\]
Then $T:=F+R$ is uniformly invertible, and $C:=T^2-1$ is smoothing.
Functional calculus gives
\[
(1+C)^{-1/2}-1=-\tfrac12C+Ck(C)C,
\]
where $k$ is bounded and continuous on the spectrum of $C$.
Sobolev estimates for the two smoothing factors and local norm
continuity show that $(1+C)^{-1/2}-1$ is smoothing, with all vertical kernel
derivatives continuous. We take
\[
P_Z =\tfrac12\bigl(1+T(T^2)^{-1/2}\bigr) \in \mathrm{Sz}^J(Z/B)
\]
so that
\[
P_Z-Q_Z=\tfrac12\bigl(R+T((1+C)^{-1/2}-1)\bigr)\in\Psi_H^{-\infty}(Z/B),
\]
as required.
\end{proof}

We denote by \(\Sigma_H(Z/B)\) the \(C^*\)-completion of the order-zero principal cosymbols \(\Sigma_H^0(Z/B)\).

\begin{cor}
    Suppose \((p:Z\to B,\theta)\) is a compact family of contact manifolds. Then there exists a family of exact Szegő projections \(P_Z\in \Psi^0_H(Z/B)\) if and only if the image of \([p_0^J]\in K^0(\Sigma_H(Z/B))\) under the connecting homomorphism\[\partial: K^0(\Sigma_H(Z/B))\to K^1(\mathbb{K}_{C(B)}(L^2(Z/B)))\cong K^1(B)\]
    vanishes. 
\end{cor}

\begin{remark}
Theorem \ref{isotopaad} applies to both the examples \ref{preadadin} and \ref{ex:QHopf} ensuring the existence of exact Szegő projections from the fact that $KK_1^B(C_0(B),C_0(B))=0$ for $B=\mathfrak{H}_g$ and $B=\mathbb{P}^n({\mathbb{H})}$. In the case $B=\mathfrak{H}_g$ the identity $KK_1^B(C_0(B),C_0(B))=0$ follows from homotopy invariance and that $\mathfrak{H}_g$ is homotopic to a point. In the case $B=\mathbb{P}^n({\mathbb{H})}$, $KK_1^B(C_0(B),C_0(B))=K^1(B)=0$ follows from the fact that $K^*(\mathbb{P}^n({\mathbb{H})})$ is generated by the tautological quaternionic line bundle viewed as a complex rank‑two bundle.
\end{remark}

\begin{prop}
\label{reducestructgroup}
    Let \((p:Z\to B,\theta)\) be a proper family of contact manifolds over a paracompact base and with typical fiber \((M,H)\) and structure group \(\mathrm{Cont}(M,H)_+\). Assume that \(\mathfrak{o}(Z/B)=0\). Then the structure group of $p:Z\to B$ can be reduced to \(\ker(\cdeg:\mathrm{Cont}(M,H)_+\to \mathbb{Z})\).
\end{prop}

The converse to Proposition \ref{reducestructgroup}, that a reduction to \(\ker(\cdeg:\mathrm{Cont}(M,H)_+\to \mathbb{Z})\) implies $\mathfrak{o}(Z/B)=0$, is not true as Proposition~\ref{CounterexampleSzegö} shows. 

\begin{proof}
    Let \((U_i,\phi_i)\) be a trivializing \(C^{0,\infty}\) atlas. Its transition
    functions are given by
    \[
        \phi_i\circ\phi_j^{-1}(b,x)=(b,\varphi_{ij}(b)(x)),
        \qquad \varphi_{ij}\varphi_{jk}=\varphi_{ik},
    \]
    where \(\varphi_{ij}:U_i\cap U_j\to\mathrm{Cont}(M,H)_+\) is continuous.
    Write \(K=\ker(\cdeg)\).

    Since \(\mathfrak{o}(Z/B)=0\), there is a family of exact Szegő
    projections \(P_Z\). For \(b\in U_i\), the chart
    \(\phi_i(b):Z_b\to M\) defines the projection
    \[
        P_i(b)=U_{\phi_i(b)}^*P_{Z,b}U_{\phi_i(b)}
    \]
    on \(L^2(M)\). On \(U_i\cap U_j\), the unitary pullbacks satisfy
    \(U_{\varphi_{ij}}=U_{\phi_j}^*U_{\phi_i}\), so
    \(P_j=U_{\varphi_{ij}}P_iU_{\varphi_{ij}}^*\).

    Fix \(P_0\in\mathrm{Sz}(M,H)\) and write
    \(\nu(P)=\textnormal{r-ind}(P,P_0)\). This identifies
    \(\pi_0(\mathrm{Sz}(M,H))\) with \(\mathbb Z\). By additivity of
    the relative index and the convention in Remark~\ref{rem:family-relative-index},
    \[
        \nu(U_\varphi P U_\varphi^*)-\nu(P)
        =\textnormal{r-ind}(U_\varphi P U_\varphi^*,P)
        =-\cdeg(\varphi).
    \]
    Hence the locally constant functions \(n_i(b)=\nu(P_i(b))\), \(b\in U_i\),
    satisfy \(g_{ij}:=\cdeg(\varphi_{ij})=n_i-n_j\) on \(U_i\cap U_j\).

    The image of \(\cdeg\) is \(n\mathbb Z\) for some \(n\geq 0\).
    If \(n=0\), all transition functions already take values in \(K\).
    Suppose \(n\geq 1\). The functions \(n_i\bmod n\) agree on overlaps
    and define a locally constant function
    \(\bar\rho:B\to\mathbb Z/n\mathbb Z\). Let
    \(\rho:B\to\{0,\ldots,n-1\}\) be its representative and set
    \(k_i=(n_i-\rho|_{U_i})/n\). Choose \(\chi\in\mathrm{Cont}(M,H)_+\)
    with \(\cdeg(\chi)=n\) and put \(\chi_i(b)=\chi^{-k_i(b)}\).
    The modified trivializations \(\tilde\phi_i=\chi_i\circ\phi_i\)
    have transition functions \(\tilde\varphi_{ij}=\chi_i\varphi_{ij}\chi_j^{-1}\).
    Their contact degree is
    \[
        \cdeg(\tilde\varphi_{ij})
        =(\rho-n_i)+(n_i-n_j)+(n_j-\rho)=0.
    \]
    Thus the modified atlas reduces the structure group to \(K\).
\end{proof}

\subsubsection{Extension using a $\gamma$-element}
\label{subsec:gamma-extension}

Let $p:Z\to B$ be a proper continuous family of cooriented contact
manifolds with a $C^{0,\infty}$-action of $\mathcal G$ by
coorientation-preserving contactomorphisms. Suppose that $\mathcal G$
has a $\gamma$-element, as in Definition~\ref{def:gamma-element},
with corresponding data
\[
\beta\in KK_0^{\mathcal G}(C_0(B),A),\qquad
\alpha\in KK_0^{\mathcal G}(A,C_0(B)),\qquad
\beta\otimes_A\alpha=\gamma.
\]
Let $X\to B$ be a proper $\mathcal G$-space supporting $A$.
The pullback $p_X:Z\times_B X\to X$ is proper and its
$\mathcal G$-action is proper. By Proposition~\ref{adlkandoknda},
it admits an $X\rtimes\mathcal G$-invariant contact form and adapted
complex structure. The Szegő construction and the fibrewise Dirac
operator define elements
\[
[Q_{Z\times_B X}],\qquad [(p_X)_!]
\quad\in KK_1^{X\rtimes\mathcal G}(C_0(Z\times_B X),C_0(X)).
\]
We use the identification
$C_0(Z\times_B X)\otimes_{C_0(X)}A\cong C_0(Z)\otimes_{C_0(B)}A$;
cf.~\cite[Notation~3.10 and \S4.4]{emersonmeyer}.

\begin{define}
\label{defclass}
We define
\begin{align*}
[Q_Z]^\gamma
& = \beta \otimes_{C_0(Z) \otimes_{C_0(B)} A}
[Q_{Z\times_B X}]\otimes_A\alpha \\
[p_!]^\gamma
& = \beta \otimes_{C_0(Z) \otimes_{C_0(B)} A}
[(p_X)_!]\otimes_A\alpha
\end{align*}
in \( KK_1^{\mathcal G}(C_0(Z), C_0(B)) \). When $p^*\gamma=1$, we write $[Q_Z]=[Q_Z]^\gamma$.
\end{define}

\begin{prop}
\label{thm:gamma-class-properties}
The classes $[Q_Z]^\gamma$ and $[p_!]^\gamma$ of
Definition~\ref{defclass} are the unique classes in the image of $\gamma$ whose pullbacks to $\mathcal E\mathcal G$ are, respectively, the Szegő and Dirac classes of the proper family
\[
Z\times_B\mathcal E\mathcal G\longrightarrow\mathcal E\mathcal G.
\]
In particular, they are independent of the choices in Definition~\ref{defclass}.

If the action preserves an adapted complex structure $J$ then
\[
[Q_Z]^\gamma=[Q_Z]\otimes_{C_0(B)}\gamma.
\]
If the action also preserves the contact form $\theta$ then
\[
[p_!]^\gamma=[p_!]\otimes_{C_0(B)}\gamma.
\]
\end{prop}

\begin{proof}
Let $q:\mathcal E\mathcal G\to B$ be the anchor and
$f:X\to\mathcal E\mathcal G$ a classifying map.
Since $f^*q^*\gamma=1$ and $A$ is supported on $X$, we have
$1_A\otimes_{C_0(B)}\gamma=1_A$
(cf.~\cite[proof of Proposition~4.1]{tu97}). Thus the classes of
Definition~\ref{defclass} lie in the image of $\gamma$.

We compare the invariant contact form and adapted complex structure
used over $X$ with the pullbacks along $f$ of those used over
$\mathcal E\mathcal G$. We interpolate these contact forms and their
adapted metrics to obtain homotopic Szegő and Dirac cycles.
Viewing $A$ as an $\mathcal E\mathcal G\rtimes\mathcal G$-algebra
via $f$, we apply \cite[Lemma~4.31]{emersonmeyer} to the products
in Definition~\ref{defclass} and use
$q^*\beta\otimes_{q^*A}q^*\alpha=q^*\gamma=1$ to obtain
\[
q^*[Q_Z]^\gamma=[Q_{Z\times_B\mathcal E\mathcal G}],
\]
and the analogous identity for the Dirac class.
By Remark~\ref{rem:filtered-duality-cases}, pullback along $q$ is
injective on the image of $\gamma$. This proves uniqueness and
independence of the choices.

Finally, if $\mathcal G$ preserves $J$, both $[Q_Z]^\gamma$ and
$[Q_Z]\otimes_{C_0(B)}\gamma$ lie in the image of $\gamma$ and
have pullback $[Q_{Z\times_B\mathcal E\mathcal G}]$, so they are equal.
The Dirac identity follows in the same way when $\mathcal G$ also
preserves $\theta$.
\end{proof}

\subsection{The Hermite ideal and Shubin quantisation}
\label{seckthr}
\label{geomkaknad}

As before, let $(p:Z\to B,\theta)$ be a family of contact manifolds.
Write $H_v^\perp\subseteq T^*_vZ$ for the annihilator of $H_v$. By definition, $H_v^\perp$ is a trivial line bundle spanned by $\theta$. We will use the notation
$$\Gamma=H_v^\perp\setminus Z.$$
We can view $q:\Gamma\to Z$ as a trivial $\R^\times$-bundle; hence $\Gamma\to B$ is a continuous family of manifolds. We also define $\Gamma_\partial\subseteq \Gamma$ to consist of the vertical covectors $\xi\in H_v^\perp$ with $\xi(R)=\pm 1$. We can view $\Gamma_\partial$ as a transversal for the natural $\R_+$-action on $\Gamma$.

There is another fibre bundle we shall make use of on families of contact manifolds. We introduce the notation 
$$\Xi=q^*H_v\to \Gamma.$$
By construction, $\Xi$ is a $C^{0,\infty}$-vector bundle over $\Gamma$. We define a symplectic structure on $\Xi$ from the non-degenerate $2$-form $\tilde{\omega}$ defined in the fibre over $s\theta$, for $s\in \R\setminus \{0\}$, as $s\omega$ where $\omega$ is defined as in Proposition \ref{verticalljnda}. We note that even if $\omega$ of Proposition \ref{verticalljnda} depends on the choice of $\theta$, the $2$-form $\tilde{\omega}$ on $\Xi$ is canonically defined from $H$. By choosing an adapted complex structure, we can view $\Xi$ as a complex $C^{0,\infty}$-vector bundle over $\Gamma$. There is a natural scaling action on $\Xi$ lifting the $\R_+$-action on $\Gamma$, and 
$$\Xi_\partial:=\Xi|_{\Gamma_\partial},$$
is a transversal for the $\R_+$-action. Clearly $\Xi_\partial$ is a complex $C^{0,\infty}$-vector bundle over $\Gamma_\partial$.

For the rest of this section, we assume that $\mathcal G\rightrightarrows B$ acts on $p:Z\to B$ by contact transformations preserving the coorientation and $J$. Its action on $H_v$ induces actions on $\Gamma$ and $\Xi$, making $\Xi\to\Gamma$ a complex $\mathcal G$-equivariant $C^{0,\infty}$-vector bundle.

For a groupoid element $\gamma\in\mathcal G$, let $a_\gamma$ be the positive function defined by $\gamma^*\theta=a_\gamma\theta$. The natural action sends $\pm\theta_z$ to $\pm a_\gamma(z)^{-1}\theta_{\gamma z}$, for $z\in Z_{\mathsf s(\gamma)}$, so it need not preserve $\Gamma_\partial$. On $\Xi_\partial$, we use the action
\[
(\pm\theta_z,v)\longmapsto
\bigl(\pm\theta_{\gamma z},a_\gamma(z)^{-1/2}D_v\gamma(v)\bigr),
\qquad v\in H_z.
\]
The factor $a_\gamma(z)^{-1/2}$ makes the horizontal maps symplectic and unitary.

\subsubsection{The Hermite ideal}
\label{subsec:hermite-ideal}

The algebra of zeroth order operators fits into a short exact sequence
$$0 \longrightarrow Op\mathcal{I}^0_H(Z/B) \longrightarrow \Psi^0_H(Z/B)\xrightarrow{\sigma_{eq}} C^{0,\infty}(S^*H) \longrightarrow 0,$$
which defines the ideal $Op \mathcal{I}^0_H(Z/B)$ of Hermite operators (cf. \cite[Section 4.1]{vanerphermite}). The mapping $\sigma_{eq}:\Psi^0_H(Z/B)\to C^{0,\infty}(S^*H)$ denotes the equatorial symbol obtained from representing symbols from $\Sigma^0_H(Z/B)$ in the abelian representations $S^*H\subseteq H^*$. In particular, the algebra of zeroth order symbols fits into a short exact sequence
$$0 \longrightarrow \mathcal{I}^0_H(Z/B) \longrightarrow \Sigma^0_H(Z/B)\xrightarrow{\sigma_{eq}} C^{0,\infty}(S^*H) \longrightarrow 0,$$
where $\mathcal{I}^0_H(Z/B)=Op\mathcal{I}^0_H(Z/B)/\Psi^{-1}_H(Z/B)$ denotes the ideal of Hermite symbols. We have that the elements of $\mathcal{I}^0_H(Z/B)$ with compact support in $Z$ are dense inside a $C^*$-algebra $I_H^0$ by the following argument. We introduce the two-fold covering 
$$S(H^\perp)\to Z,$$
for the metric normalising $\theta$, so $S(H^\perp)=\{\theta,-\theta\}$. The reader should note that the choice of contact form $\theta$ implements a diffeomorphism 
\begin{equation}
\label{decomeodmad}
\vartheta:S(H^\perp)\to Z_\rightarrow\dot{\cup}Z_\leftarrow,
\end{equation}
where $Z_\rightarrow=Z_\leftarrow=Z$. We think of these two (diffeomorphic) components $Z_\rightarrow$ and $Z_\leftarrow$ as pointing outwards and inwards, respectively, in analogy with the contact structures arising on the boundary of a strictly pseudoconvex domain in a complex manifold. Recall the notation $\Xi_\partial=\Xi|_{S(H^\perp)}\to S(H^\perp)$, for the symplectic bundle $\Xi:=q^*(H)\to H^\perp\setminus\{0\}$ restricted to $S(H^\perp)$, and $\tilde{\omega}$, for the symplectic form on $\Xi$. We have that 
$$I_H^0=C^*(\Xi_\partial,\tilde{\omega})$$
by \cite[Part 3]{goffkuz}, where $\Xi_\partial$ is regarded as a groupoid under fibrewise addition and the twist is given by the cocycle $(v,w)\mapsto\exp(-i\tilde{\omega}(v,w)/2)$ for $v,w$ in the same fibre. In particular, the Schrödinger representation defines an isomorphism 
$$I_H^0\cong C_0(S(H^\perp),\mathbb{K}(\mathfrak{F}))=C_0(Z_\rightarrow,\mathbb{K}(\mathfrak{F}_\rightarrow))\oplus C_0(Z_\leftarrow,\mathbb{K}(\mathfrak{F}_\leftarrow)),$$
where 
\begin{equation}
\label{adlkland}
\mathfrak{F}=\bigoplus_{k\in \mathbb{N}}^{\ell^2} \mathrm{Sym}_\C^k(\Xi)\to H^\perp\setminus \{0\},
\end{equation}
denotes the Fock bundle where the complex and Hermitian structures on $\Xi$ come from a choice of adapted complex structure to $\tilde{\omega}$. We also introduce the smooth Hermite ideal
$$I_H^{0,\infty}= C_c^{0,\infty}(S(H^\perp),\mathcal{S}(\mathfrak{F}))=C_c^{0,\infty}(Z_\rightarrow,\mathcal{S}(\mathfrak{F}_\rightarrow))\oplus C_c^{0,\infty}(Z_\leftarrow,\mathcal{S}(\mathfrak{F}_\leftarrow)),$$
where $\mathcal{S}(\mathfrak{F})\to S(H^\perp)$ denotes the bundle of compact operators with rapid decay in the decomposition \eqref{adlkland}.

\subsubsection{Shubin quantisation and the symbol index}
\label{subsec:shubin-symbol-index}

For the purposes of this subsubsection, we recall the Shubin symbol class of \cite[Definition 23.1]{shubinbook}, with $\rho=1$. The definition extends verbatim to families. In local unitary symplectic frames, a symbol  of order $m$ is a function $a\in C^{0,\infty}(H^*)$ that satisfies that for every compact set $K\subset Z$ and multi-index $\alpha$, there is a constant $C_{K,\alpha}>0$ such that
\[
\|\partial_\xi^\alpha a_z(\xi)\|
\le C_{K,\alpha}\langle\xi\rangle^{m-|\alpha|},
\qquad z\in K,\quad \xi\in H^*|_K,\qquad \langle\xi\rangle=(1+|\xi|^2)^{1/2},
\]
and is $C^{0,\infty}$-dependent on $z$ in these symbol seminorms. Here we write $a=(a_z)_{z\in Z}$ for $a_z\in C^\infty(H_z^*)$. Ellipticity means that, outside a radius depending on $K$, the symbol should be invertible and
\[
\|a_z(\xi)^{-1}\|\le C_K\langle\xi\rangle^{-m}.
\]
We use fibrewise Weyl quantisation, with the symplectic form appropriate to each component of $S(H^\perp)$. The action on Shubin symbols is induced by the dual of the action on $\Xi_\partial$ described above, together with the action on the coefficient bundle.

For a finite-rank Hermitian vector bundle $E\to Z$, outward quantisation acts on the right $I_H^0$-module
\[
\mathcal E_\rightarrow:=C_0(Z,E)\otimes_{C_0(Z)}
C_0(Z_\rightarrow,\mathbb K(\mathfrak F_\rightarrow)),
\]
initially on the compactly supported smooth sections with coefficients in $\mathcal S(\mathfrak F_\rightarrow)$.

\begin{prop}
\label{adnadjnadlemlln}
Let $a_\rightarrow\in C^{0,\infty}(H^*,\mathrm{End}(E))$ be a Shubin symbol of real order $m$. Then:
\begin{enumerate}
\item If $m\le0$, the closure of $Op(a_\rightarrow)$ is regular, its domain contains $C_c(B)\mathcal E_\rightarrow$, and $fOp(a_\rightarrow)$ is bounded and adjointable for every $f\in C_c(Z)$.
\item If $m<0$ then $fOp(a_\rightarrow)\in\mathbb K_{I_H^0}(\mathcal E_\rightarrow)$ for every $f\in C_c(Z)$.
\item If $m>0$ and $a_\rightarrow$ is elliptic, its quantisation has a regular closure with the initial domain as a core. If $a_\rightarrow$ is Hermitian, this closure is self-adjoint and has locally $C_0(B)$-compact resolvent.
\end{enumerate}
\end{prop}

\begin{proof}
The estimates of \cite[\S\S23--24]{shubinbook}, applied to the matrix entries, depend on finitely many symbol seminorms and hence are uniform on compact subsets of $Z$. For $m\le0$, these estimates bound $Op(a_\rightarrow)$ and its formal adjoint locally. The resolvents of the self-adjoint matrix formed with these operators as its off-diagonal entries prove regularity of the closure. Properness of $p$ gives the domain inclusion, and phase-space truncation proves (2). Finally, (3) follows from the parametrix construction with a spectral parameter in Proposition~\ref{quanequa}, applied to the Hermitian block for a general elliptic symbol; compare \cite[\S\S25--26]{shubinbook}.
\end{proof}

We note in particular that the same construction applies to an inward symbol $a_\leftarrow$, acting on the corresponding module $\mathcal E_\leftarrow$. We conclude the following proposition from Proposition~\ref{adnadjnadlemlln} and the equivariance estimates in the proof of Proposition~\ref{quanequa}.

\begin{prop}
\label{adnadjnadlemllnclass}
Let $E\to Z$ be a finite-rank Hermitian $\mathcal G$-vector bundle with unitary action. Suppose that $a_\rightarrow,a_\leftarrow\in C^{0,\infty}(H^*,\mathrm{End}(E))$ are Hermitian Shubin elliptic symbols of order $m>0$, \( \mathcal{G} \)-invariant modulo lower order terms.
Then their quantisations define odd classes
\[
[(\mathcal E_\rightarrow,Op(a_\rightarrow))],
[(\mathcal E_\leftarrow,Op(a_\leftarrow))]
\in KK_1^{\mathcal G}(C_0(B),I_H^0).
\]
If $E$ is graded, its action preserves the grading, and the symbols are odd, these cycles instead define classes in $KK_0^{\mathcal G}(C_0(B),I_H^0)$.
\end{prop}

For $a=a_\rightarrow\oplus a_\leftarrow$, we write
\[
[Op(a)]=[(\mathcal E_\rightarrow,Op(a_\rightarrow))]\oplus[(\mathcal E_\leftarrow,Op(a_\leftarrow))].
\]

\subsection{Contact deformation and duality}
\label{subsec:contact-duality}

In this subsection, we tacitly assume the $\mathcal{G}$-action to preserve $\theta$ and $J$.

\subsubsection{Contact deformation and quantisation}
\label{subsec:contact-deformation} 

Recall the construction of $\Xi\to \Gamma$ from Subsection~\ref{geomkaknad}, where $\Gamma:=H^\perp\setminus Z$ and its symplectic structure \( \tilde{\omega} \).

\begin{define}
\label{lakndaldn}
For a family of contact manifolds $p:Z\to B$, we define the twisted $C^{0,\infty}$-groupoid 
$$A_H\Xi = (\Xi\times [0,\infty),\pmb{\omega}),$$
where $\Xi\times [0,\infty)\to \Gamma \times [0,\infty)$ is the vector bundle groupoid and $\pmb{\omega}$ is defined as $t\tilde{\omega}$ on  $\Xi\times\{t\}$ for $t\in [0,\infty)$. The corresponding groupoid cocycle is
\[
(v,w)\longmapsto\exp\bigl(-it\tilde\omega(v,w)/2\bigr).
\]
\end{define}

Indeed, the osculating bracket gives the product
$(v,a)(w,b)=(v+w,a+b-t\omega(v,w)/2)$ in the adiabatic fibre.
Fourier transform in the central variable with phase $e^{i\lambda a}$
therefore gives this cocycle on the fibre over $\lambda\theta$.

What makes the twisted $C^{0,\infty}$-groupoid $A_H\Xi$ interesting is how it allows us to describe the nonabelian part of Nistor's adiabatic deformation (Definition~\ref{def:osculating-adiabatic}) in representation-theoretic terms. The following proposition follows from the construction, for more details see \cite[Part 3]{goffkuz}.

\begin{prop}
Taking inverse fibrewise Fourier transform in the $H^\perp$-direction defines an ideal embedding 
$$C^*(A_H\Xi)\hookrightarrow C^*(A_H\mathcal{F}),$$
that fits into the commuting diagram 
\[
\begin{tikzcd}[column sep=1em]
&0\arrow[d] &0\arrow[d]&0\arrow[d]& \\
0\arrow[r]&I_\Gamma\otimes C_0(0,\infty)\arrow[d]\arrow[r]&C^*(T_H\mathcal{F})\otimes C_0(0,\infty)\arrow[d]\arrow[r]&C_0(H^*\times (0,\infty))\arrow[d]\arrow[r]&0\\
0\arrow[r]&C^*(A_H\Xi)\arrow[r]\arrow[d]&C^*(A_H\mathcal{F})\arrow[d]\arrow[r]&C_0(H^*\times [0,\infty))\arrow[d]\arrow[r]&0\\
0\arrow[r]&C_0(\Xi^*)\arrow[d]\arrow[r]& C_0(\operatorname{gr}(\mathcal{F}^\bullet)^*)\arrow[d]\arrow[r]&C_0(H^*)\arrow[d]\arrow[r]&0\\
&0&0&0&
\end{tikzcd}
\]
with exact rows and columns, where $I_\Gamma\subseteq C^*(T_H\mathcal{F})$ is the ideal of elements supported in the non-abelian representations $\Gamma\to Z$ (the fibrewise Schrödinger representations). If $\mathcal{G}\rightrightarrows B$ is a groupoid with a filtered $C^{0,\infty}$-action on $Z$, all the $*$-homomorphisms in the above diagram are $\mathcal{G}$-equivariant and, in fact, the left column is $\Gamma\rtimes \mathcal{G}$-equivariant.
\end{prop}

The restricted deformation has evaluation maps
\[
\mathrm{ev}_t:C^*(A_H\Xi|_{[0,1]})\to
\begin{cases}
I_\Gamma, &t\in(0,1],\\
C_0(\Xi^*), &t=0.
\end{cases}
\]
The kernel of $\mathrm{ev}_0$ is $C_0((0,1])\otimes I_\Gamma$ and is $\mathcal G$-equivariantly contractible. The coherent-state section constructed in the proof of Proposition~\ref{quanequa}, tensored with the radial variable, makes the extension equivariantly semisplit. Consequently $[\mathrm{ev}_0]$ is invertible in $KK^{\mathcal G}$.

\begin{define}
We define the restricted deformation class
$$\psi_\Xi = [\mathrm{ev}_0]^{-1}\otimes_{C^*(A_H\Xi|_{[0,1]})}[\mathrm{ev}_1]\in KK_0^{\mathcal{G}}(C_0(\Xi^*),I_\Gamma).$$
\end{define}

We have the following naturality property of the deformation maps.

\begin{prop}
\label{prop:contact-deformation-naturality}
The following diagram commutes in $KK^{\mathcal{G}}$:
\[
\begin{tikzcd}
C_0(\Xi^*)\arrow[r,"\psi_\Xi"]\arrow[d]&I_\Gamma\arrow[d]\\
C_0(\operatorname{gr}(\mathcal F^\bullet)^*)\arrow[r,"\psi_{\mathrm{gr}}"]&C^*(T_H\mathcal{F})
\end{tikzcd}
\]
where the vertical maps are induced by inclusion and $\psi_{\mathrm{gr}}$ is the class of Definition~\ref{def:graded-deformation-class}.
\end{prop}

The restricted deformation class $\psi_\Xi$ has nice properties with respect to equatorial symbols that we shall make heavy use of in the proof of our index theorem. Let us introduce the notation
$$\Sigma A = C_0(0,\infty)\otimes A,$$
for a $\mathcal{G}$-$C^*$-algebra $A$. We note that there are natural $\mathcal{G}$-equivariant isomorphisms
$$I_\Gamma\cong\Sigma I_H^0\qquad\mbox{and}\qquad C_0(\Xi^*)\cong\Sigma C_0(\Xi^*_\partial).$$
Write
\[
\mathcal D_\partial:=C^*(\Xi_\partial\times[0,1],h\tilde\omega),
\qquad e_h:\mathcal D_\partial\to
\begin{cases}
I_H^0,&h>0,\\
C_0(\Xi_\partial^*),&h=0.
\end{cases}
\]
Symplectic dilation in the radial variable identifies $C^*(A_H\Xi|_{[0,1]})$ with $\Sigma\mathcal D_\partial$. Thus the deformation class is the exterior Kasparov product
\[
\psi_\Xi=1_{C_0(0,\infty)}\otimes_\C\psi_\partial,
\qquad
\psi_\partial:=[e_0]^{-1}\otimes_{\mathcal D_\partial}[e_1]
\in KK_0^{\mathcal G}(C_0(\Xi_\partial^*),I_H^0).
\]
Moreover, we can decompose
$$\Xi^*_\partial=\Xi^*_{\partial,\rightarrow}\dot{\cup}\Xi^*_{\partial,\leftarrow},$$
using the outward/inward map $\vartheta$ in \eqref{decomeodmad}.

We shall need to consider $\mathcal G$-equivariant families of Shubin symbols on these two components.

\begin{prop}
\label{quanequa}
Let $\tilde E\to S(H^\perp)$ be a graded finite-rank Hermitian $\mathcal G$-vector bundle with a grading-preserving unitary action, and let $\tilde a\in C^{0,\infty}(\Xi_\partial^*,\mathrm{End}(\tilde E))$ be an odd Hermitian Shubin elliptic symbol of order $m>0$, $\mathcal G$-invariant modulo lower order terms. Then the multiplication class $\mathrm{ind}(\tilde a):=[(C_0(\Xi_\partial^*,\tilde E),\tilde a)]$ satisfies
\[
\mathrm{ind}(\tilde a)\otimes_{C_0(\Xi_\partial^*)}\psi_\partial
=[Op(\tilde a)]\in KK_0^{\mathcal G}(C_0(B),I_H^0),
\]
where $[Op(\tilde a)]$ is defined on each component as in Proposition~\ref{adnadjnadlemllnclass}.
\end{prop}

By an abuse of notation, we also denote by $\tilde E$ its pullback to $\Xi_\partial^*$.

\begin{proof}
We prove the identity using a Kasparov cycle over $\mathcal D_\partial$ with endpoint classes $\mathrm{ind}(\tilde a)$ and $[Op(\tilde a)]$. Weyl quantisation lifts $\tilde a$ to $D$ on $C_0(S(H^\perp),\tilde E)\otimes_{C_0(S(H^\perp))}\mathcal D_\partial$, with a core of fibrewise Schwartz sections with compactly supported $C^{0,\infty}$ coefficients. Neumann inversion using the parametrix estimates for $(\tilde a\pm i\mu)^{-1}$ from \cite[\S\S23--24]{shubinbook}, uniform for $0\le h\le1$ and locally uniform in the base, establishes a regular self-adjoint closure with compact localised resolvents continuous through $h=0$. The compatible, uniformly bounded local resolvents define a global resolvent; properness of $p$ ensures $C_0(B)$-local compactness.

For some $\delta>0$, the differences between $D$ and its groupoid translates have order $m-\delta$. The localised differences between the resolvents of $D$ and its translates are compact and continuous, with norm $O(\mu^{-1-\varepsilon})$ for some $\varepsilon>0$, locally uniformly for $(\gamma,z)$ with $\mathsf s(\gamma)=p(z)$. Integrating these resolvent differences in the formula for the bounded transform proves $\mathcal G$-equivariance modulo locally compact operators, so the transform defines a class in $KK_0^{\mathcal G}(C_0(B),\mathcal D_\partial)$.

By the coherent-state resolution of the identity \cite[Section 2.7]{follandbook}, the maps $s_h(f)=Op_h(e^{h\Delta/4}f)$, with fibrewise Euclidean Laplacian $\Delta$ in unitary frames and $s_0(f)=f$, form a $\mathcal G$-equivariant completely positive contractive section of $e_0$. Since $\ker e_0=C_0((0,1])\otimes I_H^0$ is equivariantly contractible, $[e_0]$ is invertible. Evaluating the class represented by $D$ proves the identity by the definition of $\psi_\partial$.
\end{proof}

\subsubsection{The ground-state class and duality}

Next, we study Poincar\'{e} duality in the context of Szeg\H{o}
operators in families.

\begin{define}
Let $(p:Z\to B,\theta)$ be a proper family of contact manifolds with a $C^{0,\infty}$-action of $\mathcal G$ preserving $\theta$ and a chosen adapted complex structure $J$. We write $[p_0]\in RK_0^{\mathcal G}(I_H^0)$ for the class of the associated $\mathcal G$-invariant ground state projection $p_0\in M(I_H^0)$, extended by zero on the inward summand.
\end{define}

The class is represented by $(p_0I_H^0,0)$, with the module in even degree and $C_0(B)$ acting through $p$. Since $p$ is proper, $fp_0\in I_H^0$ for $f\in C_0(B)$.

Recalling the Rees bundle $\mathcal R_{\mathcal F}$ and the groupoid $\mathbb A_H\mathcal F$, as in Definitions~\ref{def:rees-bundle} and~\ref{def:tangent-adiabatic}, respectively, we have

\begin{lemma}
\label{lem:contact-tangent-semisplittings}
Let $p:Z\to B$ be a proper continuous family of cooriented contact
manifolds, with a $C^{0,\infty}$-action of $\mathcal G$ preserving
the contact form $\theta$ and adapted complex structure $J$.
For the contact filtration $0\subset H_v\subset T_vZ$, evaluation
at zero and restriction to $s=0$,
\[
\begin{aligned}
C^*(\mathbb T_H\mathcal F|_{[0,1]})&\to C^*(T_H\mathcal F),\\
C^*(\mathbb A_H\mathcal F|_{[0,1]^2})&\to C_0(\mathcal R_{\mathcal F}^*),
\end{aligned}
\]
admit $\mathcal G$-equivariant completely positive
contractive sections. So does evaluation at zero for the tangent
deformation of the trivial filtration $0\subset T_vZ$, with quotient
$C_0(T_v^*Z)$. Consequently all three evaluation classes are
invertible in $KK^{\mathcal G}$.
\end{lemma}

\begin{proof}
First, we compress the fibrewise right regular representation $\pi$ of $C^*(T_H\mathcal F)$ through $\mathcal G$-equivariant adjointable isometries $V_t$. The $\mathcal G$-invariant metric $g=\omega(\cdot,J\cdot)+\theta^2$, Reeb splitting and projected Levi--Civita connection determine exponential charts $E_x$ with a continuous $\mathcal G$-invariant radius $\rho(b)>0$. We choose this radius from the minimum injectivity radius and bounds on curvature and the difference of the connections, including first derivatives, on each compact fibre; compare \cite[Section 8]{ehrlichinj}. We put $R(t)=1+|\log t|$ and $\epsilon(t,b)=tR(t)\rho(b)/(tR(t)+\rho(b))$. Pullback through $v\mapsto E_x(\delta_t v)$, with the square root of the Jacobian and a radial cut-off rescaled by $\delta_{\epsilon^{-1}}$ and normalised in $L^2$ in $x$ using Popp volume $\mu_b$, defines $V_t$ from $L^2(Z/B)$ to the Hilbert $C_0(B)$-module with fibres $\int_{Z_b}^{\oplus}L^2((T_H\mathcal F)_x)\,\mu_b(x)$. The compressions $\mathcal Q_t(a)=V_t^*\pi(a)V_t$ are equivariant completely positive contractions.

To prove continuity at $t=0$, let $L_t(a)$ be the extension in the exponential chart of a smooth compactly supported group kernel $a$, cut off outside the chart. Since $R(t)\to\infty$ and $tR(t)^k\to0$ for every fixed $k>0$, the Carnot-coordinate estimates of \cite[Remark 4.20 and Proposition 4.23]{choiponge} and inner products of translated cut-off functions imply $\|\mathcal Q_t(a)-L_t(a)\|_I\to0$, uniformly over compact subsets of $B$. On each compact fibre, $\mathcal Q_t(a)$ is compact with a smooth kernel and depends continuously on $t>0$. Setting $\mathcal Q_0(a)=a$ makes the family continuous at zero; density and contractivity extend the construction to a section of evaluation at zero.

For the other two maps, we take $L=Z\times_pZ$ and $L=\mathbb T_H\mathcal F|_{[0,1]}$, with $M=L^{(0)}$ and $E=\ker D\mathsf r|_M$, and compress multiplication by $f\in C_0(E^*)$. We use Haar densities at the units on $E$ and their dual densities on $E^*$. In $\mathcal G$-equivariant range-fibre exponential charts, with inverse $\operatorname{Exp}^{-1}$, convolution by $(2\pi s)^{-d/2}a_s(g)e^{-i\langle\xi,\operatorname{Exp}^{-1}(g)\rangle/s}$, where $d=\operatorname{rank}E$, $\xi\in E^*_{\mathsf r(g)}$ and $a_s$ is a real radial cut-off of width $\epsilon(s,b)$, defines $W_s:C^*(L)\to L^2(E^*/M)\otimes_{C_0(M)}C^*(L)$. By Plancherel's formula, $W_s^*W_s$ is multiplication by a continuous positive function $m_s$ on $M$. The map $W_sm_s^{-1/2}$ is an adjointable isometry; compressing multiplication by $f$ through it produces equivariant completely positive contractions. Fourier decay proves $I$-norm convergence of their kernels to the inverse Fourier transform of $f$, uniformly over compact subsets of $B$ and in the tangent parameter; compare \cite[Proposition 8.2]{landsmanramazan}. The compressions therefore extend continuously with value $f$ at $s=0$.
\end{proof}

We note the following result relating the class
\[ [Q_Z]=[(L^2(Z/B),2Q_Z-1)] \in KK_1^{\mathcal G}(C_0(Z),C_0(B)), \]
to the ground-state projection $p_0$, using the bounded formal lift supplied by Theorem~\ref{adlkandlkn}.

\begin{lemma}
\label{frgprnfround}
The class $[p_0]$ under the map
\[
\iota\circ Bott:RK_0^{\mathcal G}(I_H^0)\to
RK_1^{\mathcal G}(C^*(T_H\mathcal F)),
\]
defined by $I_\Gamma=\Sigma I_H^0$ and the ideal inclusion $\iota:I_\Gamma\hookrightarrow C^*(T_H\mathcal F)$, satisfies
\[
PD_H\bigl(\iota\circ Bott[p_0]\bigr)=[Q_Z]
\in KK_1^{\mathcal G}(C_0(Z),C_0(B)).
\]
\end{lemma}

\begin{proof}
We write $r=|\lambda(R)|$ for a nonzero central covector $\lambda$, and the suspension is oriented by increasing $\log r$. For a smooth cutoff $\chi(r)$ which is zero near zero and one for large $r$, put $q=\chi(r)p_0$, extended by zero on abelian representations. The unitary $\exp(2\pi i\chi(r))$ on the ground-state line has winding $+1$ in $\log r$, so $(C^*(T_H\mathcal F),2q-1)$ represents $\nu(\iota\circ Bott[p_0])$ \cite[Remark 4.7.2]{baumvanerp}.

Following the tangent-groupoid construction in \cite[proof of Theorem 5.4.1]{baumvanerp}, we quantise the ground-state cosymbol in the calculus of Subsection~\ref{subsec:longitudinal-calculus}, symmetrise the lift and apply the construction in the proof of Theorem~\ref{adlkandlkn}. The resulting positive contraction $\pmb Q$ satisfies $\mathrm{ev}_0(\pmb Q)=q$ modulo locally compact operators, while $\mathrm{ev}_1(\pmb Q)$ is a bounded formal Szegő projection. Locally uniform negative-order estimates verify the Kasparov conditions for $(C^*(\mathbb T_H\mathcal F|_{[0,1]}),2\pmb Q-1)$, with $C_0(Z)$ acting by range multiplication. The endpoint classes, using Morita equivalence at one, are
\[
\begin{aligned}
\relax[(C^*(T_H\mathcal F),2\mathrm{ev}_0(\pmb Q)-1)]
&=\nu(\iota\circ Bott[p_0]),\\
[(L^2(Z/B),2\mathrm{ev}_1(\pmb Q)-1)]&=[Q_Z].
\end{aligned}
\]
By Lemma~\ref{lem:contact-tangent-semisplittings}, $[\mathrm{ev}_0]$ is invertible, and Definition~\ref{def:filtered-duality} proves the identity.
\end{proof}

\subsection{From Szegő to Dirac}
\label{szegpwrong}

The main result of this subsection identifies the $KK$-class of a family of formal Szegő projections with the fibrewise spin$^c$ Dirac class. We first consider actions by isometric contactomorphisms
for $\theta$ and $J$.

\begin{theorem}
\label{equitotimr}
Let $(p:Z\to B,\theta)$ be a proper continuous family of cooriented contact manifolds with a $C^{0,\infty}$-action of $\mathcal G$ preserving $\theta$ and an adapted complex structure $J$. The Szegő class of Definition~\ref{defnefnada} satisfies
\[
[Q_Z]=[p_!]\in KK_1^{\mathcal G}(C_0(Z),C_0(B)),
\]
where $[p_!]$ is the class of the fibrewise Dirac operator for the $\mathcal G$-invariant adapted metric and contact spin$^c$ structure.
\end{theorem}

This establishes the comparison announced in Theorem~\ref{mainthm1}. The proof of Theorem~\ref{equitotimr} occupies the next three subsubsections. We also obtain

\begin{cor}
\label{thm:gamma-szego-dirac}
Let $p:Z\to B$ be a proper continuous family of cooriented contact manifolds, with a $C^{0,\infty}$-action of $\mathcal G\rightrightarrows B$ by coorientation preserving contactomorphisms (not necessarily preserving an adapted complex structure \( J \)). If $\mathcal G$ has a $\gamma$-element, the classes of Definition~\ref{defclass} satisfy
\[
[Q_Z]^\gamma=[p_!]^\gamma \in KK_1^{\mathcal G}(C_0(Z),C_0(B)).
\]
\end{cor}

\begin{proof}
For the proper family $Z\times_B\mathcal E\mathcal G\to\mathcal E\mathcal G$,
the Szegő and Dirac classes agree by Theorem~\ref{equitotimr}.
The classes $[Q_Z]^\gamma$ and $[p_!]^\gamma$ therefore have equal
pullbacks, and uniqueness in Proposition~\ref{thm:gamma-class-properties}
proves their equality.
\end{proof}

\subsubsection{Reducing the proof of Theorem \ref{equitotimr} to $K$-theory}
\label{proofof56}

The first step in the proof of Theorem \ref{equitotimr} will be to transfer the problem to a $K$-theory computation with Heisenberg symbols after which a lengthier diagram chase will ensue.

The adapted metric induces $\mathcal G$-invariant inner products on the contact filtration quotients, and the Reeb splitting is $\mathcal G$-equivariant. By Proposition~\ref{lem:osculating-evaluation} and Lemma~\ref{lem:contact-tangent-semisplittings}, the four maps in Theorem~\ref{thm:filtered-duality-compatibility} admit $\mathcal G$-equivariant completely positive contractive sections. We apply that theorem to the right-hand triangle and Proposition~\ref{prop:contact-deformation-naturality} to the left-hand square to obtain the following commutative diagram, with $\psi$, $PD_H$ and $PD$ as in Definitions~\ref{def:graded-deformation-class} and~\ref{def:filtered-duality}.

\[
\begin{tikzcd}
RK_0^{\mathcal{G}}(I_H^0)\arrow[dr]\arrow[d,"Bott"]&\\
RK_1^{\mathcal{G}}(I_\Gamma)\arrow[r,"\iota"]&RK_1^{\mathcal{G}}(C^*(T_H\mathcal{F}))\arrow[r, "PD_H"]&K^1_{\mathcal{G}}(C_0(Z)) \\
RK_1^{\mathcal{G}}(C_0(\Xi^*))\arrow[u,"\psi_\Xi"]\arrow[r,"\rho"]&RK_1^{\mathcal{G}}(C_0(T_v^*Z))\arrow[u,"\psi"]\arrow[ur,"PD"]&
\end{tikzcd}.
\]
Here $\rho:RK_1^{\mathcal{G}}(C_0(\Xi^*))\to RK_1^{\mathcal{G}}(C_0(T_v^*Z))$ is induced from the open inclusion $\Xi^*\subseteq T_v^*Z$ using the Reeb splitting, and we use the shortened notations 
$$RK_*^{\mathcal{G}}(A):=KK_*^{\mathcal{G}}(C_0(B),A)\qquad\mbox{and}\qquad K^*_{\mathcal{G}}(A):=KK_*^{\mathcal{G}}(A,C_0(B)),$$
for a $\mathcal{G}$-$C^*$-algebra $A$.

\begin{lemma}
\label{anelement}
Under the hypotheses of Theorem~\ref{equitotimr}, its equality follows if there exists an element 
$$x\in RK_1^{\mathcal{G}}(C_0( \Xi^*))$$
such that 
\begin{enumerate}
\item $\rho(x)\in RK_1^{\mathcal{G}}(C_0(T_v^*Z))$ is the symbol class of the fibrewise Dirac operator, and
\item $ \psi_\Xi(x)=Bott([p_0])$.
\end{enumerate}
\end{lemma}

\begin{proof}
Indeed, if such an $x$ exists, taking $x$ through the diagram up then to the right produces $[Q_Z]\in K^1_{\mathcal{G}}(C_0(Z))$ by (2) and the fact that the $K$-theory element $[p_0]\in RK_0^{\mathcal{G}}(I_H^0)$ is mapped to $[Q_Z]\in K^1_{\mathcal{G}}(C_0(Z))$ under the top horizontal maps, by Lemma \ref{frgprnfround}. Taking $x$ through the diagram to the right then up produces $PD(\rho(x))\in K^1_{\mathcal{G}}(C_0(Z))$ which is $[p_!]\in K^1_{\mathcal{G}}(C_0(Z))$ by (1) and Kasparov's index theorem. Since the diagram commutes, the proof is complete.
\end{proof}

\subsubsection{Constructing $x$}

Let us now construct the element $x\in RK_1^{\mathcal{G}}(C_0(\Xi^*))$ alluded to in Lemma~\ref{anelement}. The symplectic structure on $\Xi^*\to\Gamma$ is induced by the Kirillov form on $\Xi$. We use the $\mathcal G$-invariant adapted metric $\omega(\cdot,J\cdot)$ on $H$, extended by zero on the Reeb direction, and $\omega(\cdot,J\cdot)+\theta^2$ on $T_vZ$. The canonical horizontal spinor bundle is
\[
S_H=\Lambda^{0,*}H^*,\qquad \gamma_2=(-1)^{\deg}.
\]
We use self-adjoint Clifford multiplication
\[
c_H(\eta)=\sqrt2\bigl(\varepsilon(\eta^{0,1})+\varepsilon(\eta^{0,1})^*\bigr),
\qquad c_H(\eta)^2=|\eta|^2,
\]
where $\varepsilon$ denotes exterior multiplication. Clifford multiplication anticommutes with $\gamma_2$. Write $S_\Xi\to\Xi^*$ for the pullback of $S_H$ on the outward component and of the analogous spinor bundle for $-J$ on the inward component.

For $\xi=(\eta,\lambda)\in\Xi^*$, put $r=|\lambda(R)|>0$. The symplectic map from the slice over $\pm\theta$ to the fibre over $\pm r\theta$ is $v\mapsto r^{-1/2}v$; its dual gives the slice covector $\zeta=r^{-1/2}\eta$. Thus
\[
\Xi^*\cong\Xi_\partial^*\times(0,\infty),\qquad
\xi\longmapsto(\zeta,r).
\]
This identification is $\mathcal G$-equivariant because the action preserves $\theta$ and $J$.

We introduce an unbounded cycle for $RK_1^{\mathcal G}(C_0(\Xi^*))$ as $(\mathpzc E,c)$, where $\mathpzc E=C_0(\Xi^*,S_\Xi)$ has its natural Hilbert \( C_0(\Xi^*) \)-module structure and representation of $C_0(B)$, with the spinor grading forgotten, and
\[
cf(\xi)=\bigl(c_\partial(\zeta)+(\log r)\gamma_2\bigr)f(\xi),
\qquad f\in C_c(\Xi^*,S_\Xi).
\]
Here $c_\partial$ is Clifford multiplication on the radial slice; on the outward component it is $c_H$. Since $c^2=|\zeta|^2+(\log r)^2$, pointwise functional calculus and properness of $p$ verify the conditions for an unbounded cycle. The logarithm identifies each radial half-line with $\R$, tending to $-\infty$ towards the zero covector and to $+\infty$ at infinite radius.

Following the outward/inward splitting~\eqref{decomeodmad}, write
\[
(\mathpzc E,c)=(\mathpzc E_\rightarrow,c_\rightarrow)\oplus
(\mathpzc E_\leftarrow,c_\leftarrow).
\]
We define
\[
x=[(\mathpzc E_\rightarrow,c_\rightarrow)]
\in RK_1^{\mathcal G}(C_0(\Xi^*)).
\]

\begin{lemma}
\label{lemmaa}
The class $\rho(x)\in RK_1^{\mathcal G}(C_0(T_v^*Z))$ is the symbol class of the fibrewise spin$^c$ Dirac operator.
\end{lemma}

\begin{proof}
The Reeb splitting identifies the spin$^c$ Dirac symbol with $D_0=c_H(\eta)+s\gamma_2$; write $U_0$ for its Cayley transform. For $0<t\le1$, put $w=1+ts-t^2$ and, where $w>0$, set
\[
D_t=c_H(\eta/\sqrt w)+\frac{\log w}{t}\gamma_2,
\qquad U_t=(D_t-i)(D_t+i)^{-1}.
\]
Extend $U_t$ by $1$ where $w\le0$. Continuity at $w=0$ follows from
$\|U_t-1\|\le2(1+(\log w/t)^2)^{-1/2}$, and $D_t\to D_0$
locally as $t\to0$.

The scalar square $D_t^2=|\eta|^2/w+(\log w/t)^2$ has sublevel
sets bounded in $(\eta,s)$ uniformly for $0<t\le1$. Thus $U_t-1$
vanishes uniformly at infinity. These invariant operators define a
$\mathcal G$-equivariant homotopy, with the required local compactness
ensured by properness of $p$. Its endpoints are the Dirac symbol and, since $w=s$ at $t=1$, the representative of $\rho(x)$.
\end{proof}

\subsubsection{The deformation map applied to $x$}
\label{subsec:deformation-on-x}
For later computational purposes, we also compute the inverse image of $x$ under the Bott isomorphism
\[
\operatorname{Bott}:RK_0^{\mathcal G}(C_0(\Xi_\partial^*))
\to RK_1^{\mathcal G}(C_0(\Xi^*)).
\]
The slice module $C_0(\Xi_\partial^*,S_\Xi)$ carries its spinor grading. Clifford multiplication $c_\partial$ is odd, self-adjoint and regular, with core $C_c(\Xi_\partial^*,S_\Xi)$ and square $|\zeta|^2$. Properness of $p$ again gives locally compact resolvents. Again, we split following~\eqref{decomeodmad} into outward/inward directions and define
\[
x_\partial=[(C_0(\Xi_{\partial,\rightarrow}^*,S_\Xi),c_{\partial,\rightarrow})]
\in RK_0^{\mathcal G}(C_0(\Xi_\partial^*)).
\]

The following is a consequence of the construction of $x$ and
Kucerovsky's theorem \cite{dantheman}.

\begin{lemma}
\label{lemma3}
The image of $x_\partial$ under Bott suspension in the coordinate $\log r$ is $x$.
\end{lemma}

\begin{proof}
The positive suspension class is represented by multiplication by $u$ on $C_0(\R)$. Its Cayley unitary $(u-i)/(u+i)$ has winding number $+1$ for increasing $u$. By Kucerovsky's criterion~\cite[Theorem~13]{dantheman}, the exterior product, with the even slice cycle first, is represented on the ungraded tensor product by
\[
c_{\partial,\rightarrow}+u\gamma_2.
\]
The construction is $\mathcal G$-equivariant. Taking $u=\log r$ gives $c_\rightarrow$, with the orientation fixed in Lemma~\ref{frgprnfround}, proving $\operatorname{Bott}(x_\partial)=x$.
\end{proof}

To prove that $\psi_\Xi(x)=Bott([p_0])$ will require additional work, which we break up into a series of computations. We shall first construct a particular class $[\delta]\in RK_0^{\mathcal G}(I_H^0)$. We use the canonical horizontal spinor bundle $S_H$ and Clifford multiplier $c_H$ fixed above. In a local orthonormal horizontal frame $X_1,\ldots,X_{2n}$, a horizontal family Dirac operator with principal symbol $c_H$ has the form
\[
-i\sum_{j=1}^{2n}c_H(e^j)X_j
\]
modulo an operator of order zero, where $e^j$ is the dual frame. We introduce the graded $\mathcal G$-equivariant Hilbert $I_H^0$-module
\[
\mathpzc S=C_0(Z,S_H)\otimes_{C_0(Z)}I_H^0.
\]
On $\mathpzc S$, quantisation of $c_H$ defines the odd multiplier $\delta=\operatorname{Op}(c_H)$, initially on finite sums $s\otimes k$ with $s\in C_c^{0,\infty}(Z,S_H)$ and $k\in I_H^{0,\infty}$. By Proposition~\ref{quanequa}, its closure is regular and self-adjoint with $C_0(B)$-locally compact resolvents, so $(\mathpzc S,\delta)$ represents a class in $RK_0^{\mathcal G}(I_H^0)$. The decomposition~\eqref{decomeodmad} into outward and inward components is
\[
(\mathpzc S,\delta)=(\mathpzc S_\rightarrow,\delta_\rightarrow)
\oplus(\mathpzc S_\leftarrow,\delta_\leftarrow).
\]

We compute the square in a unitary frame $E_j,JE_j$ of $H$. The
osculating bracket is $[E_j,JE_k]=-\delta_{jk}R$. The oscillator
representation and Clifford relations give
\[
\delta_\rightarrow^2=2(N_{\mathrm{bos}}+N_{\mathrm{ext}}),
\qquad
\delta_\leftarrow^2=2(N_{\mathrm{bos}}+n-N_{\mathrm{ext}}),
\]
where $N_{\mathrm{bos}}$ is Fock degree and $N_{\mathrm{ext}}$ is
exterior degree on $S_H$;
cf.~\cite[Proposition~3.2.9(ii)]{hasselmannthesis} for the Clifford
computation. These formulas are unchanged by unitary changes of frame
and therefore define $\mathcal G$-equivariant families. 

\begin{lemma}
\label{lemmab}
The class
\( [\delta_\rightarrow]=[(\mathpzc S_\rightarrow,\delta_\rightarrow)]
\)
is equal to $[p_0]$ in \( RK_0^{\mathcal G}(I_H^0) \).
\end{lemma}

\begin{proof}
We note that $[p_0]$ is represented by the cycle $(p_0I_H^0,0)$.
The square computation identifies the outward kernel with the Fock vacuum
tensored with $\Lambda^{0,0}H^*$, both canonical $\mathcal G$-invariant trivial
lines, and the spinor degree is even. On the complement,
$\delta_\rightarrow^2\ge2$, so its bounded transform is equivariantly
homotopic to $\operatorname{sign}(\delta_\rightarrow)$. This
commutes with $C_0(B)$ and is an odd self-adjoint unitary, hence its
cycle is degenerate. The even kernel cycle remains.
\end{proof}

By combining Proposition~\ref{quanequa} with Lemma~\ref{lemma3}, we obtain

\begin{lemma}
\label{lemmac}
The element $x\in RK_1^{\mathcal G}(C_0(\Xi^*))$ satisfies
\[
Bott([\delta_\rightarrow])=\psi_\Xi(x).
\]
\end{lemma}

Since Lemmas~\ref{lemmab} and~\ref{lemmac} prove condition (2) of Lemma~\ref{anelement} and (1) holds by Lemma~\ref{lemmaa}, we may conclude that Theorem~\ref{equitotimr} holds.

\section{The index theorem for contact degree in families}

We now turn to study the contact degree in families, and to prove
the family index theorem~\ref{mainthm2} from the introduction.
The situation at hand is that we have a proper continuous family
of cooriented contact manifolds $(p:Z\to B,\theta)$ over a compact
base $B$. We have a family of fibrewise coorientation preserving
contactomorphisms $\chi:Z\to Z$ and also we assume that
\[
p\circ\chi=p.
\]
The groupoid we consider in this section is the étale transformation
groupoid $\mathcal{G}:=(B\times\R)\rtimes\Z\rightrightarrows B\times\R$,
where $\Z$ acts on $B\times\R$ via translation in the second factor.
Since $\Z$ acts properly on $\R$, the groupoid $\mathcal{G}$ is proper.
It therefore acts properly on $Z\times\R$ with anchor
$p\times\mathrm{id}_\R$ and diagonal action
\[
k\cdot(z,t)=(\chi^{-k}(z),t+k).
\]
The induced unitary identifying the fibre
at $t$ with the fibre at $t+1$ is $U_\chi$.
Note that we use $\chi^{-1}$ rather than $\chi$
to act as \( 1 \in \mathbb{Z} \) on $Z$, so that the action on functions is
the pullback $f\mapsto f\circ\chi$ used in Epstein--Melrose's
definition of contact degree \cite[Section~1]{epsteinmelsrose}.

As in Subsection~1.2, the fibrewise Popp volume form $\mu$ allows us to express
the adjointable unitary $U_\chi$ on $L^2(Z/B)$ by
\[
U_\chi f=\left(\frac{\chi^*\mu}{\mu}\right)^{1/2}f\circ\chi,
\qquad U_\chi^*=U_{\chi^{-1}}.
\]

\subsection{Contact degree in families}

\subsubsection{Definition and properties of contact degree}
\label{subsec:contact-degree-properties}

In this subsection, we restrict our attention to compact families
of contact manifolds $(p:Z\to B,\theta)$ in order to allow for
Fredholm theory.

\begin{prop}
\label{prop:family-szego-fredholm}
Any ordered pair of families of Szegő projections $(P_Z,P_Z')$
is a $C(B)$-Fredholm pair on $L^2(Z/B)$.
For any formal Szegő projection $Q_Z$ and coorientation preserving
fibrewise contactomorphism $\chi$, the operator
\[
Q_ZU_\chi Q_Z+1-Q_Z
\]
is $C(B)$-Fredholm.
\end{prop}

\begin{proof}
In a common Schr\"odinger model, the ground-state vectors for
any two adapted complex structures have the form
$c\exp(-\langle x,Ax\rangle/2)$, with $\operatorname{Re}A>0$,
and have nonzero overlap; cf.~\cite[Section 1]{epsteinmelsrose}.
Thus $p_0p_0'p_0$ is a strictly positive multiple of $p_0$ in
the outward representations, and $1-Q_Z+Q_ZQ_Z'Q_Z$ is
$H$-elliptic for any two formal Szegő projections.
By Theorems~\ref{rokckclad} and~\ref{fredfabulous}, the operators
$1-P_Z+P_ZP_Z'P_Z$ and $1-P_Z'+P_Z'P_ZP_Z'$ are Fredholm.
This proves Fredholmness for pairs of exact Szegő projections.

Write $T=Q_ZU_\chi Q_Z+1-Q_Z$. Since $Q_Z^2-Q_Z$
is compact, $T^*T$ and $TT^*$ have the form $1-Q_Z+Q_ZQ'Q_Z$ modulo
compact operators, with $Q'=U_\chi^*Q_ZU_\chi$ and $Q'=U_\chi Q_ZU_\chi^*$ respectively.
Conjugation transports the ground states, so both products have
parametrices and $T$ is invertible modulo compact operators.
\end{proof}

\begin{define}
\label{def:family-contact-degree}
The contact degree of a coorientation preserving fibrewise
contactomorphism $\chi:Z\to Z$ is
\[
\cdeg(\chi)=
\operatorname{ind}_{C(B)}(Q_ZU_\chi Q_Z+1-Q_Z)\in K^0(B),
\]
where $Q_Z\in\mathrm{FSz}(Z/B)$.
\end{define}

\begin{remark}
\label{rem:family-relative-index}
When an exact Szegő projection $P_Z$ exists, the contact degree
also has the relative-index interpretation of Epstein and Melrose
\cite[Section 1]{epsteinmelsrose}. For exact Szegő projections we use
the relative-index convention
\[
\textnormal{r-ind}(P_Z,P_Z'):=
\operatorname{ind}_{C(B)}\bigl(P_Z:P_Z'L^2(Z/B)\to P_ZL^2(Z/B)\bigr).
\]
Since $U_\chi$ maps $P_ZL^2(Z/B)$ unitarily onto
$(U_\chi P_ZU_\chi^*)L^2(Z/B)$, we have
\[
\begin{aligned}
\cdeg(\chi)
&=\operatorname{ind}_{C(B)}
\bigl(P_ZU_\chi:P_ZL^2(Z/B)\to P_ZL^2(Z/B)\bigr)\\
&=\textnormal{r-ind}(P_Z,U_\chi P_ZU_\chi^*).
\end{aligned}
\]
\end{remark}

We write $\mathrm{Cont}(Z/B,H_v)_+$ for the group of coorientation
preserving fibrewise contactomorphisms, with its $C^{0,\infty}$ topology.

\begin{prop}
\label{prop:contact-degree-properties}
The contact degree is independent of the formal Szegő projection
$Q_Z$ and its adapted complex structure. It is a group homomorphism,
is constant under contact isotopy, and descends to
\[
\cdeg:\pi_0(\mathrm{Cont}(Z/B,H_v)_+)\to K^0(B),
\]
on the path components of the contactomorphism group.
\end{prop}

\begin{proof}
Any two formal Szegő projections can be joined by a norm-continuous
path $Q_t$, by Lemma~\ref{lem:formal-szego-paths} and the local
$L^2$ estimates. The operators $Q_tU_\chi Q_t+1-Q_t$ are Fredholm
by Proposition~\ref{prop:family-szego-fredholm}, so their index is constant.

For additivity, we deform the product of the operators defining
$\cdeg(\chi)$ and $\cdeg(\chi')$ to the operator defining
$\cdeg(\chi'\circ\chi)$, following \cite[Section 1]{epsteinmelsrose}.
We take a path of formal Szegő projections $Q_t$ from $Q_Z$
to $U_\chi^*Q_ZU_\chi$ and put
\[
A_t:=Q_ZU_\chi Q_tU_{\chi'}Q_Z+1-Q_Z.
\]
The first term of $A_t$ is
$Q_Z(U_\chi Q_tU_\chi^*)U_{\chi'\circ\chi}Q_Z$.
In an outward representation, it transports the ground-state line
of $Q_Z$ by $U_{\chi'\circ\chi}$ and then projects onto the ground-state
lines of $U_\chi Q_tU_\chi^*$ and $Q_Z$, in that order.
Both projections between lines are nonzero by the Gaussian calculation
in the proof of Proposition~\ref{prop:family-szego-fredholm}.
Thus $A_t^*A_t$ and $A_tA_t^*$ are $H$-elliptic, so $A_t$ is Fredholm.
Modulo compact operators, we have
\[
\begin{aligned}
A_0&=(Q_ZU_\chi Q_Z+1-Q_Z)(Q_ZU_{\chi'}Q_Z+1-Q_Z),\\
A_1&=Q_ZU_{\chi'\circ\chi}Q_Z+1-Q_Z,
\end{aligned}
\]
since $Q_Z^2-Q_Z$ is compact and $U_\chi U_{\chi'}=U_{\chi'\circ\chi}$.
Homotopy invariance and additivity of the index prove additivity
of the contact degree.

Finally, for a contact isotopy $\chi_t$, the operators
$Q_ZU_{\chi_t}Q_Z+1-Q_Z$ form a Fredholm family over $B\times[0,1]$
by Proposition~\ref{prop:family-szego-fredholm}. Their index in
$K^0(B\times[0,1])$ has equal endpoint evaluations in $K^0(B)$.
\end{proof}

\subsubsection{The family index theorem}

\begin{prop}
\label{prop:formal-szego-interpolation}
Assume that $Q_Z\in\mathrm{FSz}^J(Z/B)$ is a family of formal
Szegő projections. Then there is a $\mathcal{G}$-invariant family
of formal Szegő projections
$Q_{Z\times\R}\in\mathrm{FSz}(Z\times\R/B\times\R)$,
smooth in $\R$, such that
\[
Q_0=Q_Z,\qquad Q_{t+1}=U_\chi Q_tU_\chi^*.
\]
\end{prop}

In fact, we can produce an $H$-elliptic
$A=(A_t)_{t\in\R}\in\Psi_H^1(Z\times\R/B\times\R)$
by choosing a positive $H$-elliptic order-reduction family
$\Lambda_t$ with the same $\mathcal G$-equivariance and setting
\[
A_t=Q_t\Lambda_tQ_t-(1-Q_t)\Lambda_t(1-Q_t).
\]
Its cosymbol is positive on the ground-state line and negative
on its complement. Thus
\begin{itemize}
\item the family $A=(A_t)_{t\in\R}$ is smooth in $\R$ and
constant in the endpoint collars;
\item $A$ is $\mathcal{G}$-invariant in the sense that
$A_{t+1}=U_\chi A_tU_\chi^*$;
\item each $A_t$ is self-adjoint and regular, with domain
$W_H^1(Z/B)$ and compact resolvent; and
\item \( A_t(1+A_t^2)^{-1/2}-(2Q_t-1) \in\mathbb K_{C(B)}(L^2(Z/B)) \).
\end{itemize}
The domain and resolvent assertions follow from
Corollary~\ref{unbounded-fredholm-family}; the last assertion follows
from the agreement of the bounded-transform cosymbols.
By construction, $(L^2(Z\times\R/B\times\R),A)$ is an unbounded
cycle for $KK_1^{\mathcal G}(C_0(Z\times\R),C_0(B\times\R))$
that represents $[Q_{Z\times\R}]$.

On the Hilbert $C(B)$-module $L^2(Z\times[0,1]/B)$,
we write $D_A$ for the closure of $\partial_t+A_t$ with domain
\[
\mathrm{Dom}(D_A)=
\{f\in W^{1,2}([0,1],L^2(Z/B))\cap L^2([0,1],W_H^1(Z/B)):
f(1)=U_\chi f(0)\}.
\]
Here $W^{1,2}([0,1],L^2(Z/B))$ consists of the elements with one
$t$-derivative in $L^2(Z\times[0,1]/B)$. Cutting the mapping torus
identifies its fibrewise $L^2$ module with this interval module; the twisted
boundary condition specifies the domain of $D_A$.

\begin{lemma}
\label{aldkadlknaljag}
The operator $D_A$ is a regular $C(B)$-Fredholm operator and
\[
\ind_{C(B)}(D_A)=\cdeg(\chi).
\]
\end{lemma}

\begin{proof}
The graph norms of $A_t$ are equivalent to the fixed Sobolev
norm on $W_H^1$, uniformly for $t\in[0,1]$, and
$A_t:W_H^1\to L^2$ depends smoothly on $t$ in operator norm.
The proof of \cite[Proposition 3.16]{vandenDungenIndex}, applied
on intervals covering the circle, gives a regular self-adjoint
double of $D_A$.
The compact inclusion
$W_H^1\hookrightarrow L^2$ implies that this self-adjoint double has
compact resolvent by
\cite[Proposition 4.1]{vandenDungenIndex}, so $D_A$ is regular
and $C(B)$-Fredholm.

We compute $\ind_{C(B)}(D_A)$ by relating it first to a spectral flow
and then to a relative index. Since $A_0$ need not be invertible, we
add the constant periodic operator $\partial_t-A_0$, whose index
is zero. A bounded off-diagonal perturbation of $A_t\oplus(-A_0)$,
compact from $W_H^1\oplus W_H^1$ to $L^2\oplus L^2$ and constant
in the endpoint collars, leaves the index unchanged and gives a
path $\widehat A_t$ with endpoints
\[
\widehat A_0=\begin{bmatrix}A_0&1\\1&-A_0\end{bmatrix},
\qquad \widehat A_1=W\widehat A_0W^*,\qquad W=U_\chi\oplus1,
\]
which are invertible.

The positive spectral projections of $\widehat A_0$ and $\widehat A_1$ are
$\widehat P_j=1_{[0,\infty)}(\widehat A_j)$, $j=0,1$. The path of
projections represented modulo compact operators by
$\operatorname{diag}(Q_t,1-Q_0)$ lifts starting at $\widehat P_0$
to a spectral section $R_t$. This spectral section yields local
compact perturbations making $\widehat A_t$ invertible; see
\cite[Lemma 3.1 and Section 3.1]{WahlSpectralFlow}.
After cutting the circle at the collars identified by $W$ and
extending the path constantly, we apply
\cite[Theorem 4.7 and Corollary 5.16]{vandenDungenIndex} to obtain
\begin{align*}
\ind_{C(B)}(D_A)&=\operatorname{sf}_{C(B)}(\widehat A_t)\\
&=\textnormal{r-ind}(\widehat P_0,R_0)
  -\textnormal{r-ind}(\widehat P_1,R_1)\\
&=\textnormal{r-ind}(\widehat P_0,\widehat P_1).
\end{align*}
Cf. \cite[Section 3.1]{WahlSpectralFlow}.
For the last equality, note that Proposition~\ref{prop:family-szego-fredholm}
makes $(\widehat P_0,R_t)$ a Fredholm pair with constant relative
index and that $R_1-\widehat P_1$ is compact.

Finally, $\widehat P_0=\operatorname{diag}(Q_Z,1-Q_Z)$ modulo compact
operators and $\widehat P_1=W\widehat P_0W^*$, so their relative
index is the index of $(Q_ZU_\chi Q_Z+1-Q_Z)\oplus1$, which is
$\cdeg(\chi)$ by Definition~\ref{def:family-contact-degree}.
\end{proof}

Recall the construction of the fibrewise mapping torus from the introduction
$$\tilde{p}_\chi:T(\chi)\to B,\qquad T(\chi):=(Z\times\R)/\Z.$$
We consider the mapping
$$\kappa:KK_*^\mathcal{G}(C_0(Z\times\R),C_0(B\times\R))\to KK_{*+1}^B(C(T(\chi)),C(B)),$$
defined as the composition of the maps
\begin{align*}
KK_*^\mathcal{G}(C_0(Z\times\R),C_0(B\times\R))
&\to KK_*^{B\rtimes\Z}(C_0(Z\times\R),C_0(B\times\R))\\
&\xrightarrow{\otimes_{C_0(B\times\R)}\alpha}
KK_{*+1}^{B\rtimes\Z}(C_0(Z\times\R),C(B))\\
&\xrightarrow{\Psi^\Z}KK_{*+1}^B(C_0(Z\times\R)\rtimes\Z,C(B))\\
&\xrightarrow{\sim} KK_{*+1}^B(C(T(\chi)),C(B)),
\end{align*}
where the first map is the forgetful map,
$\alpha=[(L^2(B\times\R/B),-i\partial_t)]$ is the Dirac
class (cf. Subsection~2.1.1), and the third map is the dual Green--Julg
isomorphism. The last isomorphism is induced by the Green imprimitivity
Morita equivalence of $C_0(Z\times\R)\rtimes\Z$ and $C(T(\chi))$.
The reader should note that
$\kappa[Q_{Z\times\R}]\in KK_0^B(C(T(\chi)),C(B))$.

\begin{theorem}
\label{thm:mapping-torus-szego-pairing}
Consider a compact family of contact manifolds $(p:Z\to B,\theta)$, and a family of fibrewise contactomorphisms $\chi:Z\to Z$ with $p\circ \chi=p$.
It then holds that
$$[1_{T(\chi)}]\otimes_{C(T(\chi))}\kappa[Q_{Z\times\R}]=\cdeg(\chi),$$
where $[1_{T(\chi)}]\in KK_0^B(C(B),C(T(\chi)))$ denotes the class of the trivial line bundle.
\end{theorem}

\begin{proof}
We first describe $\kappa[Q_{Z\times\R}]$ in some more detail using
its unbounded representative $(L^2(Z\times\R/B\times\R),A)$.
We have by Kucerovsky's theorem \cite[Theorem 13]{dantheman} that
$[Q_{Z\times\R}]\otimes_{C_0(B\times\R)}\alpha$ has the unbounded
representative
\[
\left(L^2(Z\times\R/B)^{\oplus2},
\begin{bmatrix}0&A-\partial_t\\A+\partial_t&0\end{bmatrix}\right).
\]
Therefore, the image of
$[Q_{Z\times\R}]\otimes_{C_0(B\times\R)}\alpha$
under the dual Green--Julg isomorphism and Green imprimitivity
is represented by the self-adjoint double of $D_A$.
The theorem now follows from Lemma~\ref{aldkadlknaljag}.
\end{proof}

\begin{prop}
\label{0factorprop}
Consider a compact family of contact manifolds $(p:Z\to B,\theta)$, and a family of fibrewise contactomorphisms $\chi:Z\to Z$ with $p\circ \chi=p$. Let $p\times \mathrm{id}_\R:Z\times \R\to B\times \R$ denote the projection and $[(p\times \mathrm{id}_\R)_!]\in KK_1^\mathcal{G}(C_0(Z\times \R),C_0(B\times \R))$ the associated shriek class. It then holds that 
$$\kappa[(p\times\mathrm{id}_\R)_!]=[(\tilde{p}_\chi)_!],$$
and, in particular,
$$ \Psi^\Z([Q_{Z\times\R}]\otimes_{C_0(B\times\R)}\alpha)=[(\tilde{p}_\chi)_!]\in KK_0^B(C(T(\chi)),C(B)).$$
\end{prop}

In the final statement, we identify $C(T(\chi))$ and $C_0(Z\times\R)\rtimes\Z$ in $KK$-theory by Morita equivalence.

\begin{proof}
We choose a $\mathcal G$-invariant contact form $\theta_t$ and adapted
complex structure $J_t$ on $Z\times\R$, and write $R_t$ for the
Reeb field. The product of the vertical Dirac symbol of
Subsection~\ref{szegpwrong} with that of $-i\partial_t$ is the
spin$^c$ Dirac symbol for the splitting
\[
T_vT(\chi)=H_v\oplus\R R_t\oplus\R\partial_t,
\qquad JR_t=\partial_t,
\]
with $J_t$ on $H_v$. After taking the Kasparov product with
$\alpha$ and applying the dual Green--Julg isomorphism and Green
imprimitivity, we therefore obtain $[(\tilde p_\chi)_!]$.
The second assertion follows from Theorem~\ref{equitotimr} and the
definition of $\kappa$.
\end{proof}

Combining Theorems~\ref{thm:mapping-torus-szego-pairing} and \ref{equitotimr} and Proposition~\ref{0factorprop}, we obtain

\begin{cor}
\label{factorprop}
For a compact family of contact manifolds $(p:Z\to B,\theta)$, and a family of fibrewise contactomorphisms $\chi:Z\to Z$ with $p\circ \chi=p$, we have that
$$\cdeg(\chi)=[1_{T(\chi)}]\otimes_{C(T(\chi))}[(\tilde{p}_\chi)_!]\in KK_0^B(C(B),C(B))=K^0(B),$$
so $\cdeg(\chi)\in K^0(B)$ is the fibrewise index of the fibrewise Dirac operator on $\tilde{p}_\chi:T(\chi)\to B$.
\end{cor}

\subsection{Vanishing results for the contact degree}

\label{vanishingsection}
In this section we will summarize vanishing results for the contact degree. We expect that they are all known by experts in the case $B=\{ {\rm pt}\}$. The reason for vanishing can depend on the topology of the contact manifold, the topology of the Lie group acting or the dynamics of the group on the space. Throughout this section, we will continue to consider actions by the étale groupoid $\mathcal{G}=B\times \Z$, for a trivial action on $B$. We will sometimes consider proper families as well as compact ones.

\subsubsection{Toeplitz operators and Reeb invariant metrics}

Given a family of exact Szegő projections \(P_Z\) we can construct an algebra of operators with commutative symbols. In the recent paper \cite[Section~5.3]{erfclem} Cren and the fourth listed author defined families of Toeplitz operators in the smooth category. This notion translates verbatim to continuous families of contact manifolds.

\begin{define}
    Let \((Z\to B,\theta)\) be a proper continuous family of contact manifolds and \(P_Z\in \mathrm{Sz}(Z/B)\). We define the space of Toeplitz operators of order \(m\) as
    \[
    \mathcal{T}^m(Z/B)=P_Z\Psi^m_H(Z/B)P_Z.
    \] 
\end{define}

\begin{remark}
    The graded algebra \(\mathcal{T}^*(Z/B):=\bigoplus_{m\in \mathbb{C}}\mathcal{T}^m(Z/B)\) carries the locally convex direct-sum topology obtained from the topologies on \(\Psi^m_H(Z/B)\). The Toeplitz calculus is asymptotically complete.
\end{remark}

\begin{lemma}
    For \(m\in \mathbb{C}\) there is a short exact sequence 
\begin{equation}
0 \longrightarrow \mathcal{T}^{m-1}(Z/B) \longrightarrow \mathcal{T}^m(Z/B)\xrightarrow{\sigma_{\mathcal{T}}^m} C^{0,\infty}(Z/B) \longrightarrow 0,
\end{equation}
where $\sigma_{\mathcal{T}}^m$ is induced by the symbol map as $\sigma_{\mathcal{T}}^m(P_ZTP_Z)=t$ where $\sigma_{H}^m(P_ZTP_Z)=tp_0$.
\end{lemma}

\begin{proof}
    By definition, for all \(T\in \mathcal{T}^m(Z/B)\) we have \(T=P_ZTP_Z\). This implies that \(\sigma^m_H(T)=p_0\sigma^m_H(T)p_0\), where the ground state projection has a one dimensional range in the positive representations and vanishes in the other representations. Hence, the symbol can be identified with a \(C^{0,\infty}\) function on \(Z\). Conversely, such symbols lift by Heisenberg quantisation and compression by \(P_Z\); vanishing principal symbol lowers the order by one.
\end{proof}

In analogy to the classical setting we define, for a choice of \(P_Z\), the Hardy space \(H^2(Z/B)=P_ZL^2(Z/B)\), on which Toeplitz operators naturally act.

\begin{ex}
    The Reeb vector field \(R\in C^{0,\infty}(Z,T_vZ)\subset\Psi^2_H(Z/B)\) defines a Toeplitz operator when compressed by \(P_Z\), which we denote by \(T_R=-\mathrm{i}P_Z\mathcal{L}_RP_Z\). The factor is chosen, so it is symmetric and extends to a selfadjoint operator on \(H^2(Z/B)\). We compute its symbol in a positive Schrödinger representation \(\pi_\lambda\) with \(\lambda>0\).
    \[\pi_\lambda(\sigma^2_{x}(T_R))=p_0\sigma^2_{\lambda,x}(-\mathrm{i}\mathcal{L}_R) p_0=\lambda p_0^2=\lambda p_0
    .\]
    Since \(\lambda>0\) the symbol in this representation is invertible on the ground-state line, hence $T_R$ is elliptic in $\mathcal{T}^2(Z/B)$. 
\end{ex}

We now turn to proving vanishing results under some additional assumptions on the vertical Reeb field. For a family of contact manifolds $(p:Z\to B,\theta)$, the vertical Reeb field \(R\in C^{0,\infty}(Z,T_vZ)\) is well defined from the property that $\theta(R)=1$ and $\iota_R\omega=0$. If $Z$ is compact and we have fixed an exact Szegő projection $P_Z$, we can consider the Toeplitz operator 
$$T_R:=P_Z\mathcal{R}P_Z\in \mathcal{T}^2(Z/B),$$
where \(\mathcal{R}=-\mathrm{i}\mathcal{L}_R\in \Psi^2_H(Z/B)\). The operator $T_R$ is formally self-adjoint and elliptic in the Toeplitz calculus and therefore defines a regular, self-adjoint operator on $H^2(Z/B)$ with compact resolvent. 

\begin{theorem}
\label{reebfadadl}
Consider a compact family of contact manifolds $(p:Z\to B,\theta)$, and a family of fibrewise contactomorphisms $\chi:Z\to Z$ with $p\circ \chi=p$. Suppose that
\begin{itemize}
\item there exists a fibrewise metric on $H\to Z$ which is invariant under the Reeb flow on $Z$;
\item $\chi$ commutes with the Reeb flow; and 
\item there exists a Reeb invariant exact Szegő projection $P_Z\in\mathrm{Sz}(Z/B)$ for which the Toeplitz operator $T_R$ admits a spectral decomposition $T_R=\sum_{n=0}^\infty \lambda_n E_n$, where the spectral projections $E_n\in \mathbb{K}_{C(B)}(H^2(Z/B))$ satisfy $\sum_{n=0}^\infty E_n=1$ strictly and the series converges on $\mathrm{Dom}(T_R)$.
\end{itemize}
Then \( \cdeg(\chi)=0\in K^0(B) \).
\end{theorem}

The reader can compare Theorem \ref{reebfadadl} and its setup to \cite[Theorem D]{zel97}.

\begin{proof}
Let \(P_Z\) be the Reeb invariant exact Szegő projection in the third assumption. Because \([\mathcal{R},P_Z]=0\), both \(H^2(Z/B):=P_ZL^2(Z/B)\) and \((1-P_Z)L^2(Z/B)\) are invariant under the Reeb-flow. 

The compression of \(\mathcal{R}\) defines a Toeplitz operator \(T_R:=P_Z\mathcal{R}P_Z\in \mathcal{T}^2(Z/B)\), which is elliptic in the Toeplitz calculus and therefore admits a compact resolvent. Writing $\chi^*\theta=w\theta$, evaluation on $R$ gives $w=1$, since $\chi_*R=R$. Thus $U_\chi=V_\chi$. Since \(\mathcal{R}\) preserves the Hardy space and is invariant under $\chi$, \([P_ZV_\chi P_Z,T_R]=0\). The compression $P_ZV_\chi P_Z$ is Fredholm by
Proposition~\ref{prop:family-szego-fredholm} and commutes with the spectral partial sums $P_k=\sum_{n=0}^k E_n$. We can conclude the theorem from the following lemma and the assumption that there exists a spectral decomposition $T_R=\sum_{n=0}^\infty \lambda_n E_n$ with $E_n\in \mathbb{K}_{C(B)}(H^2(Z/B))$.
\end{proof}

\begin{lemma}
    Let \(\mathpzc{E}\) be a Hilbert-\(A\)-module and let \(T\in \mathrm{End}_{A}^*(\mathpzc{E})\) be an \(A\)-Fredholm operator. Suppose there exists a sequence of finite rank projections \(P_k\in \mathbb{K}_A(\mathpzc{E})\) for \(k\in \mathbb{N}\), such that \(\mathrm{im}\ P_{k}\subset\mathrm{im}\ P_{k+1}\) and the sequence converges strictly to the identity.
    If \([T,P_k]=0\) for all \(k\in \mathbb{N}\) then \(\mathrm{ind}(T)=0\in K_0(A)\).
\end{lemma}

\begin{proof}
    Since \(T\) is \(A\)-Fredholm, there exists an \(S\in \mathrm{End}^*_A(\mathpzc{E})\), such that
    \[TS-\mathrm{id} \qquad\text{and}\qquad ST-\mathrm{id}\]
    are in \(\mathbb{K}_{A}(\mathpzc{E})\). Put \(P_k^\perp=\mathrm{id}-P_k\). Since the projections \(P_k\) converge to the identity, \(P_k^\perp\) converges to the zero map. In particular, 
    \[
    \begin{aligned}
    \|P_k^\perp (TS-\mathrm{id}) P_k^\perp\|&\to 0,\\
    \|P_k^\perp (ST-\mathrm{id}) P_k^\perp\|&\to 0,
    \end{aligned}
    \]
    so we can choose \(k\in\mathbb N\) such that both norms are less than one, and put \(P:=P_k\), \(P^\perp:=P_k^\perp\). Since \([T,P]=0\), we obtain a decomposition of \(\mathpzc{E}\): 
    \[\mathpzc{E}\cong P\mathpzc{E}\oplus P^\perp\mathpzc{E}.\]
    Compression by \(P^\perp\) provides two operators \(P^\perp TP^\perp,P^\perp SP^\perp\in \mathrm{End}^*_A(P^\perp\mathpzc{E})\). Then
    \begin{align*}
    P^\perp SP^\perp P^\perp TP^\perp
    &=\mathrm{id}_{P^\perp\mathpzc{E}}\\
    &\quad +P^\perp (ST-\mathrm{id}_\mathpzc{E}) P^\perp,\\
    P^\perp TP^\perp P^\perp SP^\perp
    &=\mathrm{id}_{P^\perp\mathpzc{E}}\\
    &\quad +P^\perp (TS-\mathrm{id}_\mathpzc{E}) P^\perp.
    \end{align*}
    We picked \(P\) and \(P^\perp\) in such a way that the right-hand sides admit inverses given by the Neumann series. Hence, \(P^\perp TP^\perp\) admits a left and a right inverse on \(P^\perp\mathpzc{E}\). Define the operator \(\tilde{T}:=\big[ \begin{smallmatrix}
        \mathrm{id}_{P\mathpzc{E}} & 0\\
        0&P^\perp TP^\perp 
    \end{smallmatrix} \big] \), which is invertible. Using the decomposition, we can write 
    \[T-\tilde{T}=\begin{bmatrix}
        PTP&0\\
        0&P^\perp TP^\perp 
    \end{bmatrix}-\begin{bmatrix}
        \mathrm{id}&0\\
        0&P^\perp TP^\perp 
    \end{bmatrix}=\begin{bmatrix}
        PTP-P &0\\
        0&0
    \end{bmatrix} \]
    Since \(P\in \mathbb{K}_A(\mathpzc{E})\), \([T]=[\tilde{T}]\in \mathrm{End}^*_A(\mathpzc{E})/\mathbb{K}_A(\mathpzc{E})\). Therefore \(\mathrm{ind}(T)=\mathrm{ind}(\tilde{T})=0\), where the latter index vanishes because \(\tilde{T}\) is invertible. 
\end{proof}

\begin{cor}[Reeb invariant metrics on compact contact manifolds]
Let $M$ be a compact contact manifold with a Reeb invariant metric. If $\chi:M\to M$ is a contactomorphism commuting with the Reeb flow then 
$$\cdeg(\chi)=0\in \Z.$$
\end{cor}
\begin{proof}
The Reeb invariant metric gives a Reeb invariant adapted complex structure by polar decomposition. We average the lifts and asymptotic corrections in the construction of Theorem~\ref{adlkandlkn} over the compact closure of the Reeb flow in the isometry group to obtain a Reeb invariant formal Szegő projection. We choose a spectral cut in $(0,1)$ outside the spectrum of this operator; the corresponding spectral projection is an exact Szegő projection. Indeed, since $B$ is a point the assumption in Theorem \ref{reebfadadl} that $T_R$ has a spectral decomposition is immediate from the fact that $T_R$ has compact resolvent.
\end{proof}

\begin{cor}
[Families of pre-quantizable circle bundles over symplectic manifolds]
Let \((q:S\to B,\Omega)\) be a smooth symplectic fibration, endowed with a compatible closed two form, such that \(\Omega|_{S_b}=\omega_b\) is a symplectic form on the fiber and \([\frac{\Omega}{2\pi\mathrm{i}}]\in H^2(S;\mathbb{Z})\). Denote by \((p:Z\to B,\theta)\) the prequantum \(S^1\)-bundle, with the structure of a contact fibration. Suppose \(\chi: Z\to Z\) is a family of contactomorphisms, which commute with the Reeb flow. Then \(\text{c-deg}(\chi)=0\in K^0(B)\). 
\end{cor}
\begin{proof}
We can choose a Reeb invariant exact Szegő projection as follows.
Averaging in the construction of Theorem~\ref{adlkandlkn}, as in
\cite[proof of Theorem~5.8]{erfclem}, gives an $S^1$-invariant self-adjoint
formal Szegő projection \(Q\) with \(Q^2-Q\) smoothing. Write
\(e_n\) for the circle-weight projections, so that
\(\mathcal R e_n=ne_n\). The construction in
Lemma~\ref{order-reduction-mod-smoothing-and-exact}, followed by averaging,
gives an $S^1$-invariant positive $H$-elliptic operator
\(\Lambda\in\Psi_H^2(Z/B)\). The operator
\[
A=(1-Q)\Lambda(1-Q)+Q\mathcal R Q
\]
is $H$-elliptic: its represented cosymbol is multiplication by
\(\lambda>0\) on the outward ground state and the positive
compression of the cosymbol of \(\Lambda\) on its complement.
In the other representations it is the cosymbol of \(\Lambda\).
Since \((A-n)Qe_n\) is smoothing, a parametrix for \(A-n\) shows
that \(Qe_n\) is smoothing for every \(n\in\mathbb Z\).

For \(\Pi_N=\sum_{|n|\le N}e_n\), put \(Q_N=Q(1-\Pi_N)\).
Then \(Q_N-Q\) is smoothing and
\(Q_N^2-Q_N=(Q^2-Q)(1-\Pi_N)\) tends to zero in norm, since
\(Q^2-Q\) is compact and \(\Pi_N\to1\) strictly. For sufficiently
large \(N\), functional calculus gives the $S^1$-invariant exact
projection \(P_Z=1_{(1/2,\infty)}(Q_N)\), with \(P_Z-Q_N\)
smoothing by the argument in the proof of Theorem~\ref{isotopaad}.

We have a unitary identification
\[
L^2(Z/B)\cong \bigoplus_{n\in\mathbb Z}L^2(S/B,L^{\otimes n}).
\]
Under this identification, \(P_Ze_n\) is a compact projection with
range a finitely generated projective $C(B)$-submodule
\(V_n\subseteq L^2(S/B,L^{\otimes n})\), and
\[
H^2(Z/B)\cong\bigoplus_{n\in\mathbb Z}V_n,
\qquad T_R|_{V_n}=n\mathrm{Id}_{V_n}.
\]
The finite symmetric sums of these projections converge strictly
to the identity on \(H^2(Z/B)\), and the corresponding spectral
sums converge on \(\mathrm{Dom}(T_R)\). We conclude from
Theorem~\ref{reebfadadl} that if $\chi:Z\to Z$ is a family of
contactomorphisms commuting with the Reeb flow and $p\circ\chi=p$
then
\[
\cdeg(\chi)=0\in K^0(B) ,
\]
as required.
\end{proof}

\subsubsection{Compact or connected groups}

In this subsubsection, we again consider a compact family of contact manifolds $(p:Z\to B,\theta)$.

\begin{prop}
\label{ex:compact-group-vanishing}
If $G$ is any compact group with a $C^{0,\infty}$-action on $p:Z\to B$ by fibrewise coorientation preserving contactomorphisms then $\cdeg(\chi)=0\in K^0(B)$ for all $\chi\in G$.
\end{prop}

\begin{proof}
First, since \( G \) is compact, we can choose an invariant contact form and adapted complex structure.
Since $G$ acts trivially on $B$, we can write the pushed-forward
formal Szegő class as a finite sum by
\cite[Corollary 4.4]{emersonmeyerRepresentable},
\[
[p^*]\otimes_{C(Z)}[Q_Z]=\sum_{[\rho] \in \hat{G}} a_\rho\otimes[\rho]
\in KK_1^{B\times G}(C(B),C(B))\cong K^1(B)\otimes R(G).
\]
After restriction along $(b,n)\mapsto(b,\chi^{-n})$, the generator
$1\in\Z$ acts in each representation $\rho$ by the constant unitary
matrix $\rho(\chi^{-1})$. A path from this matrix to the identity
defines a Kasparov homotopy to the trivial $\Z$-action.
Applying the dual Green--Julg map and restricting the left action
from $C(B)\otimes C(S^1)$ to $C(S^1)$, we obtain the class
\[
[\mathrm{ev}_1]\otimes_\C\sum_\rho\dim(\rho)a_\rho
\in KK_1(C(S^1),C(B)),
\]
where $\mathrm{ev}_1$ evaluates at $1$.
By Remark~\ref{goodcomm}, its pairing with the circle generator
$[z]\in K_1(C(S^1))$ is the boundary index
$\ind_{C(B)}(Q_ZU_\chi Q_Z+1-Q_Z)=\cdeg(\chi)$.
Since $[z]\otimes_{C(S^1)}[\mathrm{ev}_1]\in KK_1(\C,\C)=0$,
this pairing vanishes.
\end{proof}

A more general context than Proposition \ref{ex:compact-group-vanishing} is a proper groupoid $\mathcal{G}\rightrightarrows B$ (which is automatically compact, since \( B \) is compact) with a $C^{0,\infty}$-action on $Z$ by fibrewise contactomorphisms. It would be natural to expect that $\cdeg(\chi)=0\in K^0(B)$ for any contactomorphism \( \chi \) giving a groupoid inclusion $B\rtimes \Z\hookrightarrow \mathcal{G}$. This conclusion holds if there is a \( \mathcal{G} \)-invariant family of exact Szegő projections, however, existence thereof is unclear even if we assume $\mathfrak{o}(Z/B)=0$.

\begin{prop}
\label{prop:connected-group-vanishing}
If $G$ is any connected group with a $C^{0,\infty}$-action on $p:Z\to B$ by fibrewise coorientation preserving contactomorphisms then \( \cdeg(\chi)=0\in K^0(B) \) for all $\chi\in G$.
\end{prop}

\begin{proof}
For $T_g=Q_ZU_gQ_Z+1-Q_Z$, the operators $T_g^*T_g$ and
$T_gT_g^*$ depend continuously on $g$ in norm, since the conjugates
of $Q_Z$ do and $Q_Z^2-Q_Z$ is compact. As
$T_e=Q_Z^2+1-Q_Z\ge3/4$, the contact degree vanishes near the
identity; its kernel is therefore open by
Proposition~\ref{prop:contact-degree-properties}, and connectedness
of $G$ proves the assertion.
\end{proof}

\begin{cor}
\label{cor:integrable-cr-vanishing}
Consider a compact contact manifold $Z$ and a contactomorphism $\chi:Z\to Z$. If there is a $\chi$-invariant CR-structure on $Z$ then \( \cdeg(\chi)=0\in \Z \).
\end{cor}

\begin{proof}
This follows from Frances's extension
\cite[Theorem~1 and the following discussion, p.~743]{francesRankOne}
of Schoen's Ferrand--Obata theorem
\cite[Theorem~$3.4'$, p.~480]{schfo}, guaranteeing that the group of CR-automorphisms is either compact or connected for connected \( Z \) of dimension at least three. For a circle it follows by contact isotopy to the identity.
If $Z$ is disconnected, a power of $\chi$ fixes every component,
so additivity in $\Z$ gives the required result.
\end{proof}

\begin{appendix} 

\section{Nonvanishing contact degree}

In this appendix we construct contactomorphisms for which the contact degree is nonzero. 
The example in Appendix \ref{app:nonvanishing-contact-degree} was generated with the help of ChatGPT 5.6 and the further results in Appendix \ref{app:further-contact-degree-examples} by GPT-6–6.1.

\subsection{Contact degree and the mapping torus}
\label{app:nonvanishing-contact-degree}

By the index theorem of Epstein and Melrose \cite{epsteinmelsrose}, see Theorem \ref{epsmel} and Corollary \ref{factorprop}, 
we have that 
\begin{equation}
\cdeg(\chi)=\operatorname{ind}(D_{T(\chi)})=\left\langle e^{c/2}\widehat A(TT(\chi)),[T(\chi)]\right\rangle,
\end{equation}
where $c$ is the first Chern class of the complex hyperplane bundle in the
canonical $\operatorname{spin}^c$ structure.  We write this as $c_1(W_\chi^{1,0})$. We will construct a contact structure on $T^5$ from a family of 
almost contact structures on $Z:=T^5\times S^1\to S^1$ and Borman--Eliashberg--Murphy's $h$-principle \cite{BEM}. 
Gray stability identifies $Z$ with $T(\chi)$ for a contactomorphism $\chi$ and 
the almost contact structure on $Z$ is constructed to ensure that $c^3\neq 0$ so $\cdeg(\chi)\neq 0$.

\subsubsection{The formal almost contact family on $T^5$}

We start by fixing the standard oriented framing $TT^5\cong T^5\times\mathbb R^5$. 
The space of positive cooriented orthogonal almost contact structures on an oriented
$5$--dimensional Euclidean vector space is $SO(5)/U(2)\cong\mathbb{CP}^3$, and this space 
carries a canonical vector bundle
$$
 E\to \mathbb{CP}^3
$$
associated to the standard representation of
$U(2)$ in the homogeneous-space description $SO(5)/U(2)$. We let $h\in H^2(\mathbb{CP}^3;\mathbb Z)$
be a generator.

We claim that, up to the choice of sign of $h$,
$$
 c_1(E)=2h.
$$
Indeed, from the fibration
$$
 U(2)\to SO(5)\to SO(5)/U(2)
$$
we obtain the segment
$$
 \pi_2(\mathbb{CP}^3)\to \pi_1(U(2))\to \pi_1(SO(5)).
$$
Under the standard identifications $\pi_2(\mathbb{CP}^3)\cong\mathbb Z$, $ \pi_1(U(2))\cong\mathbb Z$, and $\pi_1(SO(5))\cong\mathbb Z/2$, 
the second map is reduction modulo $2$.  Hence a generator of
$\pi_2(\mathbb{CP}^3)$ has clutching class $\pm2$ in $\pi_1(U(2))$, and taking
determinants gives $ c_1(E)=\pm2h$. We choose the sign of $h$ so that $c_1(E)=2h$.

Now set
$$
Z:=T^5\times S^1=T^6.
$$
The space $Z$ fibres over $S^1$ with fibre $T^5$. Let $a_1,\ldots,a_5\in H^1(T^5;\mathbb Z)$ and $u\in H^1(S^1;\mathbb Z)$ 
denote the standard generators. We define
$$
 H=a_1a_2+a_3a_4+a_5u\in H^2(T^6;\mathbb Z).
$$
A direct computation gives $ H^3=6a_1a_2a_3a_4a_5u$,
and therefore, after fixing the product orientation,
$$
 \left\langle H^3,[T^6]\right\rangle=6.
$$

Since $\mathbb{CP}^{\infty}$ is a $K(\mathbb Z,2)$, the class $H$ is classified
by a map $T^6\to\mathbb{CP}^{\infty}$.  Because $T^6$ has the homotopy type of
a $6$--dimensional CW complex, cellular approximation allows the classifying
map to be chosen with image in the $6$--skeleton
$\mathbb{CP}^3\subset\mathbb{CP}^{\infty}$.  By smooth approximation, there is a smooth map $F\colon T^6\to\mathbb{CP}^3$
such that
$$
 F^*h=H.
$$

The vertical tangent bundle of the product foliation on $Z$ is framed.  Using this
framing, the map $F$ determines a leafwise almost contact structure whose
complex rank--$2$ hyperplane bundle is identified with $F^*E$.
Then
$$
 c_1(F^*E)=F^*c_1(E)=2H.
$$
The bundle $E_{\mathbb R}\oplus\mathbb R$ is trivial: its defining real representation extends from $U(2)$ to $SO(5)$. Thus $p_1(E_{\mathbb R})=c_1(E)^2-2c_2(E)=0$, giving $c_2(E)=2h^2$.
In particular, 
$$
 c_2(F^*E)=2H^2.
$$

\subsubsection{From the formal family to a loop of contact structures}

Borman, Eliashberg and Murphy \cite[Theorem~1.5]{BEM} prove that any leafwise almost contact structure
on an odd-dimensional foliation is homotopic through leafwise almost contact
structures to a leafwise contact structure.  Applying their theorem to
the product foliation on $Z=T^5\times S^1\to S^1$ produces a leafwise contact
structure.  Equivalently, it gives a smooth periodic family $\{\xi_t\}_{t\in S^1}$
of contact structures on $T^5$.

Because the deformation takes place through leafwise almost contact structures,
the complex hyperplane bundle
$$
 \mathcal W=\bigcup_{t\in S^1}\xi_t\to T^5\times S^1,
$$
equipped with any compatible family of complex structures, is isomorphic
as a complex rank--$2$ bundle to $F^*E$.  In particular, $c_1(\mathcal W)=2H$ and $c_2(\mathcal W)=2H^2$.

After composing the parameter with a smooth degree--one map $S^1\to S^1$ that
is constant near a chosen basepoint, we may suppose that the family is constant
near the point at which $S^1$ is cut into an interval.  This does not change the
cohomology class $H$.

Cut the parameter circle at this point and write the family as
$\xi_t$, $0\leq t\leq1$, with $\xi_1=\xi_0$. 
Gray stability gives an isotopy
$$
 \phi_t\colon T^5\to T^5,
 \qquad
 \phi_0=\operatorname{id},
$$
satisfying $\phi_t^*\xi_t=\xi_0$ and stationary near both endpoints.
Since $\xi_1=\xi_0$, the endpoint
$\chi=\phi_1$
is a coorientation-preserving contactomorphism of $(T^5,\xi_0)$.  It is smoothly isotopic to the identity,
but there is no reason for it to be contact isotopic to the identity.

\subsubsection{Identification of the mapping-torus bundle}

It follows that
$$
 \xi_t=(\phi_t^{-1})^*\xi_0,
 \qquad
 \phi_1^{-1}=\chi^{-1}.
$$
We can consider the mapping torus
$$
 T(\chi)
 =T^5\times[0,1]/(x,1)\sim(\chi(x),0).
$$
There is a natural diffeomorphism
$$
 G\colon T^5\times S^1\to T(\chi),
 \qquad
 G(x,t)=[\phi_t^{-1}(x),t].
$$
Since $\chi\phi_1^{-1}=\operatorname{id}$ and $\phi_t^{-1}$ is stationary near the endpoints, $G$ is well defined and smooth across the cut.

Let $W_\chi$ denote the conformal symplectic hyperplane bundle on
$T(\chi)$.  Fibrewise, the differential of $\phi_t^{-1}$ maps
$\xi_t$ to $\xi_0$ and
$$
 G^*W_\chi\cong\mathcal W
$$
as oriented conformal symplectic bundles, and hence, after choosing compatible
complex structures, as complex rank--$2$ bundles up to homotopy.  Under this
identification,
$$
 G^*c_1(W_\chi^{1,0})=2H.
$$

\subsubsection{Index computation}

Because $\chi$ is smoothly isotopic to the identity, the mapping torus is
diffeomorphic to the product $T(\chi)\cong T^6$.
The splitting in Proposition~\ref{0factorprop} has $JR=\partial_t$, so
$G$ identifies the orientation induced by this $\operatorname{spin}^c$
structure with the product orientation. 
In particular, its tangent bundle is trivial and therefore
$$
 \widehat A(TT(\chi))=1,
$$
and under the product identification,
\begin{equation}
c:=c_1(W_\chi^{1,0})=2H.
\end{equation}
The index formula in Corollary~\ref{factorprop} therefore gives
\begin{multline*}
 \cdeg(\chi) = \left\langle e^{c/2},[T^6]\right\rangle=\frac{1}{3!}\left\langle\left(\frac{c}{2}\right)^3,[T^6]\right\rangle\\
 = \frac{1}{48}\left\langle c^3,[T^6]\right\rangle=\frac{8}{48}\left\langle H^3,[T^6]\right\rangle=\frac{8}{48}\cdot6=1.
\end{multline*}
Since contact degree is a homomorphism on the contact mapping class group,
$\cdeg(\chi^k)=k$ for every $k\in\mathbb Z$. Thus every integer
occurs on the same contact manifold $(T^5,\xi_0)$.

\subsection{Further examples}
\label{app:further-contact-degree-examples}

The preceding construction applies more generally to almost contact
structures on mapping tori.

\begin{prop}
\label{prop:formal-contact-realisation}
Let $M^{2n+1}$ be a closed connected oriented manifold, $n\geq2$, and let
$f\colon M\to M$ be an orientation-preserving diffeomorphism.
Suppose that the vertical tangent bundle of $T(f)\to S^1$ has a
positive cooriented almost contact structure with complex hyperplane
bundle $W$. There is an overtwisted contact structure $\xi$ on $M$
and a coorientation-preserving contactomorphism $\chi$ of $(M,\xi)$,
smoothly isotopic to $f$, with
\[
\mathrm{c\text{-}deg}(\chi)
=\left\langle e^{c_1(W)/2}\widehat A(TT(f)),[T(f)]\right\rangle.
\]
The contact structure $\xi$ may be any overtwisted structure in the
formal homotopy class of the given almost contact structure on the
initial fibre.
\end{prop}

The spin$^c$ structure on $T(f)$ is induced by $W$ and the complementary
complex line, with $JR=\partial_t$ for a positive vertical complement $R$.

\begin{proof}
We apply \cite[Theorem~1.5 and \S9]{BEM} to the given leafwise almost contact
structure on $T(f)$; cutting and reparametrising as in
Section~\ref{app:nonvanishing-contact-degree} produces an overtwisted
family $\xi_t$ with $\xi_1=f^*\xi_0$, constant near the endpoints.
Gray stability supplies an isotopy $\phi_t$, stationary near the
endpoints, with $\phi_0=\mathrm{id}$ and $\phi_t^*\xi_t=\xi_0$.
Thus $\chi=f\circ\phi_1$ is a coorientation-preserving contactomorphism
of $(M,\xi_0)$, smoothly isotopic to $f$.

The diffeomorphism
\[
T(\chi)\to T(f),\qquad
[x,t]\longmapsto[\phi_t(x),t],
\]
identifies the contact and prescribed spin$^c$ structures up to
homotopy, since $D\phi_t(\xi_0)=\xi_t$. The formula follows from
Corollary~\ref{factorprop}.

For the final assertion, \cite[Corollary~1.3]{BEM} and Gray stability
provide a diffeomorphism isotopic to the identity carrying $\xi_0$
to the prescribed structure. Conjugating $\chi$ by this diffeomorphism
completes the proof.
\end{proof}

\subsubsection{The quaternionic twist on $S^2\times S^3$}

We regard $S^2$ as the unit imaginary quaternions and $S^3$ as the
unit quaternions, and consider the diffeomorphism
\[
f\colon S^2\times S^3\to S^2\times S^3,
\qquad f(v,q)=(qvq^{-1},q).
\]
Let $a$ generate $H^2(S^2\times S^3;\mathbb Z)$, positively on $S^2$.
By \cite[\S2.3]{EtnyreLekili}, an almost contact structure with
$c_1=2ma$ exists for each integer $m$ and its formal homotopy class is
determined by $c_1$. Since $f^*a=a$, a homotopy to its pullback
glues to a vertical almost contact structure on $T(f)$.

We regard $T(f)$ as the sphere bundle $S(V)$, where
$V\to S^3\times S^1$ is oriented of rank three and clutched by
$q\mapsto\operatorname{Ad}_q$. The $SU(2)$ bundle clutched by $q\mapsto q$ has $c_2=\pm bu$, since its clutching map has degree one. The adjoint representation therefore gives $p_1(V)=-4c_2=\pm4bu$, with $b,u$
the orientation classes of $S^3,S^1$.
For $\pi\colon S(V)\to S^3\times S^1$, the Gysin sequence
identifies $H^2(S(V);\mathbb Z)$ with $\mathbb Z$ by restriction
to $S^2$, extending $a$ uniquely. The vertical tangent plane of $\pi$ has
Euler class $2a$ and becomes $\pi^*V$ after adding a trivial line.
Since the base is parallelisable, this gives
\[
4a^2=\pi^*p_1(V),\qquad
\left\langle a^3,[T(f)]\right\rangle=\pm1,\qquad
p_1(TT(f))=4a^2.
\]
Since $c_1(W)=2ma$, Proposition~\ref{prop:formal-contact-realisation}
provides a contactomorphism $\chi_m$, smoothly isotopic to $f$, with
\[
\mathrm{c\text{-}deg}(\chi_m)
=\frac1{48}\left\langle(2ma)^3-2ma\,p_1(TT(f)),[T(f)]\right\rangle
=\pm\frac{m^3-m}{6}.
\]
For $m\geq2$, replacing $\chi_m$ by $\chi_m^{-1}$ if necessary,
we obtain positive degrees $1,4,10,20,35$ for $m=2,3,4,5,6$.
The contact structures are pairwise non-contactomorphic because
their first Chern classes have different divisibilities $2m$.
For $m=2$, powers of $\chi_2$ give every integer on the same
contact manifold.

\subsubsection{Product constructions}

Another class of five-dimensional examples comes from spin$^c$
structures on four-manifolds.

\begin{prop}
\label{lem:spin-c-product-realisation}
Let $X$ be a closed oriented spin$^c$ four-manifold with determinant
class $c_X$. There is a cooriented contact structure on $X\times S^1$ and a
coorientation-preserving contactomorphism smoothly isotopic to the
identity with contact degree
\[
\operatorname{ind}(D_X)
=\frac{\left\langle c_X^2,[X]\right\rangle-\sigma(X)}8.
\]
\end{prop}

\begin{proof}
On $X\times T^2$, with the second circle as parameter, we twist the
extended spin$^c$ structure on $TX\oplus\mathbb R$ by a line bundle
of Chern class $u$, where $\langle u,[T^2]\rangle=1$. Its determinant
class is $c_X+2u$. The complex rank-four spinor bundle has a nowhere-zero
section by transversality, since its real rank eight exceeds the base
dimension six. Using $\operatorname{Spin}(5)=Sp(2)$, a unit spinor
has stabiliser $(Sp(1)\times U(1))/\{\pm1\}\cong U(2)$ in
$\operatorname{Spin}^c(5)$. Under $\operatorname{Spin}^c(5)\to SO(5)$,
the image of this stabiliser fixes a unit vector and
acts on the orthogonal four-plane by $b\mapsto qbz$, for
$q\in Sp(1)$ and $z\in U(1)$, with complex determinant $z^2$.
Thus the section gives an almost contact structure with the
required determinant. Proposition~\ref{prop:formal-contact-realisation}
with $f=\mathrm{id}$ realises it, and integration over $T^2$ gives
the spin$^c$ index on $X$.
\end{proof}

For a closed oriented three-manifold $Y$ with $b_1(Y)>0$ and a
closed oriented surface $\Sigma_g$, $g\geq0$, we choose integral
$v\in H^2(Y)$ and $w\in H^1(Y)$ with $\langle vw,[Y]\rangle=1$.
The product $\Sigma_g\times Y$ is parallelisable because $TY$
and $T\Sigma_g\oplus\mathbb R$ are trivializable.
With $\alpha$ the orientation class of $\Sigma_g$ and $u$ that of
the parameter circle, $H=\alpha+v+wu$ satisfies
$\langle H^3,[\Sigma_g\times Y\times S^1]\rangle=6$.
The $\mathbb{CP}^3$ construction of Section~A.1 and
Proposition~\ref{prop:formal-contact-realisation} therefore give
contact degree one on $\Sigma_g\times Y$.

For $W$ as in Proposition~\ref{prop:formal-contact-realisation}
and a closed almost complex manifold $Q$, $W\oplus TQ$ defines a
vertical almost contact structure on $T(f)\times Q$.
That proposition and index multiplicativity give contact degree
$\mathrm{c\text{-}deg}(\chi)\operatorname{Td}(Q)$ on $M\times Q$.
In particular, $\operatorname{Td}(\mathbb{CP}^r)=1$,
$\operatorname{Td}(\mathrm{K3})=2$ and
$\operatorname{Td}(\Sigma_g)=1-g$.

Starting with the degree-one twist on $S^2\times S^3$, for $r\geq2$
we isotope the diffeomorphism to fix a ball and make its almost contact
family constant on a smaller ball, since
$SO(5)/U(2)\cong\mathbb{CP}^3$ is simply connected.
We form the fibrewise almost contact connected sum with
$N=\#_{r-1}(S^2\times S^3)$ carrying a time-independent structure;
see \cite[Appendix~A]{CoteFauteuxChapleau}.
Its trace is a spin$^c$ bordism between the new mapping torus and
$T(f)\sqcup(N\times S^1)$. The product has index zero because
its characteristic classes come from the odd-dimensional $N$.
Bordism invariance and Proposition~\ref{prop:formal-contact-realisation}
therefore give contact degree one on $\#_r(S^2\times S^3)$ for
every $r\geq1$.

\subsubsection{Examples}

Table~\ref{tab:contact-degree-examples} lists the preceding examples and their
products with almost complex manifolds, with positive degrees obtained by
inverting the contactomorphism if necessary. Here $c_1=2ma$ on $S^2\times S^3$.
The circle bundle over $T^2$ has nonzero Euler number, and the surface mapping
torus is oriented. Table~\ref{tab:spin-c-contact-degrees} lists examples on
$X\times S^1$ from Proposition~\ref{lem:spin-c-product-realisation}.

\begin{table}[!t]
\caption{Examples of nonzero contact degree.}
\label{tab:contact-degree-examples}
\begin{minipage}{\linewidth}
{\centering
\begin{tblr}{width=\linewidth, colspec={X[l] l c l}, colsep=4pt}
\hline
Manifold & & Dimension & Contact degree\\
\hline
$T^5$ & & $5$ & $1$\\
$S^2\times S^3$ & $m\geq2$ & $5$ & $(m^3-m)/6$\\
$\#_r(S^2\times S^3)$ & $r\geq1$ & $5$ & $1$\\
$\Sigma_g\times Y$, circle bundle $Y\to T^2$ & $g\geq0$ & $5$ & $1$\\
$\Sigma_g\times Y$, $Y$ a surface mapping torus & $g\geq0$ & $5$ & $1$\\
$\Sigma_g\times\#_k(S^1\times S^2)$ & $g\geq0$, $k\geq2$ & $5$ & $1$\\
$S^2\times S^3\times\mathbb{CP}^r$ & $r\geq1$ & $5+2r$ & $1$\\
$\Sigma_g\times T^3\times\mathbb{CP}^r$ & $g\geq1$, $r\geq0$ & $5+2r$ & $1$\\
$S^2\times S^3\times(\mathrm{K3})^r$ & $r\geq1$ & $5+4r$ & $2^r$\\
$S^2\times S^3\times\Sigma_g$ & $g\geq2$ & $7$ & $g-1$\\
\hline
\end{tblr}\par}
\medskip
Since $b_1(\Sigma_g\times T^3\times\mathbb{CP}^r)=2g+3$, in every odd dimension
at least five there are infinitely many diffeomorphism classes admitting
contactomorphisms of every integer degree.
\end{minipage}
\end{table}

\begin{table}[!t]
\caption{Contact degree on $X\times S^1$ for spin$^c$ structures on $X$.}
\label{tab:spin-c-contact-degrees}
\begin{minipage}{\linewidth}
{\centering
\begin{tblr}{width=\linewidth, colspec={X[l] l l l}, colsep=4pt}
\hline
$X$ & & Determinant class $c_X$ & Contact degree\\
\hline
$\mathbb{CP}^2$ & $k\geq1$ & $(2k+1)h$ & $k(k+1)/2$\\
$\mathbb{CP}^2\# (\#_r \overline{\mathbb{CP}}^{\,2})$ & $r\geq1$ & $c_1(TX)$ & $1$\\
$S^2\times S^2$ & $p,q\geq1$ & $2pa+2qb$ & $pq$\\
$\Sigma_g\times\Sigma_h$ & $g,h\geq2$ & $c_1(TX)$ & $(g-1)(h-1)$\\
$\mathrm{K3}$ & & $0$ & $2$\\
Enriques surface & & $c_1(TX)$ & $1$\\
$E(n)$ & $n\geq3$ & $c_1(TX)$ & $n$\\
$X_d$ & $d\geq5$ & $c_1(TX)$ & $1+\binom{d-1}{3}$\\
\hline
\end{tblr}\par}
\medskip
For complex surfaces we use the canonical spin$^c$ structure unless another $c_X$ is shown.
Here $h$ and $a,b$ are the positive generators on $\mathbb{CP}^2$ and the two spheres.
The elliptic surface $E(n)$ is simply connected with holomorphic Euler characteristic $n$;
$X_d\subset\mathbb{CP}^3$ is a smooth degree-$d$ hypersurface.
For elliptic and K3 data see \cite[\S\S4.10, 6.6--6.7 and 12.1]{SchuettShioda},
for hypersurfaces \cite[Proposition~3.66]{SalamonSpin}, and for Enriques surfaces \cite[\S3]{DolgachevEnriques}.
\end{minipage}
\end{table}

\subsection{A nonzero obstruction to a family of exact Szegő projections}

The following example computes the obstruction \(\mathfrak{o}(Z/T^3)\in K^1(T^3)\) to a family of exact Szegő projections. It shows that the converse of Proposition~\ref{reducestructgroup} fails.

\begin{prop}\label{CounterexampleSzegö}
There exists a smooth family of cooriented contact structures on the fibres of \(p:Z=T^3\times T^9\to T^3\), with typical fibre \((T^9,\xi)\), for which the following hold.
\begin{enumerate}
    \item The structure group admits a reduction to \(\ker(\cdeg:\mathrm{Cont}(T^9,\xi)_+\to\Z)\).
    \item The obstruction is \(\mathfrak{o}(Z/T^3)=\pm\varepsilon_1\varepsilon_2\varepsilon_3\in K^1(T^3)\), where \(\varepsilon_j=\operatorname{pr}_j^*[z]\), \(\operatorname{pr}_j:T^3\to S^1\) is the \(j\)-th coordinate projection and \([z]\in K^1(S^1)\) is the generator of winding number one.
    \item \(p:Z\to T^3\) does not admit a family of exact Szegő projections.
\end{enumerate}
\end{prop}

\begin{proof}
Let \(t=(t^1,t^2,t^3)\) and \(x=(x^1,\ldots,x^9)\) be the circle coordinates on the base and fibre, respectively. Write \(a_i=[\mathrm{d}x^i]\) and \(u_j=[\mathrm{d}t^j]\) for the corresponding integral cohomology generators, using the same notation for their pullbacks to \(Z\). Then
\[
H^*(Z;\mathbb Z)=\bigwedge\nolimits^*_{\mathbb Z}
\langle a_1,\ldots,a_9,u_1,u_2,u_3\rangle.
\]
The cohomology classes \(H_1=a_1a_2+a_3a_4+a_5u_1\) and \(H_2=a_6u_2+a_7u_3+a_8a_9\) are pullbacks along the maps \(q_i:Z\to T^6\) defined by
\[
q_1(t,x)=(x^1,\ldots,x^5,t^1),\qquad
q_2(t,x)=(x^6,\ldots,x^9,t^2,t^3).
\]
Write \(H_i=q_i^*\alpha_i\), with \(\alpha_i\in H^2(T^6;\mathbb Z)\). As in Section~\ref{app:nonvanishing-contact-degree}, there are smooth maps \(f_i:T^6\to\mathbb{CP}^3\) with \(f_i^*h=\alpha_i\). Put \(F_i=f_i\circ q_i\), so that \(F_i^*h=H_i\). The complex rank-four bundle \(E_1\oplus E_2=F_1^*E\oplus F_2^*E\) over \(Z\) has first Chern class
\[
c_1(E_1\oplus E_2)=F_1^*c_1(E)+F_2^*c_1(E)=2H_1+2H_2.
\]
Since \(E_{\mathbb R}\oplus\mathbb R\) is trivial, \((E_1\oplus E_2)_{\mathbb R}\oplus\mathbb R\cong\mathbb R^9\cong T_vZ\). This gives a cooriented almost contact structure on \(T_vZ\). The leafwise \(h\)-principle of Borman, Eliashberg and Murphy \cite[Theorem~1.5]{BEM} gives a family of contact structures homotopic to it through leafwise almost contact structures. The resulting complex hyperplane bundle \(\mathcal W\to Z\) has \(c_1(\mathcal W)=2H_1+2H_2\). Since \(T^3\) is connected, Gray stability identifies all the fibres up to contactomorphism.

The vertical tangent bundle is trivial, so \(\widehat A(T_vZ)=1\). The odd Chern character of the obstruction is
\[
\mathrm{ch}(\mathfrak{o}(Z/T^3))
=p_!\bigl(e^{c_1(\mathcal W)/2}\widehat A(T_vZ)\bigr)=p_!(e^{H_1+H_2}).
\]
Fibre integration kills all terms in
\[
e^{H_1+H_2}=(1+a_1a_2)(1+a_3a_4)(1+a_5u_1)(1+a_6u_2)(1+a_7u_3)(1+a_8a_9)
\]
that do not contain \(a_1\cdots a_9\). The only surviving summand is \(\pm a_1\cdots a_9u_1u_2u_3\). Hence \(\mathrm{ch}_{[3]}(\mathfrak{o}(Z/T^3))=\pm u_1u_2u_3\) and \(\mathrm{ch}_{[1]}(\mathfrak{o}(Z/T^3))=0\).
By the Künneth formula the graded ring \(K^*(T^3)\) is the exterior algebra on \(\varepsilon_1,\varepsilon_2,\varepsilon_3\). Its odd part \(K^1(T^3)\) is free on these three generators and their triple product. Since \(\mathrm{ch}(\varepsilon_j)=u_j\) and the Chern character is injective on \(K^1(T^3)\), we obtain \(\mathfrak{o}(Z/T^3)=\pm\varepsilon_1\varepsilon_2\varepsilon_3\). In particular, the obstruction to a family of exact Szegő projections is nonzero.

It remains to show that the structure group reduces to \(K=\ker(\cdeg)\). Fix \(b\in T^3\) and identify the typical fibre \((T^9,\xi)\) with the fibre over \(b\). Along a smooth based loop \(\gamma\), Gray stability gives a family of contactomorphisms \(h_t:(T^9,\xi)\to(Z_{\gamma(t)},\mathcal W|_{Z_{\gamma(t)}})\) with \(h_0=\mathrm{id}\). The monodromy of the associated discrete \(\mathrm{Cont}(T^9,\xi)_+/K\)-bundle is given, under the identification of this quotient with \(\operatorname{im}(\cdeg)\), by
\[
\rho_{\cdeg}([\gamma])=\cdeg(h_1).
\]
By naturality of the odd Chern character,
\[
\mathrm{ch}(\gamma^*\mathfrak{o}(Z/T^3))=\gamma^*\mathrm{ch}(\mathfrak{o}(Z/T^3))
=\pm\gamma^*(u_1u_2u_3)=0.
\]
Since the Chern character is injective on \(K^1(S^1)\), we have \(\gamma^*\mathfrak{o}(Z/T^3)=0\) in \(K^1(S^1)\). Proposition~\ref{reducestructgroup} applied to the pullback family now gives \(\rho_{\cdeg}([\gamma])=0\). Every element of \(\pi_1(T^3,b)\) has a smooth representative, so the associated discrete bundle has trivial monodromy. It therefore admits a section, which gives the required reduction of the structure group to \(K\).
\end{proof}

\end{appendix}

\bibliographystyle{amsplainprime}
\bibliography{atiyahweinsteinv13}
\enlargethispage{8pt} 

\end{document}